\documentclass[12pt, twoside, reqno]{amsart}
\usepackage[margin=1in]{geometry}
\usepackage[T1]{fontenc}
\usepackage{lmodern}
\usepackage{amsmath,amssymb,amsthm,mathtools}
\usepackage{booktabs,array,enumitem,graphicx}
\usepackage{xcolor}
\usepackage[colorlinks=true]{hyperref}
\definecolor{darkblue}{RGB}{0,50,150}
\hypersetup{linkcolor=darkblue, citecolor=darkblue, urlcolor=darkblue}
\usepackage{url}
\usepackage{microtype}
\usepackage{bookmark}
\allowdisplaybreaks[2]
\numberwithin{equation}{section}
\setlist{topsep=4pt,itemsep=3pt,parsep=1pt}
\newtheorem{theorem}{Theorem}[section]
\newtheorem{proposition}[theorem]{Proposition}
\newtheorem{prop}[theorem]{Proposition}
\newtheorem{lemma}[theorem]{Lemma}
\newtheorem{corollary}[theorem]{Corollary}
\newtheorem{conjecture}[theorem]{Conjecture}
\theoremstyle{definition}
\newtheorem{definition}[theorem]{Definition}
\newtheorem{example}[theorem]{Example}
\newtheorem{question}[theorem]{Question}
\theoremstyle{remark}
\newtheorem{remark}[theorem]{Remark}

\newcommand{\E}{\mathbb E}

\newcommand{\Var}{\operatorname{Var}}
\newcommand{\ind}{\mathbf 1}
\newcommand{\calF}{\mathcal F}

\newcommand{\floor}[1]{\left\lfloor #1\right\rfloor}
\newcommand{\ceil}[1]{\left\lceil #1\right\rceil}
\newcommand{\ex}[1]{\left[#1\right]_+}

\newcommand{\smalltitle}[1]{\par\medskip\noindent{\bfseries #1}\quad}

\title[The Cost of a Clique]{\texorpdfstring{The Cost of a Clique}{The Cost of a Clique}}
\author{Himaghna Roy Choudhury}
\author{Vivaan Rao}
\date{}

\begin{document}

\begin{abstract}
We determine the logarithm of the optimal probability of certifying a
$k$-clique in a random graph with adaptive edge queries, and of the optimal
expected number of certified cliques, up to an additive error
$O(k(\log(1/p)+\log k))$, uniformly in the density, the host size and the
query budget. Three rounds attain the same estimates. On the infinite host the
median budget has logarithm $\tfrac23k\log(1/p)+O(\log(1/p)+\log k)$,
uniformly in $p$. For each fixed $k$ we determine the median up to a constant
factor as $p\to0$. This confirms the predicted sparse exponent of Conlon, Fox,
Grinshpun and He in two residue classes and improves it when $k=3q+2\ge8$. We
determine the online random Ramsey numbers up to a factor polynomial in the
larger target when both target sizes grow at arbitrary relative rates, and
their order for each fixed smaller target. For deterministic online Ramsey
numbers we obtain the lower bound $k^{-C}2^{2k/3}$ on the diagonal. We also
determine the optimal clique size on a finite host at fixed density with
$N^\delta$ adaptive queries for $0<\delta<2$, up to an additive
$O(\log\log N)$.
\end{abstract}

\maketitle
\tableofcontents

\section{Introduction}\label{sec:intro}

The online Ramsey game was introduced independently by Beck~\cite{Beck} and
by Kurek and Ruci\'nski~\cite{KR}. On an infinite vertex set, Builder selects a fresh
pair each turn and Painter colors it red or blue. The \emph{online Ramsey
number} $\widetilde r(k,k)$ is the least number of turns in which Builder can
force a monochromatic $K_k$. It satisfies
\begin{equation}\label{eq:onlinetrivial}
 \tfrac12\,r(k,k)\le\widetilde r(k,k)\le\binom{r(k,k)}2
\end{equation}
\cite[(1.1)]{CFGH}.
The upper bound comes from querying a complete graph on $r(k,k)$ vertices.
Conlon~\cite{Conlon} improved it by an exponential factor for infinitely many
$k$. Erd\H{o}s' bound $r(k,k)\ge2^{k/2}$~\cite{Erdos} gives
$\widetilde r(k,k)\ge2^{k/2-1}$ by~\eqref{eq:onlinetrivial}.

Conlon, Fox, Grinshpun and He~\cite{CFGH} improved this lower bound
to $\widetilde r(k,k)\ge2^{(2-\sqrt2)k-O(1)}$ \cite[Corollary~2]{CFGH}
by letting Painter color each edge red independently with probability $p$.
Write $\widetilde r(k,k;p)$ for the least budget at which Builder wins
against this Painter with probability at least $1/2$. The \emph{online
random Ramsey number} $\widetilde r_{\rm rand}(k,k)$ is the maximum of
$\widetilde r(k,k;p)$ over $p\in(0,1)$ \cite[Definition~6]{CFGH}.

Finding a red $K_k$ against this Painter is an instance of the
\emph{subgraph query problem}. Builder queries pairs of $G(\mathbb N,p)$
one at a time, choosing each pair using the previous replies. Let $f(K_k,p)$
be the least query budget for finding a $K_k$ with probability at least $1/2$
\cite[Definition~8]{CFGH}. Definition~\ref{fd:def:model} gives the precise
model. Ferber, Krivelevich, Sudakov and Vieira~\cite{FKSV1,FKSV2} studied
related queries for long paths and Hamilton cycles in $G(n,p)$.
We write $b=1/p$ throughout.

For cliques, Conlon, Fox, Grinshpun and He proved that $f(K_3,p)$, $f(K_4,p)$
and $f(K_5,p)$ have orders $b^{3/2}$, $b^2$ and $b^{8/3}$
\cite[Theorem~13]{CFGH}.

For general $k$ they proved
$f(K_k,p)=\Omega_k\bigl(b^{(2-\sqrt2)k+O(1)}\bigr)$ \cite[Corollary~14]{CFGH},
and they gave strategies showing $f(K_k,p)=O_k\bigl(b^{2k/3-c_k}\bigr)$ for
$k\ge4$ \cite[Theorem~22]{CFGH}, with $c_k$ given by
\begin{equation}\label{eq:cfghck}
 \begin{array}{c|ccc}
 k\bmod 3 & 0 & 1 & 2\\[2pt]
 c_k & \dfrac{k}{2k-3} & \dfrac23 & \dfrac{2k+8}{6k-3}
 \end{array}
\end{equation}
They conjectured that these strategies are optimal.

\begin{conjecture}[Conlon, Fox, Grinshpun and He~{\cite[Conjecture~9]{CFGH}}]\label{conj:cfgh}
For every $k\ge4$,
\[
 f(K_k,p)=2^{o(k)}\,b^{2k/3-c_k}.
\]
\end{conjecture}

The factor $2^{o(k)}$ depends only on $k$; this is how the conjecture is used
in the proof that it implies Conjecture~\ref{conj:cfgh7}, where it is assumed
for all $p\in(0,1)$ \cite[Section~5.1]{CFGH}. For each fixed $k$,
Conjecture~\ref{conj:cfgh} therefore predicts that $f(K_k,p)$ has order exactly
$b^{2k/3-c_k}$ as $p\to0$. Conlon, Fox, Grinshpun and He showed that
Conjecture~\ref{conj:cfgh} would imply the following conjecture on online
random Ramsey numbers. For $K_6$ they proved $b^{13/4}\lesssim f(K_6,p)\lesssim
b^{10/3}$ and conjectured that the upper bound is correct.

\begin{conjecture}[Conlon, Fox, Grinshpun and He~{\cite[Conjecture~7(a)]{CFGH}}]\label{conj:cfgh7}
The diagonal online random Ramsey numbers satisfy
\[
 \widetilde r_{\rm rand}(k,k)=2^{(2/3+o(1))k}.
\]
\end{conjecture}

In the off-diagonal case they conjectured that
$\widetilde r_{\rm rand}(m,n)=n^{(1+o(1))2m/3}$ for fixed $m\ge3$ and
$n\to\infty$ \cite[Conjecture~7(b)]{CFGH}. For deterministic Painters they
proved $\widetilde r(m,n)\ge n^{(2-\sqrt2)m-O(1)}$ for fixed $m\ge3$
\cite[Corollary~3]{CFGH}, and they determined $\widetilde r(3,n)$ up to a
polylogarithmic factor \cite[Theorems~4 and~5]{CFGH}.

A finite version of the problem was studied by Feige, Gamarnik, Neeman,
R\'acz and Tetali~\cite{FGNRT}. They asked how large a clique an algorithm can
find in $G(N,1/2)$ with $N^\delta$ queries, possibly with a bounded number of
rounds of adaptivity, and gave algorithms with few rounds. Alweiss, Ben Hamida,
He and Moreira~\cite{ABHM} showed that for every $\delta<2$ there is
$\alpha<2$ such that no algorithm with $N^\delta$ queries finds a clique of
size $\alpha\log_2N$. Cs\'oka and Pongr\'acz~\cite{CP} studied clique and
dense-subgraph queries further. R\'acz and Schiffer~\cite{RS} considered the
related problem of finding a planted clique with adaptive queries.

We first consider growing $k$ and allow the density to vary with $k$.
This gives Conjecture~\ref{conj:cfgh7} and its extension to unequal targets,
the setting of \cite[Conjecture~7(b)]{CFGH}.
For fixed $k$ and $p\to0$, the exact threshold confirms the predicted
exponent of Conjecture~\ref{conj:cfgh} when $k\not\equiv2\pmod3$ and
improves it for every $k\equiv2\pmod3$ with $k\ge8$.

\subsection{The query model}
We use the following model throughout.

\begin{definition}[Query model]\label{fd:def:model}
On a finite vertex set $[N]=\{1,\dots,N\}$ or a countably infinite vertex set,
assign independent Bernoulli-$p$ bits $X_e$ to the unordered pairs $e$ of
distinct vertices. A \emph{query policy} selects a previously unqueried pair
and observes its bit. Its choices may depend on previous queries and replies
and on private randomness independent of all $X_e$. A \emph{hard cap} $Q$ means
that no run makes more than $Q$ queries. A vertex set $K$ is \emph{certified}
when every pair in $\binom K2$ has been queried and returned one. A \emph{true
clique} is a vertex set whose internal bits are all one, whether or not they
have been queried. Let $f(K_k,p)$ be the least integer hard cap on the
countably infinite host for which some policy certifies a $k$-clique with
probability at least $1/2$.
\end{definition}

A query is also called a \emph{probe} or a \emph{test}, a pair of distinct
vertices is also called a \emph{cell}, and a reply is \emph{positive} when its
bit is one. In Part~\ref{part:sparse} vertices are also called \emph{labels}.
No restriction is placed on the computation used to choose the queries, or on
the number of rounds of adaptivity.

\subsection{Results for growing clique size}\label{sec:intro-fixed}
Let $C_k$ be the number of certified $k$-sets at the end of a run. For a given
host and budget, let $P=P_k(Q,p,N)$ be the supremum over policies with hard cap
$Q$ of the probability that $C_k>0$, and let $M$ be the supremum of $\E C_k$.
Let $P_3$ and $M_3$ be the same quantities when queries are issued in at most
three rounds. In each round the whole batch is chosen before any of its answers
are revealed. All logarithms without a base in the next theorem are natural.

\begin{theorem}[Success probability and expected count]\label{joint:thm:rate}
Let $0<p<1$, $N\ge k$, and $\binom{k}{2}\le Q\le\binom N2$, with the upper
restriction omitted for $N=\infty$. Put $b=1/p$, $\lambda=\ln b$ and
\[
 n=\min(N,2Q),\quad Y=\ln n,\quad X=\ln Q,\quad h=X/2,\quad
 E_0=k(\lambda+\ln k),
\]
\[
 F=\frac{h^2-\ex{k\lambda-Y}^2-\ex{h-k\lambda}^2}{2\lambda},\qquad
 I=\ex{-F}.
\]
Uniformly in all these parameters, for all sufficiently large $k$,
\[
 \begin{aligned}
 -I-O(E_0)&\le\ln P_3\le\ln P\le-I+O(E_0),\\
 F-O(E_0)&\le\ln M_3\le\ln M\le F+O(E_0).
 \end{aligned}
\]
All implied constants are absolute.
\end{theorem}

The two positive parts in the definition of $F$ come from the identity
\[
 F=\max\Bigl\{hj-\lambda j^2/2:\ 0\le j\le k,\ (k-j)\lambda\le Y-h\Bigr\},
\]
where $j$ ranges over real numbers, and the maximum is attained at the point of
the interval nearest to $h/\lambda$. In the construction of
Section~\ref{fd:sec:three}, $k-j$ is the number of vertices fixed before the
last pool is chosen. For example, on the infinite host let $b\ge2$ and take
$Q=\floor{b^{ak}}$ with fixed $a>0$. Then
$\log_bM=k^2\phi(a)+O(k(1+\log_bk))$, where
\[
 \phi(a)=\begin{cases}
 a^2/8-(1-a)^2/2, & 0<a\le1,\\
 a^2/8, & 1\le a\le2,\\
 (a-1)/2, & a\ge2.
 \end{cases}
\]
The first expression equals $-(2-3a)(2-a)/8$ and changes sign at $a=2/3$. In
particular, for $0<a<2/3$ each of $\log_bP$ and $\log_bP_3$ equals
$-(2-3a)(2-a)k^2/8+O(k(1+\log_bk))$, uniformly in $b$. The median budget has a
sharper upper bound that uses the residue-dependent exponent of the sparse
theorem.

\begin{theorem}[Uniform median budget]\label{fd:thm:main}
Let $\theta_k\le2k/3$ be the exponent in Corollary~\ref{cor:allk}. For every
sufficiently large $k$ and every $0<p<1$, the following hold.
\begin{enumerate}[label=\textup{(\roman*)}]
\item \emph{Lower bound.} We have
\[
 \ln f(K_k,p)\ge\tfrac23k\lambda-O(\lambda+\ln k),
\]
and this holds also for any fixed target probability in $(0,1)$.
\item \emph{Upper bound.} We have
\[
 \ln f(K_k,p)\le\theta_k\lambda+4\ln k+O(1),
\]
attained by a policy with at most four rounds. For $b\ge2$ the term $4\ln k$
improves to $2\ln k$.
\item \emph{Fixed density.} For each fixed $p$,
\[
 f(K_k,p)=O_p\bigl(k^{4/3}b^{2(k-1)/3}\bigr).
\]
\end{enumerate}
In particular $f(K_k,p)=b^{2k/3+O_p(\ln k)}$ for fixed $p$, and
$\ln f(K_k,p)/(k\ln(1/p))=2/3+O(\ln k/k)$ uniformly for $0<p\le1/2$.
\end{theorem}

For unequal online Ramsey targets, $\widetilde r_{\rm rand}(m,n)$
is the maximum over $p\in(0,1)$ of the median budget for a red $K_m$
or a blue $K_n$ against an independent Painter, with $p$ known to Builder. As
for $\widetilde r_{\rm rand}(k,k)$, this Painter colors each queried pair red
with probability $p$ and blue otherwise, independently.

\begin{corollary}[Growing Ramsey targets]\label{fd:thm:ramsey}
For $n\ge m\to\infty$, define $t$ by $e^{-t/m}+e^{-t/n}=1$. Uniformly in
$n\ge m$,
\[
 \ln\widetilde r_{\rm rand}(m,n)=\frac23t+O(\ln n).
\]
The corresponding lower bound holds for deterministic online Ramsey numbers.
In particular, for some absolute constants $C,C'>0$,
\[
 k^{-C}2^{2k/3}\le\widetilde r_{\rm rand}(k,k)\le C'k^{4/3}2^{2k/3},
 \qquad
 \widetilde r(k,k)\ge k^{-C}2^{2k/3}.
\]
\end{corollary}

\begin{corollary}[Fixed smaller target]\label{joint:cor:fixed}
Fix $m\ge3$, and let $\theta_m$ be as in Corollary~\ref{cor:allk}. Then
\[
 \widetilde r_{\rm rand}(m,n)
 =\Theta_m\left(\max\{n^2,(n/\ln n)^{\theta_m}\}\right).
\]
\end{corollary}

Corollary~\ref{fd:thm:ramsey} confirms \cite[Conjecture~7(b)]{CFGH} when the
term $o(1)$ there is read as $m\to\infty$ with $\ln m=o(\ln n)$, since then
$t=(1+o(1))m\ln n$. Without the last restriction the formula fails; at
$m=\floor{\sqrt n}$, for example, the corollary gives
$\ln\widetilde r_{\rm rand}(m,n)=(1/3+o(1))m\ln n$. For each fixed $m$,
Corollary~\ref{joint:cor:fixed} shows that the exponent of $n$ is
$\max\{2,\theta_m\}$, which differs from $2m/3$ for every fixed $m\ge4$, so the
conjecture cannot hold with $o(1)$ read as $n\to\infty$ at fixed $m$; it holds
in that form only for $m=3$.
The proof of the fixed-target result uses Corollary~\ref{cor:allk}.
The result for two growing targets follows from the uniform median
estimate alone.

The same method applies to a finite host. Following Feige, Gamarnik, Neeman,
R\'acz and Tetali, we measure the size of a clique in units of $\log_b N$.

\begin{definition}[Finite-host success threshold]
For fixed $p\in(0,1)$ and $0<\delta<2$, let $\alpha_p(\delta)$ be the
supremum of the constants $\alpha$ for which, with hard cap $\floor{N^\delta}$,
a policy on $G(N,p)$ can output a true clique of size at least
$\floor{\alpha\log_b N}$ with probability tending to one as $N\to\infty$. The
output is not required to be certified. No restriction is imposed on the
computation or on the number of rounds of adaptivity.
\end{definition}

\begin{theorem}[Finite-host optimum]\label{fd:thm:finite}
For every fixed $p\in(0,1)$ and $0<\delta<2$,
\begin{equation}\label{fd:eq:finite}
 \alpha_p(\delta)=\min\{1,\delta\}+\frac\delta2 .
\end{equation}
More precisely, put $T=\log_bN$ and $A=\min\{1,\delta\}+\delta/2$. For a
sufficiently large $C=C(p,\delta)$, the probability of outputting a true clique
of size at least $\ceil{AT+C\ln T}$ tends to zero uniformly over policies with
cap $\floor{N^\delta}$. With the same cap a policy certifies a clique of size
$AT-2\log_bT-O_{p,\delta}(1)$ with probability tending to one. For $\delta>1$
this policy can use three rounds of adaptivity, and for $0<\delta\le1$ three
rounds certify a clique of size $AT-3\log_bT-O_{p,\delta}(1)$.
\end{theorem}

For $p=1/2$ and $1\le\delta<2$, Theorem~\ref{fd:thm:finite} also determines
the fully adaptive parameter $\alpha_\star(\delta,\infty)=1+\delta/2$ of
\cite{FGNRT,CP}. Those papers require success probability at least $1/2$
rather than probability tending to one, but the upper bound of
Theorem~\ref{fd:thm:finite} shows that the success probability tends to zero
above $1+\delta/2$, so the two definitions give the same value. The lower bound
$1+\delta/2$ comes from a three-round algorithm based on
\cite[Lemma~7]{FGNRT}, and the best previous upper bound was
$1+\sqrt{1-(2-\delta)^2/2}$ \cite{ABHM,CP}. Theorem~\ref{fd:thm:finite} shows
that three rounds of adaptivity already achieve the optimum, and it locates the
optimal size up to an additive $O(\log\log N)$. For $0<\delta<1$ a policy can
touch only $O(N^\delta)$ vertices, and the optimal size becomes
$\frac32\delta\log_bN$.

\subsection{Results at sparse density}\label{sec:intro-sparse}
We now fix $k$ and let $p\to0$. Here we determine $f(K_k,p)$ up to a constant
factor for every $k$. The lower bound is proved for a stronger counting
quantity. Recall that $C_k$ is the number of certified $k$-sets. For $r\ge0$, let
$C_{k,r}$ count the pairs consisting of a $k$-set and a choice of $r$ of its
pairs, called \emph{designated} pairs, such that every other pair of the
$k$-set has a positive reply. There is no restriction on whether the
designated pairs were queried or on their replies, and $C_{k,0}=C_k$. Write
$Q_*$ for the actual number of queries of a run.

The answer is described by integers $s$ and $\ell=k-s$ and an exponent
$\beta$. In the matching construction of Section~\ref{sec:threshold}, $s-1$
vertices form a clique of \emph{anchors}, and a certified clique consists of
the anchors, one vertex called a \emph{center}, and $\ell$ vertices called
\emph{leaves}.

\begin{theorem}\label{thm:main}
Let $q\ge3$, and let $k$, $s$, $\ell$ and $\beta$ be given by one column of
the table
\[
\begin{array}{c@{\qquad}ccc}
\toprule
 k&3q+1&3q+2&3q+3\\
\midrule
 s&q&q+1&q+1\\
 \ell&2q+1&2q+1&2q+2\\
 \beta&2q&2q+1-\frac1{2q}&2q+\frac32-\frac1{4q+2}\\
\bottomrule
\end{array}
\]
For every fixed such $k$ there is a constant $C(k)$ such that, for all
sufficiently small $p$, every policy with hard cap $Q\le b^\beta$ satisfies
\begin{equation}\label{eq:mean}
 \E C_{k,r}\le C(k)\, b^{r-\beta}\,\E Q_*\qquad\text{for }0\le r\le 2(\ell-s).
\end{equation}
In particular $\E C_k\le C(k)Qb^{-\beta}$ and $f(K_k,p)=\Theta_k(b^\beta)$.
Conversely, for every fixed $0<\alpha\le1$ there is a policy with cap
$\floor{\alpha b^\beta}$ for which $\E C_{k,r}\ge c(k,\alpha)\,b^r$ for every
$0\le r\le2(\ell-s)$; for $r\ge1$ it achieves $C_{k,r}\ge c(k,\alpha)\,b^r$
with probability tending to one.
\end{theorem}

The bound~\eqref{eq:mean} is linear in the expected number of queries, and
each designated pair multiplies it by $b$, the reciprocal of the probability
of a positive reply. Both features are sharp by the second half of the
theorem. For $k=10,\ldots,15$ the exponents are
$6,41/6,52/7,8,71/8,85/9$. At $K_{11}$ the theorem allows six designated pairs,
and at $K_{12}$ eight. The proof at a given size does not use the result at
any larger size. Appendices~\ref{app:small} and~\ref{app:initial} prove the
corresponding statements for $2\le k\le9$, and together they give the
threshold for every fixed clique size.

\begin{corollary}[The threshold for every fixed clique size]\label{cor:allk}
For every fixed $k\ge2$, as $p\to0$,
\[
 f(K_k,p)=\Theta_k\big(b^{\theta_k}\big),
\]
where $\theta_2=1$, $\theta_3=3/2$, $\theta_5=8/3$, and for $k=4$ and every
$k\ge6$,
\begin{equation}\label{eq:thetak}
 \theta_k=\begin{cases}
 2q & k=3q+1,\\
 2q+1-\frac1{2q} & k=3q+2,\\
 2q+\frac32-\frac1{4q+2} & k=3q+3.
 \end{cases}
\end{equation}
\end{corollary}

\begin{proof}
For $k\ge10$ this is Theorem~\ref{thm:main}, whose exponent $\beta$ equals
\eqref{eq:thetak}. For $k=6,7,8,9$ it is Theorem~\ref{thm:small}, with the
exponents $10/3,4,19/4,27/5$; these are the values of \eqref{eq:thetak} at
$q=1,2,2,2$. For $k=2,3,4,5$ it is Theorem~\ref{thm:tiny}, with the exponents
$1,3/2,2,8/3$.
\end{proof}

We next compare $\theta_k$ with the exponent $2k/3-c_k$ predicted by
Conjecture~\ref{conj:cfgh} in the fixed-size sparse limit.

\begin{corollary}\label{cor:cfgh}
For each fixed $k\ge4$ with $k\not\equiv2\pmod3$, and for $k=5$,
we have $f(K_k,p)=\Theta_k(b^{2k/3-c_k})$ as $p\to0$. For $k=3q+2$ with $q\ge2$ the
predicted exponent is too large. In this case
\begin{equation}\label{eq:cfghgap}
 \frac{2k}3-c_k=\theta_k+\frac1{2q(2q+1)},
 \qquad\text{so}\qquad
 \lim_{p\to0}\frac{f(K_k,p)}{b^{2k/3-c_k}}=0.
\end{equation}
\end{corollary}

\begin{proof}
If $k=3q+1$, then $2k/3-c_k=2q=\theta_k$. If $k=3q+3$, then
\[
 \frac{2k}3-c_k=2q+2-\frac{q+1}{2q+1}=2q+\frac{3q+1}{2q+1}
 =2q+\frac32-\frac1{4q+2}=\theta_k .
\]
If $k=3q+2$, then
\[
 \frac{2k}3-c_k=2q+\frac43-\frac{2q+4}{6q+3}=2q+\frac{2q}{2q+1}
 =2q+1-\frac1{2q}+\frac1{2q(2q+1)} .
\]
For $q\ge2$ the first two terms on the right are $\theta_k$, which proves
\eqref{eq:cfghgap}; the limit follows from Corollary~\ref{cor:allk}. For $q=1$,
that is $k=5$, both sides equal $8/3$.
\end{proof}

Agreement of the fixed-$k$ exponents leaves the dependence on $k$ in
the lower-bound constant open. The first counterexample to the
predicted exponent is $k=8$, where $f(K_8,p)=\Theta(b^{19/4})$ while
Conjecture~\ref{conj:cfgh} predicts $b^{24/5}$. In the residue class
$k\equiv2\pmod 3$ with $k\ge8$, the construction of Section~\ref{sec:threshold}
therefore improves the strategies of \cite[Theorem~22]{CFGH} by the factor
$b^{1/(2q(2q+1))}$. In the other two classes those strategies attain
the fixed-size sparse exponent.
In particular the value $10/3$ conjectured for $K_6$ is correct.

\begin{example}\label{ex:k8}
We describe the construction at $k=8$. Here $s=3$, $\ell=5$ and
$\beta=19/4$, and we put $d=\beta-s=7/4$ and $u=s-d=5/4$. First build an edge
$\{x,y\}$, which will serve as the two anchors. Then screen fresh vertices
against $x$ and $y$, keeping a vertex when both replies are positive, until
$\ceil{b^{u}}=\ceil{b^{5/4}}$ centers and $\ceil{b^{d+1}}=\ceil{b^{11/4}}$
leaves have been kept. A kept vertex costs about $b^2$ queries, so screening
the leaves costs about $b^{2+11/4}=b^{19/4}$ queries; this is the dominant
cost. We test every center against every leaf, at cost $b^{5/4+11/4}=b^4$. Each
center then has about $b^{11/4}p=b^{7/4}$ positive leaves, and testing all
pairs among them costs $b^{5/4+2\cdot7/4}=b^{19/4}$ in total. A center with five
pairwise adjacent positive leaves, together with $x$ and $y$, is a certified
$K_8$. The expected number of such configurations is of order
\[
 b^{5/4}\cdot b^{5\cdot11/4}\cdot p^{5+10}=b^{5/4+55/4-15}=1,
\]
and a second moment argument shows that one exists with probability bounded
below. Theorem~\ref{thm:small} shows that no policy is better by more than a
constant factor.
\end{example}

The exact sparse exponent concerns fixed $k$.
Theorem~\ref{fd:thm:main} controls the leading term uniformly in the
density as $k$ grows.

\subsection{Further results}\label{sec:intro-further}
The method of Part~\ref{part:fixed} also extends Theorem~\ref{joint:thm:rate}
to the counts $C_{k,r}$ of Section~\ref{sec:intro-sparse}. Up to an additive
error $O(E_0+r\ln(ek^2/r))$ in the logarithm, each designated pair multiplies
the optimal success probability by $b$ as long as it stays below one, and in
the range of Theorem~\ref{thm:designated} it multiplies the optimal expected
count by $b$. The method of Part~\ref{part:sparse} gives
more than the threshold. Three
further results are proved in this paper; we state them informally here.
\begin{itemize}
\item \emph{Concentration.} The bound~\eqref{eq:mean} holds with arbitrarily
high polynomial confidence for each run, up to an additive error smaller by a
fixed power of $b$ (Proposition~\ref{prop:holes}).
\item \emph{How many cliques.} At the threshold budget, the largest number of
$k$-cliques that a policy can certify with probability at least $b^{-A}$ has
order $\log b/\log\log b$, and all moments of the counts $C_{k,r}$ are linear
in $\E Q_*$ (Theorem~\ref{thm:multi}).
\item \emph{Below the threshold.} With cap $ab^{\beta}$ and
$b^{-\epsilon_k}\le a\le1$, the optimal success probability has order
$a^{\ell-1}$ for $k\ge6$ (Theorem~\ref{thm:scale}). For example, it has order
$a^6$ at $k=11$ and $a^7$ at $k=12$.
\end{itemize}

\subsection{Ideas of the proofs}\label{sec:ideas}
\smalltitle{Growing cliques.}
Suppose a policy certifies a $k$-clique $K$ with $Q=b^{ak}$ queries. After
relabeling the host to $2Q$ vertices (Lemma~\ref{fd:lem:relabel}), we follow
the \emph{support} of $K$: its vertices of high query degree, together with the
endpoints of the probes inside $K$ that were made while both endpoints had low
degree. Every tested pair of $K$ meets the support, so the pairs among the
other vertices are still untested when the support first reaches a given size.
The support is defined through the history and is chosen after the run, so we
need a bound on the number of cliques it can carry that holds simultaneously
for all graphs of bounded size and degree (Lemma~\ref{lem:supported}). We prove
this bound by exposing the labels of a uniformly chosen supported clique one or
two at a time and tracking the information that each step costs
(Section~\ref{sec:supported}). Heuristically, there are about $b^{a^2k^2/8}$
supported cliques of size about $ak$, and completing the untested complement
costs $b^{-(1-a)^2k^2/2}$. The difference of the exponents,
\[
 \frac{a^2}8-\frac{(1-a)^2}2=\frac{(3a-2)(2-a)}8,
\]
changes sign exactly at $a=2/3$. The proof never conditions on the support.
Instead, each fixed set is registered at the first time it is supported, which
is a stopping time, and the fresh bits are paid for by the stopped exposure
lemma (Lemma~\ref{lem:stopped}).

\smalltitle{Sparse density.}
The upper bounds come from the centered construction of
Example~\ref{ex:k8}. For the lower bound, each candidate $k$-set is
registered at a cut in its own internal query order, defined by a deletion
condition. The expected number of registrations is bounded by induction on the
number $i$ of positions that remain after a frequently used assignment of the
other positions is fixed. A frequent assignment leads to a smaller board, where
the induction hypothesis applies. Otherwise, the sizes of the projections of
the family of registered tuples control how cheaply the tuples can be
described, using query ranks, centers, or lists disclosed after the run, and
each fresh required reply supplies a factor $p$. The comparisons reduce to
finitely many scalar inequalities in each residue class of $k$ modulo $3$.
They are proved symbolically for $k\ge20$ and by exact rational computation for
the remaining sizes. Section~\ref{sec:synopsis} gives a longer informal
account.

\subsection{Organization}
The paper is organized as follows. In Section~\ref{sec:common}, we fix
notation and prove the probabilistic tools used in both parts: the reduction to
a finite board, tail estimates and the stopped exposure lemma.
Part~\ref{part:fixed} proves the probability estimates and median bounds,
derives the Ramsey and finite-host consequences, and extends the estimates to
designated pairs.
Part~\ref{part:sparse}, Sections~\ref{sec:threshold}--\ref{sec:scale}, proves
Theorem~\ref{thm:main} and the remaining results of
Section~\ref{sec:intro-further}.
Section~\ref{sec:conclusion} states some open questions.
Appendix~\ref{app:earlier} verifies the bound on earlier placements and
Appendix~\ref{app:ineq} the scalar inequalities of the recursive proof, Appendices~\ref{app:small} and~\ref{app:initial} treat
$2\le k\le9$, and Appendix~\ref{app:reference} is a guide to the notation of
Part~\ref{part:sparse}.

\section{Notation and common probabilistic machinery}\label{sec:common}

In this section we fix notation and prove three probabilistic tools that are
used in both parts of the paper: a reduction from the infinite host to a
finite board, elementary tail estimates, and a form of the principle of
deferred decisions for a policy that is stopped at a random time.

\subsection{Notation and conventions}
Throughout, $p\in(0,1)$ is the edge probability and $b=1/p$. We write $\ln$
and $\log$ for the natural logarithm, $\log_b$ for the logarithm to base $b$,
and $[x]_+=\max(0,x)$. For a vertex set $S$, $\binom S2$ denotes the set of
pairs in $S$.

In Part~\ref{part:fixed}, $k$ grows, and the estimates of
Theorems~\ref{joint:thm:rate} and~\ref{fd:thm:main} have absolute
constants, apart from the statements for fixed $p$. Those statements,
Proposition~\ref{prop:sequential} and the finite-host threshold in
Section~\ref{fd:sec:finite} use fixed $p$, with dependence on $p$ indicated
by $O_p(\cdot)$.
In Part~\ref{part:sparse}, $k$ is fixed and $p\to0$, or equivalently $b\to\infty$.
All constants may depend on $k$, and on any further fixed parameters indicated
by subscripts, but never on the policy. Symbols such as $d$, $h$, $s$, $\ell$,
$w$ and $M$ are defined separately in each part and have different meanings in
the two parts. Appendix~\ref{app:reference} lists the notation of
Part~\ref{part:sparse}.

\subsection{Histories and finite boards}
For a policy with a hard cap $Q$, we index its history by the integers
$0,1,\dots,Q$, and we let the policy do nothing after it stops. Such idle
steps are not queries. We write $F_t$ for the graph of all pairs queried
through time $t$, regardless of their replies, and $\calF_t$ for the
information consisting of the private tape and all queries, replies and
stopping decisions through time $t$. The graph $F_t$ is a function of
$\calF_t$; we never treat it as an independent random graph.

A policy of cap $Q$ on the infinite host touches at most $2Q$ vertices. The
next lemma shows that we may therefore work on a host with $2Q$ vertices.

\begin{lemma}[Finite relabeling]\label{fd:lem:relabel}
For every policy of cap $Q\ge1$ on the countably infinite host there is a
policy on $G(2Q,p)$ whose transcript has the same law, after relabeling each
vertex by the order in which it first appears as a query endpoint. In
particular the two policies certify a $K_k$, $k\ge2$, with the same
probability.
\end{lemma}

\begin{proof}
Fix the private random tape of the original policy. We keep a dictionary that
assigns to each original vertex a label in $[2Q]$, in the order in which the
vertex first appears as a query endpoint. A simultaneous first appearance of
both endpoints is broken by a fixed ordering of the original vertices. At most
$2Q$ vertices appear, so the dictionary is well defined.

Simulate the original policy. When it requests a pair, query the
corresponding pair of labels and return the reply to the simulation. The
dictionary is injective, so a previously unqueried original pair is mapped to
a previously unqueried pair. At each step, conditional on the transcript so
far, the next queried bit is Bernoulli-$p$ and independent of the observed
bits, both in the original host and on the board $[2Q]$. Induction on the
number of queries shows that the two transcripts have the same law, with
labels mapped by the dictionary. Integrating over the private tape handles
randomized policies. Every vertex of a certified clique of size at least two
has appeared as a query endpoint, so the relabeling preserves the event that
a $K_k$ is certified.
\end{proof}

\begin{remark}\label{rem:relabel}
The same holds for every quantity that is determined by the transcript and
depends only on vertices occurring as query endpoints. For instance, the
counts $C_{k,r}$ of Section~\ref{sec:intro-sparse} are preserved whenever
$r<k-1$, since every vertex of a counted set then lies in a pair with a
positive reply. A policy of cap $2Q$ uses at most $4Q$ labels after the
relabeling. This is the form used in Section~\ref{sec:cut}.
\end{remark}

\subsection{Elementary probability estimates}
We record the tail estimates used later.

\begin{lemma}[Binomial tail estimates]\label{fd:lem:tails}
If $Y\sim\operatorname{Bin}(m,p)$ and $u>0$, then
\begin{equation}\label{fd:eq:hoeff}
 \Pr(Y\ge(p+u)m)\le e^{-2u^2m}.
\end{equation}

For a binomial random variable $Y$ with mean $\mu$ and any integer $a\ge1$,
\begin{equation}\label{fd:eq:binomtail}
 \Pr(Y\ge a)\le (e\mu/a)^a.
\end{equation}
If $\mu>0$, then
\[
 \Var(Y)\le\mu
 \qquad\text{and}\qquad
 \Pr(|Y-\mu|\ge\mu/2)\le4/\mu.
\]
\end{lemma}

\begin{proof}
\emph{Deviation above the mean.}
For a Bernoulli-$p$ variable $X$, let $\psi(t)=\ln\E e^{tX}$.
Differentiating $\psi(t)=\ln(1-p+pe^t)$ gives
\[
 \psi(0)=0,\qquad \psi'(0)=p,\qquad
 \psi''(t)=q_t(1-q_t)\le\tfrac14,\qquad
 q_t=\frac{pe^t}{1-p+pe^t}.
\]
Integrating twice gives $\psi(t)-pt\le t^2/8$ for $t\ge0$.
Independence and Markov's inequality give
\[
 \Pr(Y-pm\ge um)\le\exp\bigl(-tum+mt^2/8\bigr),
\]
Taking $t=4u$ proves \eqref{fd:eq:hoeff}.

\emph{At least \(a\) successes.}
Write $Y\sim\operatorname{Bin}(n,q)$, so $\mu=nq$. If $a>n$ the event is
empty. For $a\le n$, take a union bound over all $a$-subsets of the trials.
\[
 \Pr(Y\ge a)\le\binom na q^a\le\frac{(nq)^a}{a!}\le\Bigl(\frac{e\mu}a\Bigr)^a,
\]
Here $a!\ge(a/e)^a$ follows from $\ln(a!)\ge\int_1^a\ln t\,dt$.

\emph{Relative deviation.}
Since $\Var(Y)=nq(1-q)\le\mu$, Chebyshev's inequality gives
$\Pr(|Y-\mu|\ge\mu/2)\le4/\mu$ when $\mu>0$.
\end{proof}

\subsection{Stopped exposure}
An adaptive policy chooses its queries using the replies it has seen, so the
unqueried bits are not independent of the choices in an obvious way. The
following lemma shows that they are nevertheless fresh at any stopping time,
even after a fixed set of further bits has been exposed.

\begin{lemma}[Stopped exposure]\label{lem:stopped}
Consider a policy on a finite board, or on the countably infinite host, with a
private random tape independent of all bits. Let $\tau$ be a stopping time
for its history, that is, a random variable with values in
$\{0,1,\dots\}\cup\{\infty\}$ such that, for each $t$, the event
$\{\tau\le t\}$ is determined by the tape and by the queries, replies and
stopping decisions through time $t$. Let $I$ be a fixed finite set of pairs.
On $\{\tau<\infty\}$, observe the transcript stopped at $\tau$, and then
privately expose all bits on $I$. Conditional on this information, the bits on
the pairs outside $I$ that were not queried by time $\tau$ are independent
Bernoulli-$p$.
\end{lemma}

\begin{proof}
It suffices to fix the private tape, since it is independent of the host and
the argument below is uniform over tapes. So let the policy be deterministic,
and consider a possible stopped transcript $\omega$ with $\tau<\infty$. It
consists of the queried pairs and their replies, its length, and the stopping
decisions needed to interpret it. Let $E(\omega)$ be the set of queried pairs.
We claim that the set of bit configurations that produce $\omega$ is exactly
the cylinder obtained by fixing the bits on $E(\omega)$ to their recorded
values.

Every configuration producing $\omega$ lies in this cylinder. Conversely,
start with a configuration that agrees with $\omega$ on $E(\omega)$. At the
first step the deterministic policy chooses the same query, and agreement
fixes its reply. Repeating this, at every step up to the recorded time the
policy sees the same history and so makes the same choice and the same
stopping decision. Since $\tau$ is a stopping time, its value is determined by
these queries and replies, so it agrees with the value recorded in $\omega$.
This proves the claim. In particular, no condition on the unqueried bits is
needed to reproduce $\omega$.

Under the product measure, conditioning on a cylinder over $E(\omega)$ leaves
the coordinates outside $E(\omega)$ independent with their original
marginals. Exposing the fixed coordinate set $I$ as well leaves the
coordinates outside $E(\omega)\cup I$ with their original product law. This
holds for every possible stopped transcript and every revelation of the bits
on $I$ of positive probability, which proves the lemma for each fixed tape,
and hence also with the tape included in the conditioning information.
\end{proof}

Lemma~\ref{lem:stopped} concerns one fixed stopping time and one fixed set
$I$. It says nothing about conditioning on a future event, such as the
completion of a clique, or on an object chosen after the run. Both parts of
the paper avoid such conditioning in the same way: they sum over all fixed
indices, and apply the lemma to each index separately.

\part{Growing cliques and the uniform probability estimates}\label{part:fixed}

In this part we prove Theorems~\ref{joint:thm:rate}, \ref{fd:thm:main}
and~\ref{fd:thm:finite} and Corollaries~\ref{fd:thm:ramsey}
and~\ref{joint:cor:fixed}. Section~\ref{sec:registration} reduces the upper
bounds of Theorem~\ref{joint:thm:rate} to a counting estimate for cliques
supported by a graph of bounded size and degree, and
Section~\ref{sec:supported} proves that estimate. Section~\ref{fd:sec:three}
gives the three-round constructions, Section~\ref{fd:sec:median} the median
budget, Section~\ref{fd:sec:ramsey} the online Ramsey consequences and
Section~\ref{fd:sec:finite} the finite host. Section~\ref{sec:designated}
extends Theorem~\ref{joint:thm:rate} to designated pairs. Throughout this part
we use the notation $n$, $Y$, $X$, $h$, $F$, $I$ and $E_0$ of
Theorem~\ref{joint:thm:rate}, and we note that $h\le Y\le 2h+\ln2$.

\section{Registration in the query history}\label{sec:registration}

In this section we reduce the upper bounds of Theorem~\ref{joint:thm:rate} to
Lemma~\ref{lem:supported} below, and we deduce those bounds from it. As in
Lemma~\ref{fd:lem:relabel}, we relabel the vertices in order of first
appearance, breaking ties deterministically. At most $2Q$ vertices appear, so
we may work with an independent host $G$ on $[n]$, and the policy keeps the
original names in its private record. We keep the history constant after the
policy stops.

\subsection{Supported sets}
Given $H\subseteq[n]$ and a graph $J$ on $[n]$, we call a set $U$
\emph{supported} by $(H,J)$ if each vertex of $U\setminus H$ has a neighbor in
$J[U]$. Let $\mathcal C_u(H,J)$ be the family of supported $u$-sets that are
cliques in $G$. The edges of $J$ need not be present in $G$. For $d\ge0$ and
$v\ge0$ we write
\[
 \Psi_d(v)=\int_0^v\ex{d-\lambda t}\,dt .
\]
The following counting estimate is the main step of the upper bound. We use
the convention $\ln0=-\infty$.

\begin{lemma}[Supported cliques]\label{lem:supported}
Except on an event of probability at most $\exp(-k^4(1+\lambda+Y))$, the
following holds simultaneously for $1\le u\le k$, $D\ge1$ and all $H,J$
satisfying
\begin{equation}\label{eq:HJ}
 |H|\le D,\qquad 2e(J)\le D^2,\qquad \Delta(J)\le D .
\end{equation}
If $n\le D^2$ or $Y\le k\lambda$, then
\begin{equation}\label{eq:supported}
 \ln|\mathcal C_u(H,J)|\le\Psi_{\ln D}(u)+O(E_0).
\end{equation}
\end{lemma}

In particular $H$ and $J$ may be chosen after the whole graph $G$ has been
seen. We defer the proof to Section~\ref{sec:supported} and apply the lemma to
sets defined by the history. We put $D=\ceil{\sqrt{2Q}}$. Let $H_t$ consist of the
vertices of query degree at least $D$ after $t$ probes. A probe belongs to
$J_t$ if it was made by time $t$ and both of its endpoints had degree below $D$
immediately before it was made; the probe is retained even if its reply was
negative. Both objects increase with $t$ and satisfy~\eqref{eq:HJ}. Indeed
$D|H_t|\le2Q\le D^2$, and each vertex contributes only its first $D$ probes to
$J_t$. Since $n\le D^2$ and $\ln D=h+O(1)$, Lemma~\ref{lem:supported} gives
\begin{equation}\label{eq:supportedmean}
 \ln\E|\mathcal C_u(H_Q,J_Q)|\le\Psi_h(u)+O(E_0).
\end{equation}
Here changing $\ln D$ to $h$ costs $O(k)$, and the exceptional event
contributes at most $n^k\exp(-k^4(1+\lambda+Y))$ to the expectation.

For a $k$-set $K$ we define
\[
 U_t(K)=(K\cap H_t)\cup\{x\in K:\deg_{J_t[K]}(x)>0\}.
\]
This set is supported, and every pair already tested in $K$ meets $U_t(K)$.
Indeed, a probe omitted from $J_t$ had an endpoint of degree at least $D$ at
the time of the probe. Only the two current endpoints can enter $U_t(K)$ at one
step. Thus the first time the size of $U_t(K)$ reaches or exceeds $s$, this
size is $s$ or $s+1$, and at that time every pair in $K\setminus U_t(K)$ is
untested.

\begin{remark}\label{rem:support}
If $K$ is certified then $|U_Q(K)|\ge k-1$, since two vertices outside the
support would span an untested pair. Equality is possible. For example, all
partners of one vertex may already have high degree before any of its pairs is
tested.
\end{remark}

\subsection{The untested pairs}
For $1\le s<k$, let $Z_s$ count the $k$-sets $K$ that are true cliques of $G$
and satisfy $|U_Q(K)|\ge s$. We impose no requirement on how many pairs of $K$
have been tested.

\begin{lemma}\label{lem:untested}
For every integer $T\ge np^s$,
\begin{equation}\label{eq:Zs}
 \E Z_s\le2n^{2k}\Bigl(\frac{enp^s}{T}\Bigr)^T
 +\sum_{u=s}^{s+1}T^{k-u}p^{\binom{k-u}2}\,\E|\mathcal C_u(H_Q,J_Q)|.
\end{equation}
\end{lemma}

\begin{proof}
For a fixed $u$-set $U$ with $u=s$ or $s+1$, the number of its common
neighbors has mean at most $np^s$. By the binomial tail
bound~\eqref{fd:eq:binomtail}, the probability that some such set has more
than $T$ common neighbors is at most $2n^k(enp^s/T)^T$. Charging $n^k$ sets on
this event gives the first term of~\eqref{eq:Zs}.

We register a fixed $U$ the first time it is supported by $(H_t,J_t)$. This is
a stopping time. At registration we privately expose all remaining pairs
meeting $U$. By Lemma~\ref{lem:stopped}, the untested pairs not meeting $U$ remain
independent Bernoulli-$p$ given this information. The exposure determines
whether $U$ is a clique and gives its common neighborhood. If $U$ is a clique
and this neighborhood has size at most $T$, there are at most $T^{k-u}$ choices
for the remaining $k-u$ vertices. We count only choices whose internal pairs
are untested, and each of them completes a clique with conditional probability
$p^{\binom{k-u}2}$.

For each $K$ counted by $Z_s$, we take $U$ at the first crossing of $s$ by
$|U_t(K)|$. This $U$ was registered no later than the crossing, so all pairs
of $K\setminus U$ were untested at registration. Different $K$ give different
pairs $(U,K\setminus U)$. It remains to sum over the fixed sets $U$ and to
average over the private randomness. Support persists, so the number of
registered $u$-sets that are true cliques is exactly
$|\mathcal C_u(H_Q,J_Q)|$. This proves~\eqref{eq:Zs}.
\end{proof}

The neighborhood restriction in this proof is imposed only on the particular
set $U$ whose incident pairs are exposed. Conditioning on a simultaneous
restriction for all $U$ could reveal information about pairs in the
complement, and the proof never does so.

\subsection{The upper bounds in Theorem~\ref{joint:thm:rate}}
Suppose first that $Y\le k\lambda$. We choose
\[
 s=\min\bigl\{k-1,\max\{1,\floor{Y/\lambda}\}\bigr\},\qquad T=\ceil{bk^4}.
\]
Then $np^s\le b$, and $C_k\le Z_s$ by Remark~\ref{rem:support}. The first term
of~\eqref{eq:Zs} is at most $\exp(-k^3(1+\lambda))$ for large $k$, since
$Y\le k\lambda$. For $u=s,s+1$ we have $k-u=k-Y/\lambda+O(1)$ and
$\Psi_h(u)\le h^2/(2\lambda)$. Consequently \eqref{eq:supportedmean}
and~\eqref{eq:Zs} give
\[
 \ln\E C_k\le\frac{h^2-(k\lambda-Y)^2}{2\lambda}+O(E_0)=F+O(E_0).
\]

Now suppose that $Y>k\lambda$. A certified clique is supported unless one of
its vertices lies outside its support. In that case all partners of this
vertex belong to $H_Q$, since every probe joining the omitted vertex to a
partner was excluded from $J_Q$. We choose one such probe and orient it
towards the omitted vertex. The other $k-2$ vertices form a clique in $H_Q$.
Hence, pointwise,
\[
 C_k\le|\mathcal C_k(H_Q,J_Q)|+2Q\,|\mathcal C_{k-2}(H_Q,\varnothing)|.
\]
We apply~\eqref{eq:supportedmean} to both families, using the empty graph for
the second one. Since
\[
 2h+\Psi_h(k-2)\le\Psi_h(k)+2k\lambda,\qquad \Psi_h(k)=F,
\]
we again obtain $\ln\E C_k\le F+O(E_0)$. This bound holds for every policy, so
it bounds $\ln M$. The probability bound follows from $P\le\min\{1,M\}$ and
$I=\ex{-F}$.

\section{Counting supported cliques}\label{sec:supported}

In this section we prove Lemma~\ref{lem:supported}. The main difficulty is that
a list of edges of $J$ can have many edges through one vertex. We remove such
vertices when estimating the number of choices for a pair. When one endpoint is
easy to specify, we instead name it first and use the degree bound for its
neighbor.

\subsection{A simultaneous estimate for lists}
A \emph{block} of size $d\in\{1,2\}$ is an ordered $d$-tuple of distinct
labels. Two blocks are \emph{joined} if they are disjoint and every edge
between them belongs to $G$. We impose no condition within a block. We put
\begin{equation}\label{eq:listparams}
 L=\ceil{k^6b^6(1+Y)},\qquad B=\ceil{20kb^4L},\qquad
 \tau=\ln(k^{12}B),\qquad \rho=6\ln k .
\end{equation}

\begin{lemma}\label{lem:lists}
With failure probability at most $\exp(-k^4(1+\lambda+Y))$, the following
holds for all $a,d\in\{1,2\}$ and every nonempty set $\mathcal L$ of $m$
distinct $d$-blocks. Let $\mathcal L'$ be the list obtained from $\mathcal L$
by deleting every block meeting a label that occurs in more than $m/B$
members. There is a set of at most $2L$ labels such that every $a$-block
avoiding this set is joined to at most
\begin{equation}\label{eq:joined}
 (1+1/k)p^{ad}m
\end{equation}
members of $\mathcal L'$.
\end{lemma}

\begin{proof}
We consider $L$ blocks of size $a$ and $L$ blocks of size $d$, all $(a+d)L$ labels
being distinct. The $L^2$ indicators of joins are independent, each with mean
$p^{ad}$, since their sets of cross pairs are disjoint. We require that every
such choice have at most $(1+1/(2k))p^{ad}L^2$ joins. By Chernoff's bound the
probability of failure is at most
\[
 4n^{4L}\exp\Bigl(-\frac{p^4L^2}{12k^2}\Bigr)
 \le\exp\bigl(-k^4(1+\lambda+Y)\bigr)
\]
for large $k$, since $p^4L/(12k^2)\ge k^4b^2(1+Y)/12$. If the blocks do not
fit on $[n]$, the requirement is vacuous.

We fix a graph satisfying this requirement, and suppose that $L$ disjoint
$a$-blocks violate~\eqref{eq:joined}. Together they have more than
$(1+1/k)p^{ad}Lm$ joins to $\mathcal L'$. We choose $L$ members of
$\mathcal L'$ successively, avoiding the violating blocks and all previous
choices. At each step there are at most $4L$ forbidden labels. Each of them
occurs in at most $m/B$ remaining members, so the exclusions remove at most
$4L^2m/B$ joins. Since $4L/B<p^{ad}/(2k)$, more than $(1+1/(2k))p^{ad}Lm$ joins
remain. There are at most $m$ available members, so we can choose one having
more than $(1+1/(2k))p^{ad}L$ joins. Making all $L$ choices contradicts the
requirement on $G$. A maximal disjoint family of violating blocks thus has
fewer than $L$ members, and its labels meet every violation.
\end{proof}

Both the deletion threshold and~\eqref{eq:joined} use the size of the original
list. At most $dB$ labels cause a deletion. We choose the exceptional set of
Lemma~\ref{lem:lists} by a fixed rule whenever there is a choice.

\subsection{The order of the vertices}
We fix a graph satisfying Lemma~\ref{lem:lists} and fix $H,J,u,D$ as in
Lemma~\ref{lem:supported}. We order each member $U$ of $\mathcal C_u(H,J)$ by
its labels and choose an inclusion-minimal set of edges of $J[U]$ covering
$U\setminus H$. Each chosen edge has an endpoint outside $H$ of degree one in
the chosen graph, since otherwise the edge could be removed. It follows that
every nontrivial component is a star, and every isolated vertex lies in $H$.
There are at most $u$ chosen edges, so there are at most $(1+u^2)^u$ possible
graphs on the ordered positions.

We fix one such graph and let $\mathcal T$ be the nonempty family of tuples
assigned to it. We order its components by their positions. In each star we
take the center and one leaf together, followed by its other leaves one at a
time, and an isolated vertex is taken alone. Ties, including the choice of
center for a single edge, are broken by position. We write
$B_1,\ldots,B_m$ for the resulting blocks of positions.

We choose $V=(V_1,\ldots,V_u)$ uniformly from $\mathcal T$. In the rest of the
proof the only randomness is this choice. For discrete variables we use the
notation
\[
 \imath(A\mid C)=-\ln\Pr(A=a\mid C=c)
\]
at the realized values $a,c$. All conditional probabilities below are
evaluated on outcomes of positive probability. Let $P_i$ consist of the labels
of the blocks preceding $B_i$. Thus $P_1$ is empty and $P_{m+1}$ determines
$V$. We allow one additional observation $Z$ from
$\mathcal Z=\{*,V_1,\ldots,V_u\}$, where $*$ denotes a constant. We put
\[
 g_i(Z)=\bigl|\{x\in B_i:\imath(V_x\mid P_i,Z)>\tau\}\bigr|,\qquad
 R_i(Z)=\sum_{j<i}g_j(Z),\qquad R_i=\min_{Z\in\mathcal Z}R_i(Z).
\]
In particular $R_1=0$, $R_{m+1}\le u$ and $0\le R_{i+1}-R_i\le2$. The
definition of $g_i$ uses the two marginal probabilities when $B_i$ is a pair.
For example, if the possible pairs form a matching, knowing one endpoint
determines the other, but we still need to test joins to both endpoints.
Lemma~\ref{lem:lists} permits just this.

\subsection{Conditioning on a prefix}
We write $V_A$ for the labels in a set of positions $A$, in a fixed order, and
put $d_0=\ln D$.

\begin{lemma}\label{lem:prefixinfo}
With probability $1-o(1)$ over $V$, the following holds at every prefix $P_i$.
Let $(A,Z)$ have one of the following forms.
\begin{enumerate}
\item $A$ is an isolated position or the two ends of a star edge, and $Z=*$.
\item $A$ consists of one end of a star edge, and $Z$ is the label at the other
end.
\end{enumerate}
If $\imath(V_x\mid P_i,Z)>\tau$ for every $x\in A$, then, writing $d=|A|$,
\begin{equation}\label{eq:prefixinfo}
 \imath(V_A\mid P_i,Z)\le d\bigl(d_0-\lambda R_i(Z)\bigr)+2\rho .
\end{equation}
\end{lemma}

\begin{proof}
The initial list $\mathcal L_1$ of candidates for $V_A$ is $H$, the ordered
edges of $J$, or the neighbors in $J$ of the given label $Z$, respectively. In
all three cases $|\mathcal L_1|\le D^d$. For $j<i$, let $A_j$ be the positions
counted by $g_j(Z)$. If $A_j$ is empty, we set $\mathcal L_{j+1}=\mathcal L_j$.
Otherwise we perform the deletion of Lemma~\ref{lem:lists} on $\mathcal L_j$
and keep just the surviving members joined to $V_{A_j}$. An empty list stays
empty.

Before step $j$, the list $\mathcal L_j$ is determined by $(P_j,Z)$. The
distribution on $\mathcal T$ is fixed, so all earlier comparisons with $\tau$
are known at this point. We first condition on $(P_j,Z)$. There are at most
three possible nonempty subsets of $B_j$, and for each of them the exceptional
set of Lemma~\ref{lem:lists} is fixed before the labels in $B_j$ are read. For
a specified position $x$, the probability that $V_x$ lies in this set and
$\imath(V_x\mid P_j,Z)>\tau$ is at most $2Le^{-\tau}$. Summing over subsets
and positions, except with probability at most $12Le^{-\tau}$ we have
\begin{equation}\label{eq:listshrink}
 |\mathcal L_{j+1}|\le(1+1/k)p^{dg_j(Z)}|\mathcal L_j| .
\end{equation}

Next we condition on $(P_i,Z)$. The labels causing deletions in every earlier
step are now known, and at most $2B$ such labels occur at a step. The
probability that a label of $V_A$ is among them and has conditional
information greater than $\tau$ is at most $4Be^{-\tau}$ per step. Under the
hypothesis of the lemma, no position in $A$ has appeared in the prefix. Since
$V$ is an injective clique tuple, all the required joins hold. Outside the
deletion exceptions, the actual tuple $V_A$ therefore belongs to
$\mathcal L_i$.

Finally, given $(P_i,Z)$, the probability that $V_A\in\mathcal L_i$ and
$\imath(V_A\mid P_i,Z)>\ln|\mathcal L_i|+\rho$ is at most $e^{-\rho}$, by
summing over the list. This event is empty if the list is empty. Multiplying
the bounds~\eqref{eq:listshrink} gives
\[
 |\mathcal L_i|\le D^d(1+1/k)^{i-1}p^{dR_i(Z)} .
\]
As $k\ln(1+1/k)\le1\le\rho$, this proves~\eqref{eq:prefixinfo}. There are
$O(k)$ choices of $(A,Z)$, at most $k+1$ prefixes and at most $k$ earlier
steps. By~\eqref{eq:listparams} the total exceptional probability is
$O(k^3(Be^{-\tau}+e^{-\rho}))=o(1)$.
\end{proof}

\subsection{The cost of one further observation}
We use the elementary inequality
\begin{equation}\label{eq:extraobs}
 \Pr\bigl(\imath(A\mid C,W)>\imath(A\mid C)+\rho\bigr)\le e^{-\rho}.
\end{equation}
Indeed, for fixed $C=c$ and $W=w$, we sum $\Pr(A=a\mid c,w)$ over the values
$a$ for which it is less than $e^{-\rho}\Pr(A=a\mid c)$. We apply this
inequality with $A$ a single label or a block of labels, $C$ a prefix with at
most one extra label, and $W$ any single label. There are $O(k^4)$ choices.
Since $k^4e^{-\rho}=o(1)$, we may fix a tuple satisfying
Lemma~\ref{lem:prefixinfo} and every one of these comparisons. All quantities
in what follows refer to this tuple. We write
\[
 h_i=\imath(V_{B_i}\mid P_i),\qquad h_i(Z)=\imath(V_{B_i}\mid P_i,Z),\qquad
 e_i(Z)=\imath(Z\mid P_i),
\]
and for $0\le t\le u$ we put
\[
 q(t)=\max\{\tau,d_0-\lambda t-\tau\},\qquad q_i=q(R_i).
\]
Thus $q_i\ge\tau\ge\rho$, and the $q_i$ are nonincreasing. The same weights are
used for every choice of $Z$.

\begin{lemma}\label{lem:blockcost}
For $1\le i\le m$ and $Z\in\mathcal Z$,
\begin{align}
 e_i(Z)&\le6q_i,\label{eq:ecost}\\
 h_i(Z)&\le|B_i|\tau+g_i(Z)q_i+4\rho .\label{eq:hcost}
\end{align}
\end{lemma}

\begin{proof}
We put $a_i=\max\{\tau,d_0-\lambda R_i\}\le q_i+\tau$. By
Lemma~\ref{lem:prefixinfo}, an isolated position costs at most $a_i+2\rho$
given $P_i$. For either orientation $xy$ of a star edge the same lemma gives
\begin{equation}\label{eq:edgecost}
 \imath(V_y\mid P_i,V_x)\le a_i+2\rho .
\end{equation}
In both assertions, a cost at most $\tau$ already suffices. If both marginal
costs of $V_x,V_y$ given $P_i$ exceed $\tau$, their joint cost is at most
$2a_i+2\rho$ by~\eqref{eq:prefixinfo}. Otherwise we name a cheaper endpoint
first and apply~\eqref{eq:edgecost} to its neighbor. This costs at most
$\tau+a_i+2\rho\le2a_i+2\rho$. Each marginal cost is bounded by the joint
cost, which proves~\eqref{eq:ecost}, since $2a_i+2\rho\le6q_i$. The argument
applies even to a star whose center has yet to appear in the prefix.

For~\eqref{eq:hcost}, a singleton is isolated or has its center already in
$P_i$, so its cost given $P_i$ is at most $a_i+2\rho$. If it is counted by
$g_i(Z)$, we use~\eqref{eq:extraobs} to add $Z$. Otherwise its cost given
$P_i,Z$ is at most $\tau$. Now let $B_i=\{x,y\}$. If both positions are counted
by $g_i(Z)$, the joint bound above and~\eqref{eq:extraobs} give
$2a_i+3\rho$. If only $y$ is counted, we name $x$ for at most $\tau$ and use
\[
 \imath(V_y\mid P_i,V_x,Z)\le\imath(V_y\mid P_i,V_x)+\rho\le a_i+3\rho .
\]
If neither is counted, both marginal costs given $P_i,Z$ are at most $\tau$.
Adding $V_x$ to the conditioning for $V_y$ costs at most $\rho$ more
by~\eqref{eq:extraobs}, so the joint bound is $2\tau+\rho$. Each case
implies~\eqref{eq:hcost}.
\end{proof}

\subsection{Summing over the blocks}
We now finish the proof of Lemma~\ref{lem:supported}. By uniformity of the
tuple and the chain rule,
\[
 \ln|\mathcal T|=\sum_{i=1}^m h_i,\qquad h_i=h_i(Z)+e_i(Z)-e_{i+1}(Z),
\]
where $e_{m+1}(Z)=0$. We set
\[
 w_i=\frac{h_i-|B_i|\tau-4\rho}{q_i} .
\]
It follows from~\eqref{eq:hcost} that
\begin{equation}\label{eq:wbound}
 w_i\le g_i(Z)+\frac{e_i(Z)-e_{i+1}(Z)}{q_i} .
\end{equation}
In particular $w_i\le|B_i|$, by taking $Z=*$. The $w_i$ may be negative. We fix
$j$ and choose one $Z$ attaining the minimum in $R_{j+1}$, and we use this same
$Z$ in~\eqref{eq:wbound} for every $i\le j$. Summation by parts
and~\eqref{eq:ecost} give
\begin{equation}\label{eq:partial}
\begin{aligned}
 \sum_{i=1}^jw_i
 &\le R_{j+1}+\frac{e_1(Z)}{q_1}
   +\sum_{i=2}^je_i(Z)\Bigl(\frac1{q_i}-\frac1{q_{i-1}}\Bigr)
   -\frac{e_{j+1}(Z)}{q_j}\\
 &\le R_{j+1}+6+6\sum_{i=2}^j(1-q_i/q_{i-1}) .
\end{aligned}
\end{equation}
The minimizing label can change with $j$. This causes no difficulty, because
the left side of~\eqref{eq:partial} is independent of $Z$.

We put $c=q(u)$ and $\Delta_i=R_{i+1}-R_i$, and we apply summation by parts once
more, now with the nonnegative weights $q_i-c$. More explicitly, we put
$v_i=q_i-c$ for $i\le m$ and $v_{m+1}=0$. Multiplying~\eqref{eq:partial} by
$v_j-v_{j+1}$ and summing over $j$ yields
\[
 \sum_{i=1}^mv_iw_i
 \le\sum_{i=1}^mv_i\Delta_i+6v_1+6\sum_{i=2}^mv_i(1-q_i/q_{i-1})
 \le\sum_{i=1}^mv_i\Delta_i+12v_1 ,
\]
where the last inequality uses $v_i(1-q_i/q_{i-1})\le q_{i-1}-q_i$. On
$[R_i,R_{i+1}]$ the excess of the left sum for $q-c$ over the integral is at
most $\Delta_i(q(R_i)-q(R_{i+1}))$. As $\Delta_i\le2$ and $R_{m+1}\le u$, the
total excess is at most $2v_1$. Also $v_1\le u\lambda$ and
$\sum_iw_i\le u$. We conclude that
\begin{equation}\label{eq:logT}
\begin{aligned}
 \ln|\mathcal T|
 &\le u\tau+4m\rho+cu+\int_0^u(q(t)-c)\,dt+14u\lambda\\
 &=\int_0^u\max\{2\tau,d_0-\lambda t\}\,dt+O(E_0).
\end{aligned}
\end{equation}

If $d_0\ge k\lambda+2\tau$, the integral in~\eqref{eq:logT} is exactly
$\Psi_{d_0}(u)$. Otherwise we claim that $\tau=O(\lambda+\ln k)$.
By~\eqref{eq:listparams}, $\tau=O(\lambda+\ln k+\ln(1+Y))$. This suffices when
$Y\le k\lambda$. In the other case $Y\le2d_0<2k\lambda+4\tau$, and substitution
gives $\tau=O(\lambda+\ln k+\ln(1+\tau))$, which proves the claim. Replacing
the integrand by $\ex{d_0-\lambda t}$ now costs at most $2u\tau=O(E_0)$.
Finally, the number of graphs on positions considered above is at most
$(1+u^2)^u$, whose logarithm is $O(k\ln k)$. Summing over these graphs proves
Lemma~\ref{lem:supported}.

\section{Three rounds}\label{fd:sec:three}

In this section we prove the lower bounds of Theorem~\ref{joint:thm:rate}
with an explicit three-round construction, and we record a second-moment
estimate for cliques in a fresh pool that is used several times below. The
construction fixes a clique of anchors, screens fresh vertices against it, and
exposes all pairs among the vertices that pass.

\begin{lemma}[Cliques in a fresh pool]\label{fd:lem:pool}
Let $W$ count the $v$-cliques in a fresh pool of $l$ vertices, where
$1\le v\le\min(k,l)$. Then
\begin{equation}\label{eq:poolvar}
 \frac{\Var W}{(\E W)^2}\le\sum_{t=2}^v\binom vt(v/l)^tb^{\binom t2}.
\end{equation}
In particular,
\[
 \ln\Pr(W>0)\ge-\Bigl[\lambda\binom v2-v\ln l\Bigr]_+-O(k\ln k).
\]
\end{lemma}

\begin{proof}
Two cliques meeting in at most one vertex use disjoint pairs. For two
independent uniform $v$-sets, the probability of an intersection of size $t$
is at most $\binom vt(v/l)^t$, and an intersection of this size saves
$\binom t2$ edges. This gives~\eqref{eq:poolvar}. The logarithm of
$(v^2/l)^tb^{\binom t2}$ is convex in $t$, so comparing the endpoints $0$ and
$v$ gives
\[
 \frac{\E W^2}{(\E W)^2}\le1+v\max\bigl\{1,(v^2/l)^vb^{\binom v2}\bigr\}.
\]
The probability bound follows by the Cauchy--Schwarz inequality.
\end{proof}

\begin{proof}[Proof of the lower bounds in Theorem~\ref{joint:thm:rate}]
If $h\ge k\lambda$, we expose all pairs in a pool of size
$l=\max\{k,\floor{e^h}\}$. This fits the budget and the board, and the
logarithm of the mean is
\[
 \ln\binom lk-\lambda\binom k2=kh-\lambda k^2/2+O(E_0)=F+O(E_0).
\]
Lemma~\ref{fd:lem:pool} gives the probability bound as well.

Suppose henceforth that $h<k\lambda$. If $h<20\ln k$, it suffices to test one
fixed $k$-set. Indeed $Y\le2h+\ln2$ and
\[
 0\le F+\lambda k^2/2\le kY+h^2/(2\lambda)=O(k\ln k),
\]
and both the mean and the success probability of this policy equal
$p^{\binom k2}$. We may thus assume $20\ln k\le h<k\lambda$, and we put
\begin{equation}\label{eq:threeparams}
 y=\min\{Y,k\lambda\},\qquad a=\floor{(y-h)/\lambda},\qquad j=k-a,\qquad
 l=\floor{e^h/k^4}.
\end{equation}
In the first round we expose a pool of $\ceil{k^3b^{a/2}}$ vertices and choose
an $a$-clique, whose vertices we call \emph{anchors}. If $a=0$, we use the
empty clique. In the second round we test every edge from the anchors to
$\ceil{2lb^a}$ fresh vertices and keep the first $l$ vertices joined to all
the anchors. In the third round we expose all pairs among these $l$ vertices.
The policy stops on either shortage.

The two initial pools together use at most $k^3e^{y/2}+2e^y/k^4+2\le N$
vertices. Since $a\lambda\le h+\ln2$, the three rounds use at most
$O(k^6e^h)$, $O(e^{2h}/k^3+k)$ and $O(e^{2h}/k^8)$ probes, respectively, and
their sum is at most $Q=e^{2h}$ for large $k$. In the first pool each term
of~\eqref{eq:poolvar} is at most $k^{-t}$. In the second round the expected
number of passing vertices is at least $2l$. Thus both preliminary rounds
succeed with probability $1-o(1)$, by Chebyshev's inequality and a binomial
tail bound.

Given these successes, the final pool is fresh, and each of its $j$-cliques
gives a different certified $k$-set. Since
$j\lambda=k\lambda-y+h+O(\lambda)$ and $\ln l=h+O(\ln k)$,
\begin{equation}\label{eq:threeexponent}
 \lambda\binom j2-j\ln l
 =\frac{(j\lambda-h)^2-h^2}{2\lambda}+O(E_0)
 =\frac{(k\lambda-y)^2-h^2}{2\lambda}+O(E_0)=-F+O(E_0).
\end{equation}
The expected count in this pool is $\binom ljp^{\binom j2}$, and taking
logarithms gives the lower bound for $\ln M_3$. Lemma~\ref{fd:lem:pool}
and~\eqref{eq:threeexponent} give the lower bound for $\ln P_3$.
\end{proof}

\section{The median budget}\label{fd:sec:median}

In this section we prove Theorem~\ref{fd:thm:main}. The lower bound follows
from Theorem~\ref{joint:thm:rate}. For $b\ge2$ the upper bound
$\theta_k\lambda+O(\ln k)$ uses the centered construction of
Section~\ref{sec:upper}, and for $1<b<2$ it uses the anchors and pool of
Section~\ref{fd:sec:three}. The bound for fixed $p$ uses a sequential
screening of candidates (Proposition~\ref{prop:sequential}).

\begin{proof}[Proof of Theorem~\ref{fd:thm:main}]
\smalltitle{Lower bound.}
A budget below $\binom k2$ cannot certify a $k$-clique. For larger budgets on
the infinite host, $Y=X+\ln2$, and replacing $Y$ by $X$ in $I$ changes it by at
most $k\ln2$. For $X=\tfrac23k\lambda-t$ with $t\ge0$, the resulting value is
\[
 \frac{(k\lambda-X)^2-X^2/4}{2\lambda}=\frac{kt}2+\frac{3t^2}{8\lambda}.
\]
By the upper bound of Theorem~\ref{joint:thm:rate}, success then has
probability $o(1)$ whenever $t\ge C(\lambda+\ln k)$ for a sufficiently large
absolute constant $C$. This proves the lower bound for any fixed target
probability in $(0,1)$.

\smalltitle{Upper bound for $b\ge2$.}
We use the centered construction with $s,\ell$ from the table in
Theorem~\ref{thm:main}. With $d=\theta_k-s$ and $u=s-d$, the value of
$\theta_k$ in~\eqref{eq:thetak} gives
\[
 0\le u\le2,\qquad u+2d=\theta_k,\qquad d=\frac{\ell-1}{2}-\frac{u}{\ell}.
\]
In the first round we expose all pairs in a pool of
$\ceil{8ekb^{(s-2)/2}}$ vertices and choose an $(s-1)$-clique of anchors. To
bound the chance of failure, we use Lemma~\ref{fd:lem:pool} for a $j$-clique
count in a pool of size $m$. When $m\ge8ejb^{(j-1)/2}$, the term
of~\eqref{eq:poolvar} for clique size $j$ and overlap $t\ge2$ is at most
\[
 \left(\frac{j}{8t}\right)^tb^{-t(j-t)/2}.
\]
For $t\le j/2$ this is at most $((j/8)2^{-j/4})^t$, and for $t>j/2$ it is at
most $4^{-t}$. Summing the two ranges gives $o(1)$ uniformly for $b\ge2$ as
$j\to\infty$. Taking $j=s-1$, the first round fails with probability at most
$1/12$ for large $k$.

In the second round we screen two disjoint fresh pools against the anchors to
collect $M_1=\ceil{b^u}$ centers and $L_1=\ceil{8e\ell b^{d+1}}$ leaves. The
pools have sizes $\ceil{32M_1b^{s-1}}$ and $\ceil{32L_1b^{s-1}}$, respectively, and each
shortage has probability less than $1/100$ by Chernoff's bound. In the third
round we test all center--leaf pairs, and in the fourth all pairs of leaves
with a common positive center. A witness is a clique on one center and $\ell$
leaves. These rounds certify every witness, which together with the anchors
gives a $k$-clique.

Conditional on the two screened pools, the center--leaf and leaf--leaf bits are
independent Bernoulli-$p$ variables. When two witnesses share $v\ge1$ leaves
and $c\in\{0,1\}$ centers, their contribution to the normalized variance of the
witness count is at most
\[
 \begin{aligned}
 M_1^{-c}\binom{\ell}{v}(\ell/L_1)^vb^{\binom v2+cv}
 &\le\left(\frac{\ell}{8v}\right)^v
 b^{-\frac{v(\ell-v)}{2}-cu+v(c-1+u/\ell)}\\
 &\le\left(\frac{\ell}{8v}\right)^vb^{-v(\ell-v)/2}.
 \end{aligned}
\]
The second inequality uses $0\le u\le2\le\ell$ for both values of $c$. When
$v=0$ the covariance is zero. Splitting at $v=\ell/2$ as in the anchor
estimate shows that the normalized variance is $o(1)$ uniformly for $b\ge2$.

The first three rounds cost $O(k^2b^{\theta_k})$ in total, using
$u+d+1=s+1\le\theta_k$ and $u\le d+1$. The expected fourth-round cost is at most
$M_1\binom{L_1}2p^2=O(k^2b^{\theta_k})$, since each pair of leaves is counted at
most once per common positive center in this upper bound. We abort if that
round would exceed twenty times the expectation bound. The total failure
probability is at most $1/12+2/100+o(1)+1/20<1/2$ for large $k$.

\smalltitle{Upper bound for $1<b<2$.}
We put $a=\floor{k/3}$ and $j=k-a$. In the first round we expose the pairs in a
pool of $\ceil{8k^2b^{(a-1)/2}}$ vertices and choose an $a$-clique. We set
$L_1=\ceil{8k^2b^{(j-1)/2}}$. In the second round we screen $\ceil{2L_1b^a}$
fresh vertices against the $a$-clique. At least $2L_1$ common neighbors are
expected, so the probability of finding fewer than $L_1$ is $o(1)$ by the
binomial tail bound. In the third round we expose all pairs among $L_1$ of
these neighbors.
For either clique size $v=a$ or $v=j$, the pool has size
$m\ge8k^2b^{(v-1)/2}$, and each term of~\eqref{eq:poolvar} is at most $8^{-t}$.
The normalized variance is therefore at most $\sum_{t\ge2}8^{-t}=1/56$, and
the three rounds succeed with probability greater than $1/2$. The three costs
are $O(k^4b^{a-1})$, $O(k^3b^{a+(j-1)/2})$ and $O(k^4b^{j-1})$, respectively.
All three exponents are at most $2k/3$. Since $2k/3-\theta_k$ is bounded and
$b<2$, the total cost is $O(k^4b^{\theta_k})$.

\smalltitle{Fixed density.}
For fixed $p$, Proposition~\ref{prop:sequential} below gives
\[
 f(K_k,p)=O_p\bigl(k^{4/3}b^{2(k-1)/3}\bigr),
\]
and together with the lower bound this shows $f(K_k,p)=b^{2k/3+O_p(\ln k)}$.
Finally, $\theta_k\le2k/3$ for every $k$, and $\lambda\ge\ln2$ for
$0<p\le1/2$. The two bounds therefore give
\[
 \frac{\ln f(K_k,p)}{k\lambda}=\frac23+O\Bigl(\frac{\ln k}{k}\Bigr)
 \qquad(0<p\le1/2).\qedhere
\]
\end{proof}

The lower bound also compares with the sparse exponent. Since
$\theta_k\le2k/3$, for every fixed $A>0$ and $2\le b\le k^A$ it gives
$f(K_k,p)\ge k^{-C_A}b^{\theta_k}$. The argument does not give an absolute
constant in place of $C_A$ for all $b\ge2$, which is the subject of
Question~\ref{q:joint}.

\subsection{Stopping at the first negative}
At fixed density one can reduce the polynomial factor in the upper bound by
screening candidates sequentially. Each candidate is tested against the anchors
only until its first negative reply, so a candidate costs $O_p(1)$ probes on
average, and this changes the optimal number of anchors.

\begin{proposition}\label{prop:sequential}
For each fixed $p\in(0,1)$ there is a policy with cap
$O_p(k^{4/3}b^{2(k-1)/3})$ that certifies a $k$-clique with probability
$1-o(1)$. Uniformly for $b\ge2$ the cap can be taken to be
$O(k^{4/3}b^{(2k-1)/3})$.
\end{proposition}

\begin{proof}
We take $a+j=k$ with $a$ and $j$ both of order $k$, to be chosen at the end,
and we put
\[
 L_v=\ceil{8ekb^{(v-1)/2}}\qquad(v=a,j).
\]
The policy has three steps. It finds an $a$-clique of anchors in a pool of
size $L_a$, screens fresh candidates against the anchors, and finds a
$j$-clique among the first $L_j$ candidates that pass.

\smalltitle{The two pools.}
A fresh pool of size $L_v$ contains a $v$-clique with probability $1-o(1)$.
Indeed, by Lemma~\ref{fd:lem:pool} the term for overlap $t$
in~\eqref{eq:poolvar} is at most
\[
 \Bigl(\frac{v}{8t}\,b^{-(v-t)/2}\Bigr)^t .
\]
For $t\le v/2$ the base is at most $vb^{-v/4}=o(1)$, and for $t>v/2$ it is at
most $1/4$.

\smalltitle{The screening.}
We screen $S=\ceil{2L_jb^a}$ fresh candidates against the anchors. Each test
of a candidate stops at its first negative reply, and the policy aborts before
exceeding $\ceil{2S/(1-p)}$ screening probes. To estimate the probability of
aborting, we first disregard the cap. Conditional on the anchors, the costs of
the $S$ candidates are independent and bounded by $a$, and each has mean
\[
 \sum_{i=0}^{a-1}p^i\le\frac1{1-p}.
\]
Chebyshev's inequality therefore bounds the probability of truncation by
$a^2(1-p)^2/S=o(1)$. Each candidate passes with probability $p^a$, so the
expected number of passing candidates is at least $2L_j$, and a binomial tail
bound shows that fewer than $L_j$ pass with probability $o(1)$. We may add
these two probabilities without conditioning on either event. Finally we
expose the internal pairs of the first $L_j$ passing candidates. They form a
fresh pool given the preceding history.

\smalltitle{The cost.}
The three steps cost at most a constant times $L_a^2$, $S/(1-p)$ and $L_j^2$
probes. Since $j=k-a$, these are
\begin{equation}\label{eq:sequentialcost}
 k^2b^{a-1},\qquad (1-p)^{-1}kb^{(k+a-1)/2},\qquad k^2b^{k-a-1}.
\end{equation}
Ignoring the factor $(1-p)^{-1}$, the last two terms agree at
\[
 a_0=\frac{k-1+2\log_bk}{3},
\]
where their common value is $k^{4/3}b^{2(k-1)/3}$. We round $a_0$ down if its
fractional part is at most $1/3$, and up otherwise. This increases either term
by at most a factor $b^{1/3}$. For large $k$ we have $a<j$, so the first term
of~\eqref{eq:sequentialcost} is no larger than the last.
\end{proof}

\section{Online Ramsey consequences}\label{fd:sec:ramsey}

In this section we prove Corollaries~\ref{fd:thm:ramsey}
and~\ref{joint:cor:fixed}. Painter colors each queried pair red with
probability $p$ and blue otherwise, independently, and Builder knows $p$ and
seeks a red $K_m$ or a blue $K_n$. As in the statement, $n$ denotes the larger
target size.

\begin{proof}[Proof of Corollary~\ref{fd:thm:ramsey}]
We put $z=t/m$ and $R=n/m$. Then $z\ge\ln2$ and
\[
 e^{-z}=1-e^{-z/R}\ge\frac{z}{R+z},\qquad z\le\ln(1+R/\ln2).
\]
In particular both $t/m$ and $t/n$ are $O(\ln n)$. We take the red and blue
probabilities to be $e^{-t/m}$ and $e^{-t/n}$. Each color determines the other,
so the argument for the lower bound of Theorem~\ref{fd:thm:main} applies to
either target under the same policy. For $\ln Q\le2t/3-C\ln n$, with $C$ large enough, each success
probability is $o(1)$, and a union bound suffices. A deterministic strategy
winning against every Painter would also win against this random Painter.

Conversely, for every $p$ at least one color has probability at least its
value in the preceding choice. We apply the upper bound of
Theorem~\ref{fd:thm:main} to that color. On the diagonal we independently thin
the more likely color to probability $1/2$ and apply
Proposition~\ref{prop:sequential}.
\end{proof}

\begin{proof}[Proof of Corollary~\ref{joint:cor:fixed}]
By Corollary~\ref{cor:allk}, the median budget for a red $K_m$ is of order
$p^{-\theta_m}$ at small $p$. For $m=3,4$ we take $p=n^{-3}$ for the lower
bound. Below $\binom n2$ probes a blue clique is impossible, and any red reply
has probability in total at most $O(1/n)$. For the upper bound we target red
if $p\ge1/n$, using monotonicity by independent thinning. Otherwise we build a
blue clique greedily, with each fresh candidate succeeding with probability at
least $(1-1/n)^n$ and costing at most $n$ probes, and we truncate at four times
the expected cost bound.

For $m\ge5$ we choose $c>0$ so that $2+2c<\theta_m$, and we target red for
$p\ge c\ln n/n$. Otherwise greedy blue extension costs in expectation at most
$n^2(1-p)^{-n}\le n^{2+2c}$, which suffices by truncation. For the lower bound
we take $p=C\ln n/n$ with $C>2\theta_m+2$ and
$Q=\floor{c'(n/\ln n)^{\theta_m}}$. For sufficiently small $c'>0$, four
independent repetitions of any red strategy of cap $Q$ remain below the red
median budget, so its success probability is less than $1-2^{-1/4}$. On the
relabeled board the expected number of true blue $n$-cliques is at most
$(2Q)^ne^{-p\binom n2}=o(1)$. The union bound proves the assertion.
\end{proof}

\section{The finite host}\label{fd:sec:finite}

In this section we prove Theorem~\ref{fd:thm:finite}. We fix $p\in(0,1)$ and
$0<\delta<2$, and we put $Q=\floor{N^\delta}$, $T=\log_bN$,
$\bar\delta=\min\{1,\delta\}$ and $A=\bar\delta+\delta/2$.

\begin{proof}[Proof of Theorem~\ref{fd:thm:finite}]
For the upper bound we take $k=\ceil{AT+C\ln T}$. If the output of a policy
has size at least $k$, we choose a $k$-subset by a fixed rule and test all its
missing pairs. This adds $O(T^2)$ probes. For the enlarged cap,
$X=\delta\lambda T+o(1)$ and $Y=\bar\delta\lambda T+O(1)$. Hence
\[
 I=\tfrac12\delta\lambda CT\ln T+O_{p,\delta,C}(T).
\]
The coefficient of $T\ln T$ in the error bound of
Theorem~\ref{joint:thm:rate} can be taken independently of $C$. For a
sufficiently large $C=C(p,\delta)$ the probability of outputting a true clique
of size at least $k$ therefore tends to zero uniformly over policies.

For the lower bound we take
\[
 a=\floor{(\bar\delta-\delta/2)T},\qquad j=\floor{\delta T-2\log_bT-c},
 \qquad k=a+j,
\]
and use the policy of Proposition~\ref{prop:sequential}. In its notation,
\[
 L_a^2=o(Q),\qquad L_j=O(b^{-c/2}N^{\delta/2}),\qquad
 S=O(b^{-c/2}N^{\bar\delta}).
\]
For each fixed $c$ these estimates hold for large $N$, with constants
independent of $c$. A sufficiently large $c$ thus fits both the vertex and the
query budgets, and the policy certifies a clique of size
$AT-2\log_bT-O_{p,\delta}(1)$ with probability tending to one. When
$\delta>1$, even $aS=o(Q)$, so all screening probes can be issued in one round.
For $\delta\le1$, reducing $a$ by $\ceil{\log_bT}$ makes this possible as well,
at the cost of that many vertices in the final clique. In both cases the
policy uses three rounds.
\end{proof}

\section{Designated pairs}\label{sec:designated}

In this section we extend Theorem~\ref{joint:thm:rate} to the counts $C_{k,r}$
of Section~\ref{sec:intro-sparse}, in which $r$ designated pairs need not be
positive. Let $m_0=\binom k2$ and $0\le r\le m_0$. We count on the relabeled
board of size $n$, including unused slots. This convention matters for
$r\ge k-1$, when a vertex incident only to designated pairs could have
infinitely many names. It does not change existence, since any such positions
can be filled with distinct labels outside the other positions of the witness.
We put $P^{(r)}=\sup_\pi\Pr_\pi(C_{k,r}>0)$, where $\pi$ ranges over policies
with hard cap $Q$, and
\[
 E_r=E_0+r\ln(ek^2/r),
\]
where the last term is zero at $r=0$.

\begin{theorem}\label{thm:designated}
Under the hypotheses of Theorem~\ref{joint:thm:rate},
\begin{equation}\label{eq:designatedprob}
 -\bigl[I-r\lambda\bigr]_+-O(E_0)\le\ln P^{(r)}\le-\bigl[I-r\lambda\bigr]_++O(E_r).
\end{equation}
If $Y+h\le k\lambda$, put $s=\max\{1,\floor{Y/\lambda}\}$. For
$r\le\binom{k-s}2$ we also have
\begin{equation}\label{eq:designatedmean}
 -I+r\lambda-O(E_0)\le\ln\sup_\pi\E_\pi C_{k,r}\le-I+r\lambda+O(E_r).
\end{equation}
Both lower bounds can be attained in at most three rounds.
\end{theorem}

\begin{proof}
For the upper bounds it suffices to prove~\eqref{eq:designatedmean}. Indeed,
if $Y+h>k\lambda$ then $I=0$. If $Y+h\le k\lambda$ but $r>\binom{k-s}2$, then
$I-r\lambda\le O(k\lambda)$, since $k-s=k-Y/\lambda+O(1)$. In both cases the
probability bound is trivial. We may assume $r\ge1$ by
Theorem~\ref{joint:thm:rate}. If $\lambda<r/k^2$, the deterministic bound
$C_{k,r}\le n^k\binom{m_0}r$ suffices, since $kY\le k^2\lambda<r$ and
$I\le k^2\lambda/2$.

\smalltitle{Thinning.}
Otherwise we set
\[
 \eta=\frac{r}{8k^2},\qquad \lambda'=\lambda-\eta\ge7\lambda/8,\qquad p'=pe^\eta .
\]
We run the policy on a host of density $p'$, independently retaining each
queried positive with probability $p/p'$. The policy sees only the thinned
replies, so its transcript has the original law. Let $Z$ count the true
$k$-cliques of the denser host with at most $r$ untested pairs at termination.
We condition on the thinned transcript and on the private randomness of the
original policy. A positive reply is genuine. A negative reply conceals a
positive edge with probability
\[
 \frac{p'-p}{1-p}\ge p\eta,
\]
and each untested edge is present with probability $p'$. These conditional
laws are independent over pairs, since the transcript restricts each queried
bit and its thinning coin separately. Each witness counted by $C_{k,r}$ thus
gives a set counted by $Z$ with conditional probability at least $(p\eta)^r$.
A set has at most $\binom{m_0}r$ designations. Writing $\E_p$ and $\E_{p'}$
for expectations on the hosts of density $p$ and $p'$, we obtain
\begin{equation}\label{eq:thinning}
 (p\eta)^r\E_pC_{k,r}\le\binom{m_0}r\E_{p'}Z .
\end{equation}

\smalltitle{Registration on the denser host.}
For this step the thinning coins may be included in the private randomness;
they were left random in deriving~\eqref{eq:thinning}. Every set counted by $Z$
reaches support size $s$. Otherwise at least $k-s+1$ vertices would remain
outside the support, with all pairs among them untested, and this would exceed
$r\le\binom{k-s}2$. We apply Lemma~\ref{lem:untested} at density $p'$ with
$T=\ceil{bk^4e^{k\eta}}$. We have $n(p')^s\le be^{k\eta}$, so the first term
of~\eqref{eq:Zs} is at most $\exp(-k^3(1+\lambda))$. Using
\eqref{eq:supportedmean} with $\lambda'$ in place of $\lambda$ gives
\[
 \ln\E_{p'}Z\le\max_{u\in\{s,s+1\}}\Bigl\{\frac{h^2}{2\lambda'}+(k-u)\ln T
 -\lambda'\binom{k-u}2\Bigr\}+O(E_0)\le-I+O(E_0+r).
\]
Indeed $h\le k\lambda$ and $k-u=k-Y/\lambda+O(1)$. Changing $\lambda$ to
$\lambda'$ in the two quadratic terms costs $O(k^2\eta)=O(r)$, and
$k\ln T=O(E_0+r)$. Substituting in~\eqref{eq:thinning} and using
\[
 \ln\binom{m_0}r+r\ln(1/\eta)=O\bigl(r\ln(ek^2/r)\bigr)
\]
proves the upper bounds.

\smalltitle{The lower bounds.}
For $Y+h>k\lambda$, the probability assertion follows from
Theorem~\ref{joint:thm:rate}. Suppose that $Y+h\le k\lambda$. When
$h<20\ln k$, we test a fixed $k$-set and designate $r$ of its pairs. The
probability that every other pair is positive is $p^{m_0-r}$, which suffices by
the calculation in Section~\ref{fd:sec:three}. Otherwise we use the
construction of Section~\ref{fd:sec:three} with the parameters
of~\eqref{eq:threeparams}. In the last pool we require a graph on $j$ positions
having $t=\ex{\binom j2-r}$ edges and maximum degree at most $2t/j+1$. Such a
graph exists. Indeed, we minimize the sum of squares of the degrees over graphs
with $t$ edges. If two degrees differ by at least two, the vertex of larger
degree has a neighbor, distinct from the other vertex, which the latter does
not have, and moving that edge decreases the sum of squares.

We use this graph in increasing label order on every $j$-set. Conditional on
the first two successes, the number $W$ of passing sets has mean
$\binom ljp^t$. Each passing set gives a witness with the $\binom j2-t$ missing
pairs designated. If $r>\binom j2$, then $t=0$, and the remaining
$r-\binom j2$ designations are taken among the certified pairs of the witness,
which is possible since $r\le m_0$. In the range of~\eqref{eq:designatedmean},
$a\le s$ gives $r\le\binom j2$. Thus~\eqref{eq:threeexponent} gives the claimed
mean, using one designation for each passing set. Two copies overlapping in $z$
vertices share at most $z(t/j+1/2)$ required edges. The argument of
Lemma~\ref{fd:lem:pool} gives
\[
 \frac{\E W^2}{(\E W)^2}
 \le\sum_{z=0}^j\binom jz(j/l)^zb^{z(t/j+1/2)}
 =\Bigl(1+\frac{jb^{t/j+1/2}}{l}\Bigr)^j .
\]
The logarithm of the right side is at most
$\ex{\lambda t-j\ln l}+O(E_0)\le\ex{I-r\lambda}+O(E_0)$. The probability bound
now follows from the Cauchy--Schwarz inequality.
\end{proof}

\part{Sparse density and fixed cliques}\label{part:sparse}

In this part we prove Theorem~\ref{thm:main} and the results on concentration,
multiple completions and success below the threshold stated in
Section~\ref{sec:intro-further}. Throughout, $k$ is fixed and $p\to0$. The
parameters $s$, $\ell$ and $\beta$ are those of Theorem~\ref{thm:main}, and
$C_k$, $C_{k,r}$ and $Q_*$ are as defined before it. Section~\ref{sec:threshold}
explains the argument informally and proves the upper bounds, and
Sections~\ref{sec:cut}--\ref{sec:base} prove the lower bound.
Sections~\ref{sec:tails}--\ref{sec:scale} prove the further results, and
Appendices~\ref{app:small} and~\ref{app:initial} extend the threshold to
$2\le k\le9$. We use the finite relabeling of Lemma~\ref{fd:lem:relabel} and
Remark~\ref{rem:relabel}, the tail estimates of Lemma~\ref{fd:lem:tails} and
the stopped exposure lemma, Lemma~\ref{lem:stopped}, throughout. In particular,
every appeal to deferred decisions is an instance of Lemma~\ref{lem:stopped}.

\section{Overview and the centered construction}\label{sec:threshold}
In this section we first describe the proof of the lower bound in
Theorem~\ref{thm:main} informally. We then prove the upper bounds of the
theorem, together with its statements on marked counts.

\subsection{How the lower bound works}\label{sec:synopsis}
We always fix $k$ before letting $p$ tend to zero. We describe the argument
at $k=11$, where $s=4$, $\ell=7$ and $\beta=41/6$; the other sizes differ only
in their parameters.

\smalltitle{A stopping rule.}
Consider a policy with a budget of order $b^{41/6}$. For each candidate
$11$-set, watch the graph of pairs inside the set that have already been
tested, ignoring all queries on other vertices. We stop watching the set at the
first time at which deleting any six of its eleven positions leaves at most
one isolated position. At that time we \emph{register} the set, provided every
reply inside it so far was positive. At least six pairs of a registered set
are still untested. If $h$ pairs are untested, the conditional probability
that they are all positive is $b^{-h}$. The main assertion,
Proposition~\ref{prop:prefix}, is that the expected number of registrations
with $h$ untested pairs is $O(b^h)$, uniformly over policies. Paying $b^{-h}$
for the untested pairs then shows that the expected number of certified
$11$-sets is bounded. Running independent copies of the policy within the
budget turns this bound into the linear estimate~\eqref{eq:mean}.

\smalltitle{Why the stopping rule helps.}
Suppose first that many registrations use the same few vertices at given
positions. We then fix these vertices, which we call \emph{pins}. The other
positions must have passed the corresponding test, with fewer deletions, at
an earlier time. We restrict the stream of queries to the common neighborhood
of the pins and bound the number of earlier registrations recursively. An
independent extra layer of random edges supplies any pairs to the pins that
were missing at the original registration, and a uniform incidence estimate
bounds the total length of the restricted streams, even for pins that are
chosen after the run.

Suppose instead that no small assignment of vertices is frequent. Then there
are many ways to choose registrations whose required pairs are disjoint. A
registered set can be described by the index of the query that introduces two
of its positions, or by the rank of a query among the queries at a vertex that
is already known. Each fresh required reply then supplies a factor $p$. If
many of these ranks are expensive, the corresponding vertices have large query
degrees, and so there are few candidates for them. We collect such positions
into groups. The number of joint assignments of a group decides whether the
group can be described cheaply.

\smalltitle{What may be used when a reply is charged.}
The proof charges a factor $p$ for each fresh required reply. This is valid
only if the reply is still fresh given everything that the description has
used. Three kinds of information are used.
\begin{itemize}
\item The policy always sees its own randomness and its actual replies. The
proof may also fix some cells of an independent board in advance. Such cells
supply no further factor $p$.
\item When describing a set by query ranks, the proof may inspect required
cells privately and return their values to the policy only when the policy
asks for them. A list of vertices is guessed by fixing its contents before the
replay. When there are many disjoint choices, a union bound over these guesses
is affordable.
\item When counting directly on the host, the proof exposes one block of
edges at a time, and a list may depend on the entire graph. The count is made
simultaneously for every possible description of the list, and the few
positive cells of high multiplicity are discarded.
\end{itemize}
For the upper tail in Section~\ref{sec:multi} we use a fourth device: a single
private yes-or-no answer on whether all remaining pairs of a registered set
are positive.

\smalltitle{Reading order.}
The proof of the lower bound starts in Section~\ref{sec:cut}.
Sections~\ref{sec:tools} and~\ref{sec:pins} handle the terms that need exact
constant factors. Sections~\ref{sec:profile}--\ref{sec:base} use strict
inequalities between exponents, which are verified in
Appendices~\ref{app:earlier} and~\ref{app:ineq}. The tail
bounds of Sections~\ref{sec:tails} and~\ref{sec:multi} are not needed for the
threshold. Section~\ref{sec:scale} gives the success probability below the
threshold, together with a limit on how far its law extends. Appendices~\ref{app:small}--\ref{app:reference} treat the small
sizes and list the notation.

\subsection{The centered construction}\label{sec:upper}
We now prove the upper bound $f(K_k,p)=O_k(b^\beta)$ and the lower bounds on
$\E C_{k,r}$ in Theorem~\ref{thm:main}. Put $d=\beta-s$ and $u=s-d$. The table
of Theorem~\ref{thm:main} gives
\begin{equation}\label{eq:balance}
 \beta+(\ell-2)d=\binom{\ell}{2},\qquad
 u+\ell(d+1)=\binom{\ell+1}{2},
\end{equation}
and in all three rows $u\ge0$, $d\ge1$ and $d+1>(\ell-1)/2$.
Example~\ref{ex:k8} describes the case $k=8$ of the following construction.
\begin{enumerate}[label=(\arabic*)]
\item \emph{Anchors.} Build an $(s-1)$-clique of anchors greedily. We test fresh
candidates against the anchors already built, and add a candidate when all
its replies are positive.
\item \emph{Screening.} From two disjoint pools of fresh vertices, keep
$\ceil{b^u}$ \emph{centers} and $\ceil{b^{d+1}}$ \emph{leaves}, where a vertex is
kept when it is adjacent to every anchor.
\item \emph{Cross tests.} Test every center against every leaf.
\item \emph{Leaf tests.} Test a pair of leaves when both are adjacent to a
common center.
\end{enumerate}
A \emph{witness} is a center together with $\ell$ leaves such that all pairs
among these $\ell+1$ vertices are positive. With the anchors, a witness forms a
certified $k$-clique.

\smalltitle{Success probability.}
The cross and leaf tests concern pairs inside and between the two pools of
kept vertices. These pairs were not used to select the pools, so their bits
form an independent board by Lemma~\ref{lem:stopped}. By~\eqref{eq:balance},
the expected number of witnesses is
\[
 \ceil{b^u}\binom{\ceil{b^{d+1}}}{\ell}p^{\binom{\ell+1}2}
 \asymp_k b^{u+\ell(d+1)-\binom{\ell+1}2}=1 .
\]
For the second moment, consider pairs of witnesses that share $c\in\{0,1\}$
centers and $v$ leaves. Relative to the square of the mean, they contribute a
term of order $b^{-cu-v(d+1)+\binom v2+cv}$. The exponent is convex in $v$. It
is nonpositive at $v=0$, since $u\ge0$, and at $v=\ell$, since
$d+1\ge(\ell-1)/2$ and by~\eqref{eq:balance}. Hence the second moment is at
most a constant times the square of the mean, and the Cauchy--Schwarz
inequality shows that a witness exists with probability bounded below.

\smalltitle{Cost.}
Geometric waiting times show that the anchors and the screening have expected
cost $O_k(b^\beta)$. The dominant term is the screening of the leaves, which
costs about $b^{s-1}$ queries for each of the $\ceil{b^{d+1}}$ leaves, that is
$b^{d+s}=b^\beta$ in total. The cross tests cost $b^{u+d+1}=b^{s+1}\le b^\beta$.
A pair of leaves is tested only if both leaves see a common center. Counting
the eligible centers for each pair shows that the expected number of leaf tests
is of order at most $b^{u+2(d+1)-2}=b^\beta$. We truncate the construction at a
sufficiently large constant times $b^\beta$. By Markov's inequality the
truncation keeps a positive success probability, and a fixed number of
independent repetitions on disjoint vertex sets gives success probability at
least $1/2$ within a hard cap $O_k(b^\beta)$.

\smalltitle{Sharpness for the marked counts.}
Fix $0<\alpha\le1$. To fit the cap $\floor{\alpha b^\beta}$, reduce the number
of leaves to $\floor{cb^{d+1}}$ for a sufficiently small fixed $c>0$. The
anchors, the screening of the centers and the cross tests cost $o(b^\beta)$ in
expectation. By the binomial tail bound of Lemma~\ref{fd:lem:tails}, with
probability tending to one at most $\ceil{2cb^\beta}$ leaf candidates suffice,
each costing at most $s-1$ tests, and every center sees at most $2cb^d$ leaves.
On this event the leaf tests cost $O_k(c^2b^\beta)$. Truncating at
$\floor{\alpha b^\beta}$ therefore loses only probability $o(1)$, and the second
moment argument above still gives a positive success probability.

Now let $1\le r\le2(\ell-s)$. For each center and each unordered set of $\ell$
leaves, designate $r$ pairs of leaves by a fixed rule on the leaf indices. Such
a configuration contributes to $C_{k,r}$ when all its other pairs are positive.
By~\eqref{eq:balance}, the expected number of such configurations before
truncation has order $b^r$. Their variance is $o(1)$ times the square of the
mean. Indeed, the same overlap exponents bound the normalized contributions,
since two configurations that share $v$ leaves and $c'\in\{0,1\}$ centers share
at most $\binom v2+c'v$ required pairs. At $v=0$ the configurations are
independent. For $0<v<\ell$ the exponent is negative by strict convexity. At
$v=\ell$ it is strictly negative for different centers, since $d+1>(\ell-1)/2$,
and it equals $-r$ for identical configurations. Every configuration gives a
different marked set, because the pools are disjoint. Chebyshev's inequality
and the truncation estimate give $C_{k,r}\ge cb^r$ with probability tending to
one, simultaneously for the finitely many positive values of $r$.

\section{A cut in the query order}\label{sec:cut}
In this section we define the cut at which a candidate clique is registered,
state the main estimate of the lower bound, Proposition~\ref{prop:prefix}, and
deduce Theorem~\ref{thm:main} from it. The proof of the proposition occupies
Sections~\ref{sec:tools}--\ref{sec:base}.

\subsection{Boards and levels}
A \emph{board} is a set of labels with independent Bernoulli-$p$ bits on its
unordered pairs, which we call \emph{cells}. The \emph{stream} on a board is
the sequence of actual queries on that board, in order, possibly stopped
adaptively. Independent auxiliary randomness may be used at any time; in
particular, queries outside the board, in an independent larger board, can be
simulated by such randomness.

The proof is an induction on a level $1\le i\le s$. At level $i$ we put
\[
\begin{gathered}
 j=s-i,\qquad n=\ell+i,\qquad w=d+i,\qquad g=2w-\beta=2i-u,\\
 c_i=s+i-2,\qquad T=c_i-1+\ind_{\{k=10,\ i\ge2\}},\\
 B_v=v(d-1)+\frac{v(v-1)}2,\qquad
 \Delta(r)=r(\ell-d)-\binom{r+1}{2}.
\end{gathered}
\]
Level $i$ concerns tuples of $n$ positions on a board of about $b^w$ labels,
and $j$ is the number of positions that have been removed from the top level
$i=s$, where $n=k$ and $w=\beta$. The number $c_i$ controls the cut, and $T$
will limit the number of positions deleted when query ranks are used. From
\eqref{eq:balance} one obtains the identities
\begin{equation}\label{eq:B}
 \beta+(n-2)w-\binom n2=B_i,\qquad
 \binom n2-rw-\binom{n-r}{2}=\Delta(r).
\end{equation}
They continue to hold when $i$, $n$ and $w$ are decreased by the same integer,
provided $B_v$ is read as the polynomial above for every integer $v$.

\subsection{The cut and the holes}
A \emph{tuple} is an injection of $n$ ordered positions into the labels. Its
\emph{internal order} is the order in which the policy queries the pairs inside
the tuple; queries involving other labels are ignored.

\begin{definition}[Cut and registration]\label{def:cut}
The \emph{cut} of a tuple at level $i$ is the first query in its internal order
after which, in the graph of queried pairs inside the tuple, deleting any
$c_i$ positions leaves at most one isolated position. The tuple
\emph{registers} at its cut if every queried pair inside it up to the cut has a
positive reply.
\end{definition}

Fix one possible internal order up to the cut. Its graph $F$ of queried pairs
is the \emph{required graph}, and the
$h=\binom n2-|E(F)|$ pairs of the tuple that are not in $F$ are its
\emph{holes}. A tuple that registers with this order does so exactly once, and
its replies after the cut are unrestricted.

If deleting some set of fewer than $c_i$ positions left two isolated
positions, we could extend the deletion to $c_i$ positions while avoiding
those two. So at the cut, every deletion of at most $c_i$ positions leaves at
most one isolated position. Just before the cut, on the other hand, some
deletion of $c_i$ positions left two isolated positions $x$ and $y$. Neither
of them had a queried pair to the other $n-c_i-1$ remaining positions, and the
cut adds only one pair. Counting the holes at $x$ and $y$, and the holes inside
a set $I$ of $n-1$ positions that contains one of them, gives
\begin{equation}\label{eq:holes}
   h\ge2(n-c_i)-4\ge 2s-2,\qquad h(I)\ge n-c_i-3\ge s-2
                    \quad(|I|=n-1),
\end{equation}
where $h(I)$ counts the holes inside $I$. The second inequality in each pair
holds because $n-c_i=\ell-s+2$ and $\ell-s\ge s-1$ in all three rows.

We say that an estimate holds with \emph{high confidence} if, for each
prescribed $A>0$, its failure probability is $O_A(b^{-A})$, where the constants
may depend on $A$. This is meant for each policy separately. Statements that
concern only an independent board may also be made simultaneously over
specified families of sets or weights.

\subsection{The main estimate and the deduction of the threshold}
The following proposition is the main estimate of the lower bound.

\begin{prop}[Local prefix count]\label{prop:prefix}
Let $1\le i\le s$, and consider a policy on a board of at most $C_0b^w$ labels.
Let $m\le 2b^\beta$ be the actual length of its stream and put $M_0=m+b^w$.
Then, for each possible internal order up to the cut, with high confidence
the number of tuples that register with this order is
\begin{equation}\label{eq:local}
                        O(M_0 b^{h-\beta}),
\end{equation}
where $h$ is the number of holes of the order. The implicit constant may depend
on $k$, $C_0$ and the confidence exponent $A$.
\end{prop}

At the top level $i=s$ we have $n=k$ and $w=\beta$, and
Proposition~\ref{prop:prefix} bounds the registrations of $k$-sets.

\begin{proof}[Proof of Theorem~\ref{thm:main}, assuming Proposition~\ref{prop:prefix}]
Put $N=\floor{b^\beta}$. The upper bounds of the theorem were proved in
Section~\ref{sec:threshold}, so it remains to prove~\eqref{eq:mean}. We proceed in
four steps.

\emph{Step 1: a finite board.} Consider first a policy of cap $2N$. By
Lemma~\ref{fd:lem:relabel} and Remark~\ref{rem:relabel}, we may relabel its
vertices by first appearance and work on a board of $4N$ labels, with the same
joint law of the transcript, also under stopping and private randomization.
Every position of a set counted by $C_{k,r}$ appears in the transcript, because
$r\le2(\ell-s)<k-1$. The labels are allocated in advance, so a tuple may
register even before its last label has appeared in a query.

\emph{Step 2: untested designated pairs.} We first count the marked sets that,
at some time, have all their non-designated pairs certified and all $r$
designated pairs still untested. Such a set has passed its cut at level $s$.
Indeed, two isolated positions after deleting $c_s$ positions would require at
least $2(k-c_s)-3=2(\ell-s)+1>r$ untested pairs. All queries up to the cut were
positive, so the set registered. At a registration with $h$ holes, choose $r$ of
the holes to be the designated pairs. The other $h-r$ holes are still
unqueried, so by Lemma~\ref{lem:stopped} they are all positive with conditional
probability $p^{h-r}$. By Proposition~\ref{prop:prefix} with $w=\beta$, applied
with a confidence exponent larger than the degree of the trivial polynomial
bound on the number of tuples, the expected number of registrations with each
order is $O_k(b^h)$. Summing over the finitely many orders and choices of holes,
and counting simultaneous registrations separately, gives $O_k(b^r)$ marked sets
of this kind. The payment $p^{h-r}$ is made in the ordinary history, before the
bound on the count is applied.

\emph{Step 3: arbitrary replies on the designated pairs.} To allow the
designated pairs to be queried, with any replies, we simulate the given
policy. At each query of the simulated policy we decide, independently with
probability $1/2$, either to query the real pair or to return an independent
simulated reply. By deferred decisions on every fresh pair, the whole
simulated transcript has the original law and is independent of these
decisions. Conditional on the simulated transcript, each marked set counted by
$C_{k,r}$ has probability at least $2^{-\binom k2}$ that every required query
was real and every queried designated pair was simulated. In that case it is
counted in Step~2 for the real stream, whose cap is at most $2N$. By linearity,
$\E C_{k,r}\le C_0(k)b^r$ for every policy of cap $2N$.

\emph{Step 4: linearity in the expected length.} Now take a policy of cap
$Q\le N$ and mean length $\mu=\E Q_*>0$; if $\mu=0$ the count vanishes. Prepare
$\ceil{N/(2\mu)}$ independent copies of the policy on disjoint labels, and start
each copy if the total number of queries used so far is at most $N$. Every
started copy finishes within the deterministic overall cap $2N$. The sum of the
full lengths of the earlier copies has mean at most $N/2$, so by Markov's
inequality each copy starts with probability at least $1/2$, and this decision
is independent of the copy itself. The total count of the combined policy is at
least the sum of the counts of the started copies, so
\[
                   \frac{N}{4\mu}\,\E C_{k,r}\le C_0(k)b^r .
\]
This gives~\eqref{eq:mean} with $C(k)=8C_0(k)$ for large $b$. Finally, if
$Q\le\alpha b^\beta$ with $\alpha<1/(3(C(k)+1))$, then Markov's inequality
gives success probability below $1/3$, so $f(K_k,p)=\Omega_k(b^\beta)$.
\end{proof}

The bound also applies to a policy without a cap. Truncate it at $N$ queries.
The probability that it continues past this point is at most
$\E\min(Q_*,N)/N$, and so
\[
   \Pr(\text{the policy ever certifies a }K_k)
                \le (C(k)+2)\,b^{-\beta}\,\E\min(Q_*,N).
\]

\subsection{Why the cut can be repeated}
The recursion rests on the following observation. Fix $l\le i$ of the
positions of a registered tuple, and call them \emph{pins}. If $l<i$, then by
the time of the original cut the other $n-l$ positions have already passed the
cut of level $i-l$, which uses $c_i-l=c_{i-l}$ deletions: any deletion of
$c_{i-l}$ outside positions, together with the $l$ pins, is a deletion of $c_i$
positions. If $l=i$, the other positions span at least one required pair. This
allows us to pass to a smaller board, even when many of the queries among the
other positions were made before the pins were chosen.

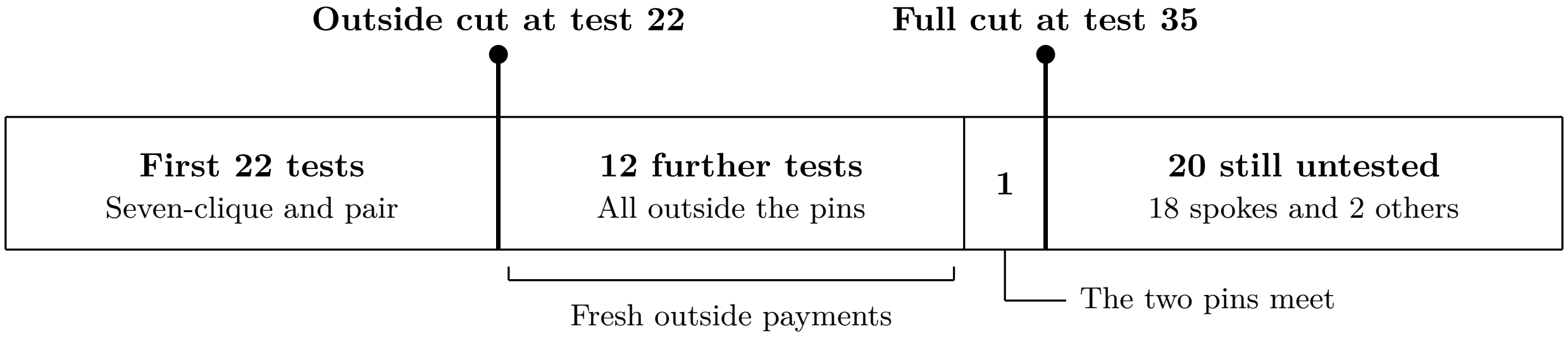
\begin{figure}[ht]
\centering
\resizebox{.99\linewidth}{!}{%
  \setlength{\unitlength}{1bp}%
  \begin{picture}(460,118)
    \rmfamily
    \linethickness{.6bp}
    \put(1,39){\line(1,0){458}}
    \put(1,78){\line(1,0){458}}
    \put(1,39){\line(0,1){39}}
    \put(283,39){\line(0,1){39}}
    \put(459,39){\line(0,1){39}}
    \put(149,30){\line(1,0){131}}
    \put(149,30){\line(0,1){4}}
    \put(280,30){\line(0,1){4}}
    \put(295,24){\line(0,1){15}}
    \put(295,24){\line(1,0){18}}
    \linethickness{1.25bp}
    \put(146,39){\line(0,1){57}}
    \put(307,39){\line(0,1){57}}
    \put(146,96){\makebox(0,0){\large\(\bullet\)}}
    \put(307,96){\makebox(0,0){\large\(\bullet\)}}
    \footnotesize
    \put(146,107){\makebox(0,0){\bfseries Outside cut at test 22}}
    \put(307,107){\makebox(0,0){\bfseries Full cut at test 35}}
    \put(73.5,64){\makebox(0,0){\bfseries First 22 tests}}
    \put(214.5,64){\makebox(0,0){\bfseries 12 further tests}}
    \put(295,58.5){\makebox(0,0){\bfseries 1}}
    \put(383,64){\makebox(0,0){\bfseries 20 still untested}}
    \scriptsize
    \put(73.5,50.5){\makebox(0,0){Seven-clique and pair}}
    \put(214.5,50.5){\makebox(0,0){All outside the pins}}
    \put(383,50.5){\makebox(0,0){18 spokes and 2 others}}
    \put(214.5,19){\makebox(0,0){Fresh outside payments}}
    \put(317,24){\makebox(0,0)[l]{The two pins meet}}
  \end{picture}%
}
\caption{An order on eleven positions with two pins. The bars show
successive parts of the internal order, with other probes suppressed.
The outside registration pays for twelve still fresh outside pairs
required through the full cut.}
\label{fig:cut}
\end{figure}

Figure~\ref{fig:cut} shows an example with eleven positions and two pins.
First a clique on positions $1$ through $7$ is tested, and then the pair
$\{8,9\}$. These nine positions have now passed the cut with four deletions.
Next every other pair among the nine is tested except $\{1,8\}$ and $\{2,9\}$.
The two pins, positions $10$ and $11$, are still isolated. Testing the pair
$\{10,11\}$ reaches the full cut with six deletions. The $h'=14$ holes at the
first cut become two holes among the outside positions and eighteen missing
pairs to the pins at the full cut. The argument also works when some of the
pairs to the pins are tested earlier in the order.

\section{Tools for counting adaptive probes}\label{sec:tools}
In this section we collect the tools used in the proof of
Proposition~\ref{prop:prefix}. They are a moment bound for the number of copies
of a required graph in the host (Lemmas~\ref{lem:moment}
and~\ref{lem:lstar}), two incidence estimates between families of label sets
and their common neighborhoods (Lemmas~\ref{lem:sparse} and~\ref{lem:column}),
and a replay principle that converts a description of a family of registered
tuples into a probability bound (Section~\ref{sec:replay}). Throughout, all
graph sizes and numbers of roles are bounded in terms of $k$, and the number of
available labels is polynomial in $b$. We use $O$ and $\lesssim$ with the
convention of Section~\ref{sec:common}.

\subsection{Moments and weighted common neighborhoods}
Fix a level $i$, a board of $O(b^w)$ labels, and an internal order with
required graph $F$ on $n$ positions and $h$ holes. A \emph{host copy} of $F$ is
an injection of the positions into the labels under which every edge of $F$ is
present in the host.

\begin{lemma}[Moment bound]\label{lem:moment}
Fix a set of positions and labels for them, called \emph{pins}. With high
confidence, the number of host copies of $F$ that extend this assignment is at
most
\begin{equation}\label{eq:moment}
 (\log b)^{O(1)}\, b^{h-\min_I(\Delta(n-|I|)+h(I))},
\end{equation}
where $I$ runs over the sets of positions that contain the pinned positions.
If the minimum is attained only by the set of pinned positions, and every
larger $I$ exceeds it by a fixed positive amount, then the factor
$(\log b)^{O(1)}$ can be omitted.
\end{lemma}

\begin{proof}
We take a moment of order $\ceil{\log b}$, and expand it as a sum over sequences of
$\ceil{\log b}$ copies. When a copy is added to the sequence, let $I$ be the set
of its positions whose labels have already appeared, including the pins. The
choice of $I$ and of these labels costs at most a power of the moment order.
Each other position has $O(b^w)$ choices of label, and each required edge that
meets a new label costs a factor $p$. There are $n-|I|$ new labels, and the
required edges meeting them number $\binom n2-\binom{|I|}2-(h-h(I))$. By the
second identity in~\eqref{eq:B}, the exponent contributed by the new copy is
therefore $h-(\Delta(n-|I|)+h(I))$. Markov's inequality, with a sufficiently
large constant, and a union bound over the polynomially many assignments of the
pins prove the bound. Under the extra hypothesis, the term in which only the
pinned labels are old has a constant coefficient in the moment, and every other
term is smaller by a fixed power, so no logarithmic factor is lost.
\end{proof}

The same reasoning works on independent internal cells with fixed lists of
candidates, of sizes $O(b^{W+e_v})$ with $e_v\ge0$. One then uses $W$ as the
board exponent and charges $\sum_ve_v$ over the positions that are not pinned.

The following lemma evaluates the minimum in~\eqref{eq:moment}. Put
\[
       L_*=\begin{cases}2s-1&\text{if }k=3q+1,\\2s-3&\text{otherwise}.\end{cases}
\]

\begin{lemma}\label{lem:lstar}
At level $i$, the minimum in~\eqref{eq:moment} is at least $s$ when $|I|\ge
i+1$, and at least $L_*$ when $|I|\ge i+2$. In all three rows $L_*\ge s+1$.
\end{lemma}

\begin{proof}
By~\eqref{eq:balance}, the values of $\Delta(n-l)$ at
$l=i+1,i+2,n-2,n-1$ are
\[
 s,\qquad \beta-1,\qquad 2(\ell-d)-3,\qquad \ell-d-1 .
\]
The function $\Delta$ is concave, so for $i+2\le l\le n-2$ the value
$\Delta(n-l)$ is at least the smaller of the second and third values. For
$|I|=n-1$ we add the bound $h(I)\ge n-c_i-3$ of~\eqref{eq:holes}, and for
$|I|=n$ the bound $h\ge2(n-c_i)-4$. In the first row $n-c_i=s+3$. Comparing
these values in each row gives the stated bounds. Finally $L_*\ge s+1$, since
$s\ge3$ in the first row and $s\ge4$ in the other two.
\end{proof}

Let $\Gamma$ denote the host graph. For distinct labels $c,z$ put
\[
 H_{cz}=\ind_{\{cz\in\Gamma\}}+p,
\]
with $H_{cc}=0$, and for a set $P$ of labels put
$H_P(z)=\prod_{c\in P}H_{cz}$. The added $p$ lets us allow an absent edge at a
cost of at most a factor $b$, since $H_{cz}\ge p$ off the diagonal. For a
bounded number $l<w$ of fixed labels, their common neighborhood has size
$O(b^{w-l})$ by a binomial tail bound, simultaneously for all choices of the
labels, and also after adding an independent layer of edges of density $p$. By
expanding the product, the same order bounds $\sum_zH_P(z)$.

We often add such an independent layer and later remove it. A product of $f$
weights $H$ on distinct cells is at most $2^f$ times the conditional probability
that all $f$ pairs are present in the union of the host and the layer. An
estimate that holds simultaneously over arbitrary choices on the enlarged board
can therefore be transferred to each choice on the original board. If the
failure probability on the joint space is $O(b^{-2A})$, then the conditional
failure probability given the original board is at most $b^{-A}$, except on an
event of probability $O(b^{-A})$. We take $A$ large enough that the trivial
polynomial bound on the failure event is harmless. The same argument applies to
the lower bound $p^f$ on the probability that the layer supplies $f$ missing
edges. We refer to this procedure as \emph{integrating the layer}.

The next lemma bounds the incidences between a sparse family of label sets and
the common neighborhoods of its members.

\begin{lemma}[A cut for sparse families]\label{lem:sparse}
Fix $l\ge1$, $\eta>0$ and $0<\epsilon<\eta/2$. With high confidence the
following holds simultaneously for every family $\mathcal P$ of $e$ distinct
$l$-sets of labels in which each $v$-set, $1\le v<l$, is contained in at most
$b^{l-v-\eta}$ members, and for every vector $(a_z)$ with $0\le a_z\le A$ and
total $m'$:
\begin{equation}\label{eq:sparse}
 \sum_{P\in\mathcal P}\sum_z a_z H_P(z)
          \lesssim Ae+m'+b^\epsilon p^l e m'.
\end{equation}
\end{lemma}

\begin{proof}
We first prove the bound with $H$ replaced by indicators of an edge set of
density at most $2p$, and with $a$ the indicator of a set $Z$ of columns. For
$l>1$ we use induction on $l$. For a label $c$, the \emph{link} of $c$ consists
of the sets $P\setminus\{c\}$ with $c\in P\in\mathcal P$. It has $e_c\le
b^{l-1-\eta}$ members and satisfies the same hypothesis with $l-1$. Consider
the columns that see more than a sufficiently large constant $K$ members of the
link. Applying the induction hypothesis to this set of columns, and absorbing
the terms proportional to its size by $b^\epsilon p^{l-1}e_c=o(1)$, shows that
these columns carry $O(e_c)$ incidences in total. We remove every incidence
$(P,z)$ that is exceptional in this way for some $c\in P$; this removes $O(e)$
incidences.

In each remaining incidence, each of its $l$ cells belongs to at most $2K$
incidences, counting both orientations. For $l=1$ this holds directly, without
a removal. For fixed nonempty $\mathcal P$ and $Z$, the expected number of
unordered families of $v$ incidences with disjoint cells is at most
$(2^lp^le|Z|)^v/v!$, even without the filter. We take $v=\ceil{C(e+|Z|)}$. If the
number of retained incidences exceeds a sufficiently large multiple of
$e+|Z|+b^\epsilon p^le|Z|$, then greedy selection retains at least half of the
options at every step, and Markov's inequality bounds the probability of this
event by $(C_lb^{-\epsilon})^v$, apart from the exceptions of the induction.
We first choose $C$ large enough to pay for the $b^{O_l(e+|Z|)}$ descriptions
of $\mathcal P$ and $Z$ and for the desired confidence, and then the multiple
for the greedy argument. This proves the bound for indicators. For the weights
$H$ we integrate the layer, and for general vectors $a$ we integrate the bound
for sets over the superlevel sets of $a$.
\end{proof}

The second incidence estimate controls the first time at which a set exceeds a
threshold in an ordered column.

\begin{lemma}[First excess in an ordered column]\label{lem:column}
Order the columns $z$ in any way, and take weights as in
Lemma~\ref{lem:sparse}. For an $l$-set $P$, write $d_v(P)$ for the weighted sum
of $H_P(z)$ over the first $v$ columns, and $d(P)$ for the total. Let
$L_0,\ldots,L_l$ be positive thresholds such that, for a fixed $0<\xi<1$,
\[
      L_0\ge m',\qquad L_j\ge b^\xi A,\qquad
      L_j\ge b^\xi p L_{j-1}\qquad (1\le j\le l).
\]
Let $\mathcal P$ consist of the $l$-sets $P$ for which, at some place $v$,
$d_v(P)\ge L_l$ while $d_v(R)<L_{|R|}$ for every nonempty proper subset
$R\subset P$. With high confidence, simultaneously for all such inputs,
\begin{equation}\label{eq:column}
        \sum_{P\in\mathcal P} d(P)\lesssim m',\qquad
               |\mathcal P|\lesssim m'/L_l .
\end{equation}
\end{lemma}

\begin{proof}
For $l=1$ apply Lemma~\ref{lem:sparse} with a tilt $\epsilon<\xi/4$, and absorb
the first and last terms of~\eqref{eq:sparse} using $|\mathcal P|L_l\le\sum
d(P)$. For the induction step, fix a nonempty $u$-set $R$ with $u<l$, and stop
the column just before $d_v(R)$ first reaches $L_u$, or at its end. Every member
of $\mathcal P$ that contains $R$ qualified within this prefix. We give the
columns the weights $a_zH_R(z)$, and use the thresholds $L_u,\ldots,L_l$. By the
minimality in the definition of $\mathcal P$, the link of $R$ qualifies in
these tests. The new maximum weight is at most $2^uA$, so the hypotheses hold
with $\xi/2$ in place of $\xi$. The induction hypothesis shows that the link has
at most $O(L_u/L_l)=O(b^{(l-u)(1-\xi)})$ members. Hence Lemma~\ref{lem:sparse}
applies with $\eta=\xi/2$ and a tilt below $\xi/4$, and the terms are absorbed
as before. The argument is deterministic on the simultaneous events of the
previous lemma, so it needs no union bound over orderings or real weights. In
particular, \eqref{eq:column} bounds the full sums $d(P)$, even if a smaller
subset exceeds its threshold later.
\end{proof}

\subsection{Replaying a family of successful prescriptions}\label{sec:replay}
We use a deterministic decoder to count registered tuples. The policy
runs throughout on its actual replies. An \emph{offer} is a choice that
can be enumerated from the actual history and a grant of board cells
revealed to the proof. An offer may use the address of the proposed query
before its reply. Order all offers deterministically, including offers
between queries.

A \emph{prescription} fixes ordinals for these offers, names from visible
lists, or later query ranks. A prescription is a code for the decoder, so
each complete code can recover at most one tuple on a given run. A bound
on the number of options is enforced by truncation. If such a bound is
established on a high-confidence event, the count below applies to the
truncated decoder without conditioning on that event.

\begin{lemma}[Replay bound]\label{lem:replay}
Fix a set of board cells as a grant, independently of the board bits,
and fix the decoder, its other inputs and a set of at most $A_0$ possible
prescriptions, all before any bit outside the grant is inspected. Decode $v$ ordered prescriptions on the same run,
in chronological order with deterministic ties. A prescription is
successful only if it recovers a tuple and pays for $f$ positive cells
outside the grant. Each payment must specify a cell using only the
enlarged history and must occur before the cell is revealed in that
history. Reject an invalid or unfinished prescription or any attempted
payment for an already exposed cell.

Suppose each counted tuple can be recovered by a prescription and each
ordered family of $v$ tuples with disjoint required cells outside the
grant can be replayed together. Then the expected number of such ordered
families is at most
\begin{equation}\label{eq:replay}
                             (A_0p^f)^v .
\end{equation}
\end{lemma}

\begin{proof}
Fix the private tape and condition on the values of the grant.
The enlarged history starts with this information and includes every
ordinary reply and every private inspection as it occurs. At each
ordinary query, return the cached value if the cell has already been
inspected. Otherwise reveal its bit. The address of every new
inspection, ordinary or private, is determined by the information
available just before it. By deferred decisions, each unexposed cell
has its original Bernoulli-$p$ law at that point, jointly with the other
unexposed cells.

For a fixed ordered list of prescriptions, its success requires at
least $vf$ distinct payments. Conditional on the enlarged history just
before the next payment, the chosen cell is positive with probability
$p$. If there is no next payment, the prescribed number cannot be
reached. Iterating this bound at the successive payment times gives
probability at most $p^{vf}$ of decoding the entire list successfully.
Each such list recovers at most one ordered family, since the decoder
is deterministic. Sum over the at most $A_0^v$ lists, then average over
the tape and the grant.
\end{proof}

For the decoders below, a private inspection can be postponed until
the relevant query is proposed. A late offer may use specified positive
replies in the actual history and pay only for cells that are still
fresh. To replay disjoint tuples together, all offer ordinals are
computed from the actual history, the fixed inputs and the grant.
Other prescriptions' inspections may cause a rejection for reuse.
They do not renumber any offers or change the policy's replies. When
an introduction specifies an endpoint by its rank, no earlier required
query of that projection has used the new endpoint. The decoder can
therefore use its first required query to identify it. In each
application the prescribed ranks and names recover the tuple, and the
checks use the fixed required order.

\smalltitle{From families to counts.}
Suppose that a family of $M$ registered tuples uses each required cell outside
the grant in at most a fraction $\delta_0$ of its members. Then it supplies at
least $(M/2)^v$ ordered families of $v$ members with disjoint required cells,
whenever $O_k(v\delta_0)=o(1)$; the same greedy argument applies to a bound for
each pair of positions, by summing a bounded number of fractions. Taking
$v=C\ceil{\log b}$ in~\eqref{eq:replay}, Markov's inequality gives the count
bound $M=O(A_0p^f)$ with any polynomial confidence, provided the reuse is
polynomially small. Lists chosen after the run are handled as follows. On a
board of polynomial size, deterministic lists of total length $b^{L+o(1)}$
have at most $\exp(b^{L+o(1)})$ possible descriptions. If the reuse is at most
$b^{-L-2\epsilon}$, we take $v=\ceil{b^{L+\epsilon}}$, and Markov's inequality
in~\eqref{eq:replay} then permits a union bound over all lists. We use this form
with a fixed power saving in the base. It allows lists to be selected after the
run without using them as information at a fresh query of the actual policy.

\smalltitle{Grants used below.}
The grants are either the cells incident to fixed labels, or all cells
touching a fixed color class of labels. For the latter we fix a deterministic
family of $O(\log b)$ colorings of the labels such that each injection of the
bounded set of roles receives its prescribed distinct colors in a constant
fraction of the colorings. Such a family exists by independent sampling, a
binomial tail bound and a union bound over the polynomially many injections.
Any group of role colors may be granted. We apply the bounds simultaneously and
average over the colorings, losing a constant factor. In all applications the
scales of the actual stream counts may be rounded up to a dyadic grid, and the
caps and probability comparisons are made separately at each scale.

\section{Frequent assignments and exceptional probes}\label{sec:pins}
In this section we begin the proof of Proposition~\ref{prop:prefix}, by
induction on the level $i$. We fix the level, the internal order up to the cut,
and its required graph $F$. Let $M$ be the number of tuples that register with
this order. We may assume that $M\ge M_0b^{h-\beta}$, since otherwise there is
nothing to prove. The family of registered tuples is split according to
frequently used assignments of a few positions. Tuples with a frequent
assignment are counted on a smaller board, where the induction hypothesis
applies (Section~\ref{sec:smallerboard}). For the remaining tuples we set up
the descriptions by query ranks that are used in the following sections, and
we remove the tuples at which a certain test on ranks fails
(Sections~\ref{sec:introductions} and~\ref{sec:failures}). All estimates of
this section have exact constant factors. From Section~\ref{sec:profile} on,
only strict inequalities between exponents are needed. The arguments also work
at $i=1$, where the two terminal branches of Section~\ref{sec:smallerboard}
use only the first query between the positions outside the pins.

\subsection{Controlling the sum over pinned assignments}
An \emph{assignment} $P$ is the restriction of a tuple to a specified set of
$l=|P|$ positions. Let $m(P)$ be the number of tuples in the family that agree
with $P$. Fix a small $\delta>0$. We assign each tuple to one of its
restrictions $P$ that maximizes
\[
                      b^{(1-\delta)l}m(P),\qquad 0\le l\le i+1,
\]
including the empty restriction, and we resolve ties deterministically. For a
fixed nonempty set of $l$ positions, each restriction to $v<l$ of these
positions extends to at most $b^{(1-\delta)(l-v)}$ distinct selected
assignments. Indeed, each selected extension carries at least the fraction
$b^{-(1-\delta)(l-v)}$ of the mass of the restriction, and the extensions are
disjoint. For $v=0$ this bounds the number of selected assignments.

For a set $P$ of assigned labels, define its \emph{weighted stream count}
\[
 q_P=\sum_{xz\text{ queried}}H_P(x)H_P(z).
\]
It measures the length of the stream restricted to the common neighborhood of
$P$.

\begin{lemma}[Packing]\label{lem:packing}
Let $l<w$ and $\eta>0$ be fixed. With high confidence, simultaneously for all
lists of $e\le b^{l-\eta}$ distinct assignments of $l$ positions in which every
nonempty proper restriction to $v$ positions has at most $b^{l-v-\eta}$
extensions,
\begin{equation}\label{eq:packing}
                     \sum_P(q_P+b^{w-l})\lesssim m+b^{w-\eta}.
\end{equation}
\end{lemma}

\begin{proof}
The terms $b^{w-l}$ sum to at most $eb^{w-l}\le b^{w-\eta}$. For the terms $q_P$,
pass to the distinct unordered label sets; each has at most $l!$ assignments, and
a $v$-set has at most $l!\,b^{l-v-\eta}$ extensions, since the positions and
their order must be specified. Thus Lemma~\ref{lem:sparse} applies with $\eta/2$
and $\epsilon<\eta/4$, keeping the original bound on $e$. First use indicators.
The columns that lie in more than a sufficiently large constant number of the
common neighborhoods contribute only $O(e)$ memberships in total; this follows
from Lemma~\ref{lem:sparse} applied to these columns, after absorbing the terms
proportional to their number by $b^\epsilon p^le=o(1)$. Each such membership has
$O(b^{w-l})$ opposite vertices by the bound on common neighborhoods. Every other
query contributes only a constant. Integrating the layer
gives~\eqref{eq:packing}.
\end{proof}

We apply Lemma~\ref{lem:packing} with $\eta=\delta$ to the list of selected
assignments. Next we discard every assignment that receives less than a
sufficiently small constant fraction of $m(P)$ tuples. Since $\sum_Pm(P)\le M$
for each set of positions, this loses an arbitrarily small fixed fraction of
$M$. In each remaining family assigned to some $P$, a specified pair of labels
on two positions outside $P$ is used by only a polynomially small fraction of
the tuples. For $l+2\le i+1$ this follows from the maximality of $P$.
Otherwise it follows from~\eqref{eq:moment} and $m(P)\ge Mb^{-l(1-\delta)}$,
since $M\ge b^{h-j}$. For $l=i,i+1$, Lemma~\ref{lem:lstar} shows that the gap in
the exponent is at least $L_*-j-l(1-\delta)>0$, because $L_*\ge s+1$.

\subsection{The smaller board}\label{sec:smallerboard}
Fix one assignment $P$ of size $l>0$, and grant the cells incident to its
labels. We use one of two offer times, and in each case we let $h'$ count the
pairs outside $P$ whose replies have not been read at the offer.
\begin{itemize}
\item If $l<i$, we offer just \emph{after} the first cut, at level $i-l$, of
the positions outside $P$, using its positive replies. This cut has occurred
by the end of $F$, by Section~\ref{sec:cut}.
\item If $l=i$ or $l=i+1$, we offer when the first required pair outside $P$
is proposed, \emph{before} its reply. This pair exists, since $i+1\le c_i$. No
outside pair has been answered, so $h'=\binom{n-l}2$, and the proposed pair is
one of these $h'$ cells.
\end{itemize}
Let $c$ be the number of holes of $F$ between $P$ and the outside positions,
and $c_0$ the number of holes inside $P$.

We temporarily add an independent layer of density $p$ on the pairs from the
labels of $P$. The common neighborhood of $P$ in the enlarged graph has
$O(b^{w-l})$ labels. Conditional on the cells incident to the pins in both
layers, the stream restricted to this neighborhood is a valid adaptive stream,
and its untested internal cells are independent; all other cells may be
supplied by auxiliary randomness. Let $m'$ be the number of actual queries
inside the neighborhood. If $l<i$, the induction hypothesis at level $i-l$
bounds the number of earlier registrations in the neighborhood by
\[
                    O\bigl((m'+b^{w-l}) b^{h'-\beta}\bigr).
\]
If $l=i$ or $l=i+1$, we count the first proposals, of either sign, and specify
the other names from the neighborhood. This gives the same bound, because
\[
      m'b^{(n-l-2)(w-l)}
           =m'b^{h'-\beta+B_{i-l}}\le m'b^{h'-\beta}
\]
by~\eqref{eq:B}, with $B_0=0$ and $B_{-1}=2-d<0$.

Each placement with the required original pairs to the pins enters the
enlarged neighborhood with probability at least $p^c$, and the conditional mean
of $m'$ over the layer is at most $q_P$. Integrating the layer therefore bounds
the number of original registrations at the earlier time, with the required
pairs to the pins present in the grant, by
$O\bigl((q_P+b^{w-l})b^{h'-\beta+c}\bigr)$. These registrations can be
enumerated using the grant of the fixed pins. We now require the further
$h'-(h-c-c_0)$ required outside pairs to be fresh at the offer, and charge
their positive replies there; the first proposed pair is included exactly when
$l\ge i$. By~\eqref{eq:replay} with $O(\log b)$ selections, the number of
tuples assigned to $P$ is
\[
 O\bigl((q_P+b^{w-l}) b^{h-\beta}\bigr),
\]
where we have dropped a gain $b^{-c_0}$. This probability bound holds
simultaneously for the polynomially many individual assignments, with dyadic
caps. Summing over $P$ by~\eqref{eq:packing} gives~\eqref{eq:local} for the
tuples assigned to nonempty restrictions. No description of the selected list
was used to charge the fresh pairs.

\subsection{Introductions in a projection}\label{sec:introductions}
It remains to treat a fixed positive fraction of the family that is assigned
to the empty restriction. In this part of the family, a specified assignment of
any $l\le i+1$ positions is used by a fraction $O(b^{-l(1-\delta)})$ of the
tuples. Even at $i=1$, this makes the reuse of a pair polynomially small.

We describe a tuple as follows. Temporarily delete a set $C$ of $t\le T$
positions, called \emph{centers}, and read the required queries on the other
positions in order. The first such query \emph{introduces} two positions. Each
later introduction is either a \emph{singleton}, which introduces one new
position next to a known \emph{parent}, or a \emph{double}, which introduces two
new positions. We orient a singleton from its parent, and a double by a fixed
convention. After the first query, we use \emph{ranks} at the introductions
that have at least $h_0=2$ untouched positions immediately before them, and we
give any last unranked name directly. By the isolate property of the cut, at
least $n-t-3$ positions are introduced at such ranks. In one case in
Section~\ref{sec:base}, namely $i=1$, $k=3q+2$ and $q\ge4$, we also use
$t=q=c_i$ with $h_0=3$, which gives at least $n-t-4$ ranked positions. These
choices concern the required order only.

For a directed introduction $xz$ with $z$ new, consider the \emph{column} of
actual queries from $x$, in their order at $x$, up to the current proposal.
This column includes all intervening queries to labels outside the tuple.

\begin{definition}[Rank test]\label{def:ranktest}
Let $\tau>0$ be fixed and small, and suppose the current proposal is among the
first $R$ queries of the column at $x$. For a nonempty set $U\subseteq C$ with
$|U|=l$, the introduction \emph{fails} the test with parameter $e$ at $U$ if
\begin{equation}\label{eq:test}
      \sum_{xz'\ \text{up to the proposal}}H_U(z')
                       \ge b^{l\tau}\max(1,R\, b^{e-l}).
\end{equation}
The failure is \emph{minimal} if no nonempty proper subset of $U$ fails the same
test up to the proposal.
\end{definition}

The \emph{ordinary} test uses $e=i-1$, with $R$ the next grid point above the
incident ordinal of the proposal; the grid consists of the powers of $b$, with
an arbitrarily small fixed mesh of exponents, rounded up to integers, and it is
finite. We also use the test with $e=0$ and one specified upper cap $R$. The
ordinary test cannot fail at $l<i$ for large $b$.

\subsection{Failures on at least \texorpdfstring{$i$}{i} centers}\label{sec:failures}
For a fixed finite collection of these tests, we remove the tuples that have a
minimal failure with $l\ge i$ at some ranked introduction. We now show that the
removed tuples satisfy~\eqref{eq:local}. Summing over all directed proposals
and all $l$-sets $U$ that fail minimally at the proposal, we have
\begin{equation}\label{eq:charge}
                               \sum H_U(z)\lesssim m .
\end{equation}
Indeed, for each parent apply Lemma~\ref{lem:column} to its column truncated at
$R$, with unit weights, zeroth threshold $R$ and the remaining thresholds
from~\eqref{eq:test}, and sum over the finitely many caps. The estimate counts
every qualifying incidence, and it still holds, at a bounded extra cost, after
multiplication by $H_U(x)$ and by all internal weights of $U$.

To price such a query, we delete \emph{only} $U$ and restore the other $t-l$
centers. We grant the role colors of $U$; the test~\eqref{eq:test} on $U$ and
on its proper subsets is then visible up to the proposal, before its reply.
Put
\[
             N=n-l,\qquad W=w-l,\qquad A_l=-B_{i-l}\ge0 .
\]
Consider the earlier required graph on the $N$ remaining positions, and let $f$
be its number of edges. At least $h_0$ of its positions, including $z$, have
earlier neighbors only among the restored centers. With the two endpoints $x$
and $z$ pinned, the number of earlier placements is at most
\begin{equation}\label{eq:early}
                      O\bigl(b^{(N-2)W-f+A_l+c-c_1}\bigr),
\end{equation}
where $c$ counts the holes that meet $U$, and $c_1$ counts those inside $U$ or
between $U$ and $\{x,z\}$. For each fixed assignment of $U$, the remaining lists
have exponent $W$ plus their missing pairs to $U$. By
Appendix~\ref{app:earlier}, every proper enlargement of the two pins in the
moment bound loses a fixed power against~\eqref{eq:early}, and the term with
just the two old labels has a fixed coefficient, even at $A_l=0$. The pair of
the two pins is absent from the earlier required graph.

The offer uses the actual earlier positive replies. We require the remaining
$\binom N2-(h-c)-f$ required cells, including the current query, to be fresh,
and pay for them. The positions in $U$, the current endpoints, and the order
of the earlier graph are part of the offer. We test the earlier edges using
the actual transcript and use the host moment bound only to cap the number of
choices. The cap of the offer comes from~\eqref{eq:charge}, multiplied
by $O(b^{c_1})$, and from~\eqref{eq:early}. Since $B_{i-l}+A_l=0$,
identity~\eqref{eq:B} shows that the base in~\eqref{eq:replay} is
$O(mb^{h-\beta})$. Hence every class that contains a fixed positive fraction of
the family satisfies~\eqref{eq:local}, by~\eqref{eq:replay} with $O(\log b)$
selections. Among the finitely many classes, those smaller than a sufficiently
small fraction can be discarded at an arbitrarily small total loss. These terms
lose no logarithmic factor, and the argument does not need to predict the larger
set of centers.

\section{Passing to projection sizes}\label{sec:profile}
In this section we pass from counts to exponents. The terms that can be sharp,
including~\eqref{eq:packing} and~\eqref{eq:charge}, have already been handled
with fixed constant factors. For the remaining part of the family we argue by
contradiction: we assume that~\eqref{eq:local} fails, and we extract a sequence
of outcomes along which all relevant quantities have limiting exponents. The
family is then described by the exponents of its projections, its
\emph{profile}. From this point on, every comparison is a strict inequality
between exponents, and arbitrarily small fixed errors are harmless.

\subsection{The limiting argument}
Fix $k$, the level and the required order. Suppose the high-confidence
bound \eqref{eq:local} fails at some confidence exponent $A$. Then for every
fixed coefficient $C$ there are arbitrarily large $b$ and policies for
which the probability of exceeding $C M_0b^{h-\beta}$ is greater than
$b^{-A}$.

We use the following order of choices. At step $j_0$ fix a tilt
$\delta_{j_0}\downarrow0$ for the maximizing rule, and fix a finite menu
of the truncations used in the proof. Use increasingly fine rational
grids for the other tilts and for the power scales. Include estimates
from all earlier menus as well. For this fixed menu invoke the
simultaneous host estimates, Lemma~\ref{lem:info} and
Lemma~\ref{lem:replay}, and any smaller-level induction bounds, with
confidence greater than $A$. A union over polynomially many inputs
is accounted for by increasing the confidence exponent before taking
the union. The probability that any estimate in the fixed menu fails
is then $o(b^{-A})$.

Next choose $C$ larger than the total coefficients for the
constant-factor removals in this menu, including their finitely many
splits. Only then choose a violating $b$ and policy. Take $b$ large
enough that the union bound above is below $b^{-A}$ and the logarithms
to base $b$ of the fixed constants are smaller than $1/j_0$.
This also makes the fixed power savings dominate their
polylogarithmic factors. Thus there is a violating outcome on which all
estimates in the menu hold.

After extracting a limiting profile, a strict comparison with margin
$\gamma>0$ uses a fixed rational grid and fixed tilts fine enough that
the total error in that comparison is smaller than $\gamma/2$.
These choices occur in the menus eventually. Any fixed finite collection
of such comparisons can therefore be used on the same subsequence.
The constant-factor removals were charged before extracting this
profile, and the later removals discard only a vanishing fraction
of the remaining family. In particular a strict comparison never needs
a tilt chosen from the realized graph in a probability calculation.

The remaining comparisons are deterministic on the selected outcomes. After the removals of
Section~\ref{sec:pins}, a family of size at least $b^{h-X-o(1)}$ remains, where,
after passing to a subsequence,
\[
            M_0=b^{\beta-X+o(1)},\qquad 0\le X\le j .
\]
At the top level $X=0$. We use a role coloring that preserves a constant
fraction of the family. We then sort the labels into dyadic classes according
to $1+\deg$, and the restrictions of the tuples to every subset of positions
according to their multiplicities in the family, computed before this binning.
We keep a largest simultaneous class. At fixed $k$ the number of classes is
polylogarithmic in $b$, and all choices use deterministic ties. Passing to a
further subsequence, we may assume that the finitely many exponents of degrees,
multiplicities and projection sizes converge. They are bounded because the
number of labels is polynomial in $b$.

\subsection{The profile}
For a set $U$ of positions, write $b^{\nu(U)+o(1)}$ for the number of distinct
assignments on $U$ in the family, and put $\lambda_x=\nu(\{x\})$ for a single
position $x$. We call $\lambda_x$ the \emph{marginal} of $x$. We use the
following properties of the profile.
\begin{enumerate}[label=(\roman*)]
\item \emph{Frequencies and fibers.} Each assignment on $U$ is used by at most a
fraction $b^{-\nu(U)+o(1)}$ of the family. Indeed, within the chosen
multiplicity class, the number of projected assignments times the lower end of
the class is at most the size of the family, and the binning lost only a
subpower. If $U\subseteq V$, each assignment on $U$ may be assumed to have at
most $b^{\nu(V)-\nu(U)+o(1)}$ extensions on $V$: we discard the fibers that are
larger than a sufficiently large subpower times the average, which by the
frequency bound loses a fraction $o(1)$ of the family. There are finitely many
pairs of projections, and the exponents do not change. Counting a join over the
intersection gives the submodularity
\[
 \nu(U\cup V)+\nu(U\cap V)\le\nu(U)+\nu(V).
\]
\item \emph{Degrees.} The actual query degree of the label at a position $x$ is
at most $b^{\beta-X-\lambda_x+o(1)}$, by the degree classes and the sum of the
degrees. Labels of degree zero impose no restriction.
\item \emph{Lower bounds.} By the assignment to the empty restriction and
by~\eqref{eq:moment} and Lemma~\ref{lem:lstar},
\begin{equation}\label{eq:frequencies}
 \nu(U)\ge |U|\quad(|U|\le i+1),\qquad
 \nu(U)\ge L_*-X\quad(|U|\ge i+2),
\end{equation}
and $\nu(U)\ge s-X$ for $|U|\ge i+1$.
\end{enumerate}
The arguments below may discard a negligible fraction of the family using these
properties. All strict comparisons tolerate arbitrarily small fixed errors in
the exponents. These errors may be chosen after the limiting profile is fixed;
we never assume that the convergence is faster than a previously chosen
vanishing tilt.

\subsection{Typical costs through known pins}
For the rest of the proof put
\[
\begin{gathered}
 \rho=\frac{B_i}{n-3}+\frac1{100s^3},\qquad J=j+\rho,\qquad
 y(a)=J+\min(a,i-1),\\
 Y=s-1+\rho,\qquad V=w-Y,\qquad H=i+1-u .
\end{gathered}
\]
The number $\rho$ is the saving per ranked position that we aim for; the
summand $1/(100s^3)$ makes the comparisons strict. For $i\ge2$ we have $Y<L_*$
by~\eqref{eq:I1} in Appendix~\ref{app:ineq}, and for $i=1$ we have $Y<s\le
L_*$. Together with~\eqref{eq:frequencies} this gives
\begin{equation}\label{eq:lists}
  \nu(U)\ge\min(|U|,Y-X),\qquad
  \nu(U)\ge |U|\ \text{ if }\nu(U)\le Y-X .
\end{equation}

We use two conventions. A \emph{cost} of $c$ in the exponent means at most
$b^{c+\epsilon}$ possibilities, for an arbitrarily small fixed $\epsilon>0$ and
all sufficiently large $b$. \emph{Typical} means outside a fraction of the
family that tends to zero. With these conventions we have the following typical
bounds through known pins. Let $0\le L\le Y-X$.
\begin{itemize}
\item A list of labels of length exponent at most $L$ has, on a typical
$v$-tuple of pins from the family, common-neighbor weight of exponent at most
$\ex{L-v}$.
\item A vector of mass exponent at most $\beta-X$ and maximum entry exponent at
most $\beta-X-L$ has, on a typical $v$-tuple of pins, a weighted sum over the
common neighbors of exponent at most $\beta-X-\min(L,v)$.
\end{itemize}
For the list bound, apply Lemma~\ref{lem:column} with the thresholds
$b^{v\tau}\max(1,b^{L-v})$ for $v>0$, allowing a smaller upward error in the
zeroth threshold. For the vector bound, first divide by the bound on the
entries. By~\eqref{eq:column}, the number of minimal exceptional assignments on
$v$ pins is smaller than $b^{\min(L,v)}$ by a fixed power, so~\eqref{eq:lists}
and the frequency bound show that they cover a negligible fraction of the
family. We apply this to every subset of pins that is needed, including the
subsets that could witness a minimal failure. These host estimates are
simultaneous, so they apply even to the actual lists and vectors at the end of
the run.

\section{Centers and ranks}\label{sec:rank}
In this section we estimate the cost of describing a tuple of the remaining
family through a set of centers, using direct names and query ranks. We
compare the exponent of the resulting replay base in~\eqref{eq:replay} with
the target exponent $h-X$. If the difference, which we call the
\emph{excess}, is strictly negative for a description of a fixed positive
fraction of the family, then~\eqref{eq:replay} contradicts the size of the
family. The cases in which the excess is negative are decided by the scalar
inequalities of Appendix~\ref{app:ineq}.

\subsection{The cost of centers and the excess}
Fix $t$ centers and grant the cells incident to their role colors. In all the
cases below $w-t>0$. Before holes are taken into account, a direct name for a
position outside the centers costs $w-t$, since it lies in the common
neighborhood of the centers. The centers themselves can be named at the first
required proposal among the remaining positions, before its reply. A center of
marginal $\lambda\le Y-X$ that is named after $c$ earlier centers costs at most
$\ex{\lambda-c-2}$, by using its list with the two endpoints of that proposal
and the earlier centers as pins. More generally, a group $U$ of centers with
$\nu(U)\le Y-X$ costs at most
\begin{equation}\label{eq:group}
                            \ex{\nu(U)-c-2}.
\end{equation}
Indeed, if some marginal $\lambda$ in the group is at least $c+2$, we place
that position first from its marginal list and give the rest of the group from
the joint list, at a conditional cost of $\nu(U)-\lambda$. Otherwise we give all
positions of the group separately through the same $c+2$ pins. All tests
through the pins concern cells in the grant. Without the two initial endpoints
as pins, the analogous bound is $\ex{\nu(U)-c}$.

For each absent incidence to a pin we allow one extra power of $b$, since its
weight $H$ is at least $p$. This adds $b_1$ outside the positive part when there
are $b_1$ missing adjacencies to the pins. A sharper bound, used in
Section~\ref{sec:base}, applies~\eqref{eq:group} on the subset of pins with
required adjacencies, which adds $b_1$ inside the positive part; it is never
larger. Neither convention requires all available adjacencies to be used. Holes among the outside positions save
their factor $p$. Below we suppress these costs in the placement counts and
account for all of them in the total allowance $h$.

The first ordinal costs at most $\beta-X$, since it is a query of the actual
stream. Let $S$ be the total cost of the centers. Before any further savings,
the excess of the replay base over the target exponent $h-X$ is at most
\begin{equation}\label{eq:excess}
                 B_{i-t}+S .
\end{equation}
Indeed, there are $n-t-2$ further names, each of cost $w-t$, and we pay all
required pairs among the $n-t$ outside positions, including the first proposed
pair, so~\eqref{eq:excess} follows from~\eqref{eq:B}. If the joint exponent of
every pair of outside positions is strictly larger than the largest exponent of
the prescribed lists, the family comparison of Section~\ref{sec:replay} pays
for the descriptions of the lists. Their bit cost is bounded by the number of
entries in the lists, including any joint list of bounded arity, times
$O_k(\log b)$. Hence a strictly negative excess is impossible for the selected
family. To use a typical bound on the number of choices, it suffices to
truncate the choices visible to the decoder at that bound; the policy never
tests a multiplicity at the end of the run.

\subsection{Savings at introductions}
The ranked introductions reduce the cost below the direct names. Suppose that
the remaining parents have degree exponents at most $\beta-X-L$, where $0\le
L\le Y-X$. We use the ordinary test~\eqref{eq:test} up to the current proposal,
and put $m_t=\min(t,i-1)$. A ranked singleton from a known parent is named by
its ordinal in the prescribed list of pairs to the centers, at a cost of at
most
\begin{equation}\label{eq:single}
                        \ex{\beta-X-L+m_t-t}.
\end{equation}
Here we use the test on all centers if $t\ge i$, and the cap on the incident
ordinal itself otherwise; all minimal failures with $l\ge i$ have been removed.

For a later double, we count only the proposals that satisfy the cap on the
incident ordinal at the tail, the ordinary test up to the proposal, and the
prescribed pairs to the centers. At each tail $x$ we take its \emph{last}
qualifying proposal. By~\eqref{eq:test}, or trivially if $t<i$, the sum of
$H_C(z)$ over the qualifying queries from $x$ is at most a small power tilt
times
\[
                    O\bigl(1+b^{m_t-t}\min(\deg(x),b^{\beta-X-L})\bigr),
\]
where small upward errors on the cap are understood. Multiplying by $H_C(x)$
and summing over $x$, the binomial bound and the typical vector bound applied to
the clipped degrees give a cost of at most
\begin{equation}\label{eq:double}
           \max\{w-t,\ \beta-X-2t+m_t+\ex{t-L}\},
\end{equation}
after the two hole allowances of the endpoints are restored. At $t=0$ one can
simply use the actual ordinal of the query. To decode at positive $t$, count
each qualifying proposal as it occurs. Its qualification uses the prescribed
incident cap, the column so far and the grant. The last qualifying proposal
and the terminal degree vector are used only to bound this count. A prescription fixes its
ranks and any direct names. At the indicated proposals we privately inspect all
newly specified required cells, or charge the proposed query itself. In
\eqref{eq:replay} we impose disjointness on all required pairs outside the
grant.

\subsection{The first few small marginals}
Until Section~\ref{sec:base} we assume $i\ge2$, and we sort the marginals in
nondecreasing order, $\lambda_1\le\lambda_2\le\cdots$. The first $i$ of them are
small:
\begin{equation}\label{eq:low}
                 \lambda_{t+1}\le J-X+t\qquad (0\le t<i).
\end{equation}
We prove these bounds one at a time. Suppose that~\eqref{eq:low} holds for all
smaller values of $t$ but fails at $t$. We take the first $t$ positions as
centers. By the earlier bounds, their total cost is at most $t\ex{J-2}$, and
every list used is strictly shorter, on the exponent scale, than every remaining
marginal. We take $L=J-X+t$. By~\eqref{eq:single} and~\eqref{eq:double}, the
ordinary test saves at least $\rho$ per ranked singleton and $2\rho$ per ranked
double, since $w-t\ge2\rho$, $L\ge t$ and $g-t\ge H>2\rho$. By the last
inequality of~\eqref{eq:I1} in Appendix~\ref{app:ineq}, the excess
\eqref{eq:excess} is then strictly negative, also at $t=0$, where no list is
needed. This contradiction proves~\eqref{eq:low}.

At $k=11$ and $i=4$ we need a refinement. Here $X=j=0$, $n=11$ and
$\rho=5/3+1/6400$. By~\eqref{eq:low}, $\lambda_1\le\rho<2$, so at $t=1$ the
first list has zero cost through the two initial endpoints. Hence
$\lambda_2\le1+B_3/(n-4)=1+17/14$: otherwise we choose a singleton saving
strictly between $17/14$ and $\min(\rho,\lambda_2-1)$ in the same argument.
Both lists now have zero cost at $t=2$, since $1+17/14<3$, and the same
argument gives $\lambda_3\le2+B_2/(n-5)=2+7/9$, the earlier list exponents
being strictly below this threshold. This is the only extra calculation of
marginals needed at $k=11$.

\section{A choice of centers}\label{sec:groups}
In this section we choose the centers for the remaining family, and we rule out
the cases in which the number of centers is at most $T$, or exceeds $T$ while
few positions are grouped. The remaining cases are treated in
Section~\ref{sec:entropycase}.

\subsection{Groups}
We choose groups of positions greedily. Starting with $a=0$, whenever some set
$U$ of $l\ge2$ remaining positions satisfies
\begin{equation}\label{eq:choice}
                       \nu(U)\le y(a+l-1)-X ,
\end{equation}
we take the whole set $U$ as a group and increase $a$ by $l$; choices are made
in a fixed order. Let $A$ be the final union of the groups, so that $|A|=a$,
and put $L=y(a)-X$. Since $y$ is nondecreasing, every pair of positions outside
$A$ has joint exponent strictly greater than $L$, while every group list has
exponent at most $L$. We also take every remaining position of marginal at most
$L$ as a singleton center. Let $t$ be the total number of centers, including the
positions of $A$.

The following costs are used in Appendix~\ref{app:ineq}. For a sequence of group
lengths, each at least two, with sum $a$, charge a group of length $l$ that
follows $c$ earlier positions the amount $\ex{y(c+l-1)-c-b_0}$. Let $P_a$ and
$N_a$ be the largest total charge over all such sequences, for $b_0=2$ and
$b_0=0$ respectively; both are zero for $a=0$. These are the bound
\eqref{eq:group} and its version with direct names, without the gain from $X$.
Put
\[
                S_a(t,Z)=P_a+\sum_{v=a}^{t-1}\ex{Z-v-2}.
\]

\subsection{At most \texorpdfstring{$T$}{T} centers}
Suppose $t\le T$, and take all centers. Their cost is at most $S_a(t,y(a))$.
Each remaining parent has degree exponent at most
$\beta-X-L=w-\rho-\min(a,i-1)$. By~\eqref{eq:double}, a ranked double saves at
least $2d_{a,t}$, where
\[
 d_{a,t}=\ex{\min\left(\rho,\frac{w-t}{2},
            \frac{g-\min(t,i-1)-\ex{t-y(a)}}{2}\right)} ,
\]
using $\ex{t-y(a)+X}\le\ex{t-y(a)}+X$.

For singletons we use the second test in~\eqref{eq:test}, with $e=0$ and $R$
rounded just above $b^{w-\rho}$. Minimal failures of size at least $i$ have
already been removed. A smaller minimal failure, on a set $U$ of $l<i$ centers
at a parent $x$, can occur for at most
\begin{equation}\label{eq:joint}
                       b^{j-X+\rho+l+o(1)}
\end{equation}
different assignments of $x$ and $U$. Indeed, the bound on the number of sets
in~\eqref{eq:column}, summed over all truncated columns, gives this, because
the total length of the columns is at most $2m$ and the threshold for sets of
size $l$ is at least $b^{w-\rho-l}$. If $U\subseteq A$, then
$\lambda_x>L\ge j-X+\rho+l$. Otherwise $x$ and $U\setminus A$ form a set of at
least two positions that was available when the greedy choice stopped, so its
joint exponent is strictly greater than $y(a+|U\setminus A|)-X\ge j-X+\rho+l$,
since $a+|U\setminus A|\ge l$ and $l\le i-1$. In both cases the frequency bound
for the joint projection shows that the assignments in~\eqref{eq:joint} cover a
negligible fraction of the family. Note that we used a bound on the \emph{joint}
projection of the parent and the failing centers; the successful choices of
centers need not be predicted from earlier ranks.

Thus the ordinal of a singleton costs at most $\ex{w-\rho-t}$, plus its holes,
which saves at least $d_{a,t}$. If the rate $d_{a,t}$ is zero, we use direct
names throughout after the first query. The strict inequality~\eqref{eq:I2}
shows that the excess~\eqref{eq:excess} is negative after these savings, and
all the lists used have the strict gap needed for~\eqref{eq:replay}. This rules
out the case $t\le T$.

\subsection{Too many centers with \texorpdfstring{$a\le T$}{a <= T}}
Suppose $a\le T<t$. We take the groups and add the singleton centers of lowest
marginal until there are $T$ centers. Let $\lambda$ be the marginal of the next
singleton center, and put
\[
              Z=\min(y(a),\max(s-1,\lambda+X)),\qquad z=T+1-a.
\]
There are $z$ singleton centers of marginal at most $Z-X$, and we use the first
$z-1$ of them together with the groups. If $Z>s-1$, every remaining parent has
degree exponent at most $\beta-Z$, and we use~\eqref{eq:single}
and~\eqref{eq:double} with $L'=Z-X$ for the cap on degrees. Singletons then
save at least $\min(Z-s+1,w-T)$. For doubles $m_T=i-1$, and
\[
             H+X-\ex{T-Z+X}\ \ge\ \min(H,H-T+Z)\ \ge\ w-T ,
\]
where the last step uses $i\ge2$ and $Z\ge s-1$. If $Z\le s-1$, we simply use
direct names after the initial query. All list exponents are at most $L$. Hence
the first comparison in~\eqref{eq:I3} rules out this case whenever it holds.
For the second comparison in~\eqref{eq:I3} we use a separate argument on the
host, in Section~\ref{sec:entropycase}.

\section{Counting after a list is disclosed}\label{sec:entropycase}
In this section we treat the cases that remain after Section~\ref{sec:groups}:
the second comparison when $a\le T<t$, and the case $a>T$ of more than $T$
grouped positions. Here we no longer describe tuples through the policy's
queries. Instead we count candidate assignments directly on the host, and drop
all grants. Distinct pairs of role colors give independent boards. We build
candidate assignments by adding positions one at a time, restricting the
choices by lists, and testing the required pairs on these boards. The lists may
be selected using the entire host and the entire run. The difficulty is that we
still need a factor of order $p$ for a required pair, even on a board that was
used to choose a list. The following lemma provides it.

\begin{lemma}[An independent board and a short description]\label{lem:info}
Let $B$ be a board of independent Bernoulli-$p$ cells, independent of some data
$G$. Suppose that a fixed rule uses $G$ and a binary string of at most $K$ bits
to specify $M>0$ candidates, each with an address on $B$. For an address $z$,
let $m_z$ be the number of candidates at $z$, and $I_z$ the bit of the cell $z$.
With failure probability at most $2e^{-K}$, simultaneously for every string,
\begin{equation}\label{eq:clipboard}
                \sum_z I_z\min\left(1,\frac{K m_z}{pM}\right)
                              \le 4K .
\end{equation}
Consequently, at most $4K$ positive addresses have $m_z>pM/K$, and at most
$4pM$ candidates lie at the other positive addresses.
\end{lemma}

\begin{proof}
We may assume that $K\ge1$ is an integer. Fix $G$ and a string, and write
$\kappa_z=\min(1,Km_z/(pM))$ for the weights in~\eqref{eq:clipboard}. Since
$\sum_zm_z=M$, we have $p\sum_z\kappa_z\le K$. By independence, and by the
convexity bound $e^{\kappa}\le1+(e-1)\kappa$ for $0\le\kappa\le1$,
\[
 \E\exp\Bigl(\sum_z \kappa_z I_z\Bigr)
 \le\exp\Bigl((e-1)p\sum_z \kappa_z\Bigr)
 \le e^{(e-1)K}.
\]
By Markov's inequality, \eqref{eq:clipboard} fails for this string with
probability at most $e^{(e-1)K-4K}$. There are fewer than $2^{K+1}$ strings,
and $2^{K+1}e^{-(5-e)K}\le2e^{-K}$ since $5-e-\ln2>1$. The two consequences
follow by keeping only the addresses with $\kappa_z=1$, or only the others, in
the sum.
\end{proof}

\smalltitle{How the factor $p$ is used.}
We start with the empty assignment. Each time positions are added, we extend
each current candidate using the disclosed data. When a bound on the number of
choices is typical for the desired family, we discard the exceptional fraction
of the family and truncate the visible choices at the stated cap; this
multiplies the number of candidates by at most the cap. The procedure keeps
every earlier position. A board may be used freely to form choices, but then it
cannot also supply a probability factor.

Suppose that the lists disclosed so far have at most $b^{L'+o(1)}$ bits in
total. Let $e$ be a required pair of included positions with $\nu(e)>L'$, whose
board has not yet been used, and expose that board. The earlier boards play the
role of $G$ in Lemma~\ref{lem:info}, and the string encodes only the lists and
instructions used so far. The address of a candidate is its image of $e$. Once
the string is fixed, the whole set of candidates is a function of the earlier
boards alone; in particular, no step reads the policy's history outside the
description. We take $K$ to be a dyadic upper bound on the number of bits plus
$\ceil{(\log b)^2}$, so that $K\le b^{L'+o(1)}$. We keep the positive
candidates at the addresses with $m_z\le pM/K$, which multiplies the number of
candidates by at most $4p$. At most $4K$ positive addresses are discarded, and
by the frequency bound for the projection on $e$ they cover a fraction at most
\[
                      4K b^{-\nu(e)+o(1)}=o(1)
\]
of the desired family. A count of zero candidates would already contradict the
survival of that family.

These estimates hold with high confidence, simultaneously over the dyadic
bounds, the role colorings, and the finitely many orders and rules used below.
Earlier truncation caps can be rounded up to dyadic values and encoded in
$O_k(\log b)$ bits. The bound on the string is used at each step separately; a
longer list disclosed later does not enter the earlier enumeration. The order
of the steps and the types of lists to disclose may be chosen according to the
limiting profile, since all finitely many types are covered. At each step the
discarded desired tuples form a vanishing fraction of the original family. We
conclude that the final exponent of the number of candidates, after subtracting
one for each paid pair, must be at least $h-X$. If a description gives a
smaller exponent, the case is impossible.

\subsection{The second comparison for \texorpdfstring{$a\le T<t$}{a <= T < t}}
Disclose the group lists, the $z$ singleton lists of Section~\ref{sec:groups},
and the boards internal to $A$ or incident to $A$. By~\eqref{eq:group} without
endpoints, the groups can be given for at most $N_a-X$ plus holes if $a>0$,
since the first group alone saves $X$, as $y(l-1)>X$. The $z$ singletons are
given through all $a$ positions of $A$ as pins, at a cost of $\ex{Z-a}$ each
plus their holes to $A$. When $a=0$, the singleton lists save at least $X$ in
total instead, since $Z\ge X$. The other positions are given through $A$ at a
cost of $w-a$ each, plus their holes to $A$. The typical choices of
Section~\ref{sec:profile} depend only on the lists and boards just exposed and on
the pins already included.

Every pair outside $A$ has joint exponent greater than $L$, so we pay all
required pairs outside $A$ by Lemma~\ref{lem:info}. With $r=n-a-z$, the
exponent of the number of candidates minus $h-X$ is at most
\[
 N_a+z\ex{Z-a}+r(w-a)-\binom{r+z}2
             =N_a+z\ex{Z-a}-\binom z2-\Delta(r).
\]
A strictly negative value is impossible, and the second comparison
in~\eqref{eq:I3} shows that it is negative whenever the first comparison fails.
This completes the case $a\le T<t$.

\subsection{More than \texorpdfstring{$T$}{T} grouped positions}
Now suppose $a>T$, so that $L=Y-X<a$. Call a position \emph{low} if its marginal
is at most $L$. The low positions are those of $A$ together with $z$ further
positions. Every pair that meets one of the remaining $r=n-a-z$ positions has
joint exponent greater than $L$, and so has every pair among the $z$ further
low positions, because the greedy choice~\eqref{eq:choice} has stopped. For a
low position $x$ put $\delta_x=L-\lambda_x$, its \emph{deficit}, and let
$\sigma$ and $\sigma_A$ be the sums of the deficits over all low positions and
over $A$, respectively. We give three descriptions of the low positions.

\smalltitle{First description, by increasing marginals.}
We claim that the low positions can be given for at most the sum of their
marginals minus the number of required pairs among them, using only their
internal boards and lists of exponent at most $L$. Write $x\to y$ if
$\nu(xy)=\lambda_x$. By submodularity this relation is transitive. In each
class of mutually related positions, say with $l$ positions, the marginal has a
common value $\lambda$. The other positions $U$ to which the class is related
have smaller marginals, and the class together with $U$ has exponent $\lambda$,
again by submodularity.

We process the classes in increasing order of their marginals, breaking ties
deterministically, and at each class we disclose its joint list with $U$. The
positions of $U$ are already included, so entering the class costs at most
$\lambda-\nu(U)$. Compared with $l\lambda$, this saves $(l-1)\lambda+\nu(U)$,
which covers at least $\binom l2+l|U|$ required pairs, since $\nu(U)\ge|U|$ and
$\lambda\ge l+|U|$ by~\eqref{eq:lists}. Every other required pair to an earlier
class has joint exponent strictly greater than $\lambda$, so we may pay for it
now by Lemma~\ref{lem:info}; no larger list has yet been disclosed. This proves
the claim.

We then give the last $r$ positions for $rw$, and pay for every further required
pair by Lemma~\ref{lem:info}. Comparing the resulting exponent
$(n-r)L-\sigma+rw-\binom n2+h$ with $h-X$ gives
\begin{equation}\label{eq:sigma}
  \sigma_0\le \sigma\le F_i-(n-r)V-(n-r-1)X\le\Sigma,
 \qquad F_i=nw-\binom n2,\qquad \Sigma=F_i-(n-r)V .
\end{equation}
Here $\sigma_0=\binom i2$ by~\eqref{eq:low}, because the first $i$ marginals have
deficits at least $i-1,i-2,\ldots,0$. At $k=11$ and $i=4$ the three refined
bounds after~\eqref{eq:low} give the stronger value
$\sigma_0=6+2\rho-17/14-7/9$.

\smalltitle{Second description, by sequential groups.}
Disclose the group lists, the lists of the low marginals, and the boards between
low positions and $A$. We give $A$ as in~\eqref{eq:group} without endpoints, for
at most $N_a-X$ plus holes. By~\eqref{eq:lists} and the typical list bound,
each other low position, given through $A$, costs at most $\ex{L-a}=0$ plus its
holes to $A$. We pay for the required pairs among these $z$ positions by
Lemma~\ref{lem:info}. Apart from holes, the cost of the low positions is at
most $N_a-X-\binom z2$.

\smalltitle{Third description, using a star on the groups.}
Disclose the group lists, the lists of the low marginals, and every pair list
on low positions of exponent at most $L$. Call a pair \emph{large} if its joint
exponent exceeds $L$, and let $m_*$ be the number of large pairs inside $A$;
there is none inside a single group.

We choose a root group with probability proportional to its size, and give it at
cost at most $L$. For each other group, choose a uniform position $x$ of the
root and a uniform position $y$ of the group. If the pair $xy$ is not large,
give $y$ conditional on $x$, for at most $\delta_x$, and then the group of $y$
conditional on $y$, for at most $\delta_y$; these are the fiber bounds for the
pair and group lists. If the pair is large, give the group for at most $L$.
Averaging over these random choices shows that $A$ can be given for at most
\begin{equation}\label{eq:star}
                     L+\Bigl(1-\frac2a\Bigr)\sigma_A+\frac La\,m_* .
\end{equation}
Indeed, with $b_2$ groups, the coefficient of a deficit in a group of size $l$
is at most $1/l+(b_2-2)/a\le1-2/a$, since each group has size at least two, and
a large pair across groups of sizes $l$ and $l'$ adds at most
$L(1/l+1/l')/a\le L/a$. For a single group~\eqref{eq:star} holds directly.

Consider a further low position with $m_1$ pairs of exponent at most $L$ to $A$.
Given $A$, it can be given for at most $\min(L,\sigma_A/m_1)$, using its
marginal list or a neighbor of smallest deficit among these $m_1$ positions; if
$m_1=0$ we use its marginal list. Paying for the large pairs to $A$ saves
$a-m_1$, apart from holes, so the net cost of the position is at most
$\sigma_A/a$. Indeed,
\[
              m_1+\min(L,\sigma_A/m_1)\le a+\frac{\sigma_A}a ,
\]
by linearity for $m_1\le\sigma_A/L$ and convexity beyond, using $L\le a$ and
$\sigma_A\le aL$; the cases with a zero are direct. Exposing all large required
boards among the low positions by Lemma~\ref{lem:info} more than pays for the
term $(L/a)m_*$, apart from holes, since $L<a$, and all pairs among the $z$
positions are large. Apart from holes, the cost of the low positions is
therefore at most
\[
                 Y-X+\Bigl(1+\frac{z-2}a\Bigr)\sigma_A-\binom z2 .
\]

In each of the last two descriptions we give the $r$ remaining positions
directly. All pairs that meet them are large. Apart from holes, their net cost
is $rw-\binom r2-r(n-r)=-\Delta(r)$, even if $a>w$. Since $\sigma_A\le\Sigma$
by~\eqref{eq:sigma}, inequality~\eqref{eq:I4} shows that the smaller of the two
bounds gives an exponent strictly below $h-X$. This rules out the last case for
$i\ge2$.

\section{The first induction level}\label{sec:base}
In this section we complete the proof of Proposition~\ref{prop:prefix} at the
first level $i=1$, which is the base of the induction. The structure is the same
as at the higher levels, but the cut uses fewer deletions, and the comparisons
are simple enough to check by hand. The case of the second row needs a direct
estimate of the cost of the first query (Section~\ref{sec:firstprobe}).

\subsection{Setting}
At $i=1$ we use Sections~\ref{sec:pins}--\ref{sec:rank} up to~\eqref{eq:double}.
In the part of the family with a frequent assignment, only $l=1$ and $l=2$
occur. Both offer at the first required outside proposal, before its reply,
and neither uses a smaller level. We use only the ordinary test~\eqref{eq:test},
now with $e=0$. All minimal failures are covered by~\eqref{eq:charge}
and~\eqref{eq:early}, including the case with three untouched positions where it
is used.

Put
\[
 r=s-1=j,\qquad w=d+1,\qquad n=\ell+1,\qquad g=w-r=2-u,\qquad B=d-1,
\]
so that the cut uses $r$ deletions, and put $\rho=B/(n-3)+1/(100s^3)$. In all
three rows $0<\rho<1/2$ and $2\rho<g$. In the second row
$g/2-B/(n-3)=3/(4q(2q-1))$, and in the other two rows $g>1$, so these bounds
follow by substitution. By~\eqref{eq:moment} every pair has exponent at least
$s-X>r+\rho-X$. Hence every list of exponent at most $r+\rho-X$ can be used
together with any remaining pair in~\eqref{eq:replay}.

Call a position \emph{low} if its marginal is at most $r+\rho-X$. If $t\le r$
and all remaining marginals are at least $r+E-X$, where $0\le E\le\rho$, then
by~\eqref{eq:single} and~\eqref{eq:double} the ordinary test saves at least $E$
per ranked singleton and at least $g$ per ranked double, since $w-t\ge g$ and
$X\ge\ex{t-r-E+X}$. We use the identity
\begin{equation}\label{eq:base}
 B_{1-t}+t(r+E-2)-\binom t2=B-t(g-E),
\end{equation}
which follows from the definition of $B_v$.

\smalltitle{Fewer than $r$ low positions.}
We take all $t<r$ low positions as centers. Through the two initial endpoints they
cost at most $t(r+\rho-2)-\binom t2$, since each summand is nonnegative before
holes are allowed, after dropping $X$. By~\eqref{eq:base} with $E=\rho$, and
since $t(g-\rho)+(n-t-3)\rho>B$, the savings at the ranked positions make the
excess strictly negative.

\smalltitle{At least $r$ low positions in rows one and three.}
We take $t=r$ centers and name the remaining positions directly. The cost of the
last center replaces $\rho-1$ by zero, so the excess is at most
$B-r(g-\rho)+1-\rho$. This equals $-(q-2)(1-\rho)$ in row one and
$(q-1)\bigl(\rho-1/2+1/(4q+2)\bigr)$ in row three. Both are negative: in row
three, $1/2-1/(4q+2)-B/(n-3)=1/(q(4q+2))$, which is larger than the
perturbation $1/(100s^3)$.

\subsection{The second row with at least \texorpdfstring{$q$}{q} low positions}
In the second row $r=q$. Sort the marginals in increasing order and put
\[
           E=\ex{\lambda_q+X-q}\le\rho,\qquad E_c=\frac12-\frac1q .
\]
First take the first $q-1$ positions as centers, with parameter $E$. If $E>0$,
all remaining marginals are at least $q+E-X$. If $E=0$, we use direct names
after the first query, with no rank saving, since this bound on the marginals
need not hold. By~\eqref{eq:base}, and since at least $q$ positions are ranked,
the saving is
\[
                 (q-1)(g-E)+qE=B+E-E_c .
\]
Hence the case $E>E_c$ is ruled out.

\smalltitle{More than $q$ low positions.}
Suppose $E\le E_c$ and there are at least $q+1$ low positions, so that at least
two low positions remain outside the centers. A further low position that is not
one of the two initial endpoints can be named directly through the centers from
its list, at cost at most $q+\rho-(q-1)$ plus its holes. For a singleton, or a
directly named position, this gains at least $g-\rho-E$ over the previous
comparison. If $E>0$ and the position belongs to a later ranked double, we use
the full saving of the double instead, which gains at least $g-2E$. Both gains
exceed $E_c-E$, since $g-\rho>g/2>E_c$.

Suppose next that, among the remaining positions, only the two initial endpoints
are low; one of them has marginal at most $q+E-X$. We name all initial labels
directly. The $t=q-1$ centers cost $t(q+E)-\binom t2-X$ apart from holes, where
the first list saves $X$, and the two endpoints, given through the centers, cost
$q+E-t$ and $q+\rho-t$. Compared with the initial cost
$\beta-X+t(q+E-2)-\binom t2$, this gains $g-E-\rho$. We pay for the initial
prescribed cell privately and use the subsequent ranks in the actual stream as
before.

\smalltitle{Exactly $q$ low positions.}
It remains that exactly $q$ positions are low and $E\le E_c$. We take all $q$ of
them as centers. In Section~\ref{sec:firstprobe} we show that the cost at the
first query gives~\eqref{eq:base} at $t=q$ without rounding the last negative
summand up to zero. At $q=3$ we have $q(g-E_c)-B=1/6$, and we name all remaining
positions directly. At $q\ge4$ we use ranks with three untouched positions,
stop when at most two positions have not appeared, and name the remaining
positions directly. Then at least $q-2$ positions are ranked, and their parents
are not low. Now
\[
                         q(g-E_c)+(q-2)\rho>B ;
\]
even before the perturbation the margin is
$1/2+1/(2q)-(q-2)(q+1)/(2q(2q-1))>1/4$.

\subsection{The cost at the first query with \texorpdfstring{$q$}{q} centers}\label{sec:firstprobe}
Let $Y_0$ be the union of the lists of the centers, on the red role colors. It
has at most $b^{q+E-X+o(1)}$ labels. Let $yz$ be the first required outside
query, with both roles blue. We claim that the cost at this query is at most
$\beta-X+P_*$, plus the holes inside the centers and to the two endpoints, where
\[
                      P_*=\frac{q(q-3)}2+qE=q(q+E-2)-\binom q2 .
\]
We use the typical bounds for $Y_0$ through every subset of pins that is needed.
Dropping the gain $X$, the unrounded greedy exponents are $q+E-2-v$ after $v$
earlier centers, and only the last of them is negative. If there is a hole, we
place a center incident to it last, and use the test on the pins of the required
adjacencies; this gives $\ex{q+E-2-v+c}$ at a step with $c$ missing adjacencies.
The last step then has at least one hole, which proves the claim in this case.

Now consider full incidences. For an oriented tail $y$ put
$S_y=Y_0\cap N_\Gamma(y)$. We only need tails with $|S_y|\le b^{q-1+E+\eta}$,
for a fixed small tilt $\eta>0$. We count ordered $q$-cliques in $S_y$ in which
every proper subset of size $v$ has at most $b^{q-1+E-v+\eta}$ common neighbors
in $S_y$. These tests depend only on the internal graph of $S_y$, and all
desired cliques pass them, by the typical bounds through $y$ and the $v$ pins,
if the earlier tilts are small enough.

For an arbitrary deterministic set $S$ of this size, condition on its internal
graph. For an outside column $z$, count the cliques that pass these internal
tests and are adjacent to $z$ by all $q$ pairs. In a moment of logarithmic order
with $v$ old labels, there are polylogarithmically many choices for the old
labels. By the internal tests, the $m_1=q-v$ new labels have successive choice
exponents $m_1-1+E,\ldots,E$, up to the tilt; an old subset that fails its test
has no completions. Paying $p^{m_1}$ for the new pairs to $z$, the exponent per
step before the tilt is at most
\[
             \binom{m_1}2+m_1(E-1)\le P_* ,
\]
by convexity in $m_1$ and since $P_*\ge0$. Hence a count above
$b^{P_*+\epsilon}$ has arbitrarily small polynomial probability, for fixed
$\epsilon>0$ and $\eta$ sufficiently small compared with $\epsilon/q$. The
outside columns are conditionally independent, so a binomial tail bound leaves
at most $O(|S|)$ exceptional columns, simultaneously for all $S$. Indeed, for a
fixed $S$ of size $m_2\ge1$, we take a union bound over the choices of $m_2$
exceptional columns, with a polynomial saving per column large enough to cover
also the $b^{O(m_2)}$ choices of $S$. We may now apply this to the actual sets
$S_y$.

The nonexceptional columns contribute at most $mb^{P_*+\epsilon}$, up to the
orientation. On each exceptional column we use the greedy bound through the two
endpoints, rounding the last negative summand up to zero, at a cost of
$P_*+1-E$ per query. By the simultaneous bound on host degrees,
\[
            \sum_y |S_y|\lesssim |Y_0| b^{w-1}
                                 \le b^{\beta-X+E-1+o(1)} ,
\]
which pays for the extra $1-E$. At the first proposal we enumerate only the
assignments that meet the required adjacencies in the grant and the indicated
bounds on common neighbors for the lists, including, in the case of full
incidences, the internal tests in $S_y$. These are visible before the reply,
since every tested cell touches a red label. The classification of columns is
used only to prove the cap. This proves the claimed cost of the first query and
completes the first level.

\subsection{Conclusion of the proof of Proposition~\ref{prop:prefix}}
All strict savings hold at fixed limiting profiles, with sufficiently small
fixed tilts chosen before the probability comparisons on the corresponding
grids. The only terms that required fixed constant factors were handled before
passing to the profiles. This completes the proof of
Proposition~\ref{prop:prefix}, and hence of Theorem~\ref{thm:main}, given the
scalar inequalities verified in Appendices~\ref{app:earlier}
and~\ref{app:ineq}.

\section{Concentration with a designated missing pair}\label{sec:tails}
In this section we show that the bound~\eqref{eq:mean} on marked counts holds
not only in expectation but for individual runs, with arbitrarily high
polynomial confidence. The proof reuses the prefix argument. It is not needed
for Theorem~\ref{thm:main}, but it is used in Section~\ref{sec:multi}.

\begin{prop}\label{prop:holes}
For each fixed $k\ge10$ there is $\theta>0$ such that the following holds. For
every policy of cap $Q\le b^\beta$, with high confidence, simultaneously for
$1\le r\le 2(\ell-s)$,
\[
           C_{k,r}\lesssim (Q_*+b^{\beta-\theta})\,b^{r-\beta}.
\]
\end{prop}

In particular, the mean bound at the threshold scale also holds, up to a
constant factor, with arbitrarily high polynomial confidence. No condition on
lists of labels is needed. The proof has two steps. We first show that, at the
top level, the additive term $b^w$ in Proposition~\ref{prop:prefix} can be
reduced by a fixed power. We then run the recursion of
Section~\ref{sec:pins} while keeping one hole fixed, so that every count carries
the factor $b^{r-\beta}$.

\subsection{A smaller additive term at the top cut}
At the top level $i=s$, on a board of at most $4b^\beta$ labels,
Proposition~\ref{prop:prefix} holds with $M_0=m+b^{\beta-\gamma}$ for some
$\gamma>0$. Since we need a power saving here, we give the quantifiers in
detail. If the statement fails, take the diagonal sequence of
Section~\ref{sec:profile} with $\delta\downarrow0$, and try $\gamma=\delta/2$
at each step. There are finitely many orders, so we may fix a failing order
along a subsequence. The arguments before the passage to limiting exponents
change in only two places.
\begin{itemize}
\item In the reuse test for $l=i$ and $l=i+1$ we now have $M\ge b^{h-\gamma}$ at
the top. The gap $L_*-l(1-\delta)-\gamma$ is still positive, since $L_*\ge
s+1$.
\item The sum bound~\eqref{eq:packing} still fits the new $M_0$, since
$b^{w-\delta}\le b^{\beta-\gamma}$.
\end{itemize}
At each step the confidence exponent $A$ that witnesses the failure may now
depend on $\gamma$. We choose it first, apply the auxiliary estimates with a
sufficiently higher confidence, then prescribe the excessive constant, and
finally choose an arbitrarily large violating $b$. Since all the simultaneous
estimates, including Lemma~\ref{lem:info}, are imposed before the violating
outcome is selected, the probability of that outcome is no longer used. All
negligible factors are chosen as in Section~\ref{sec:profile}. The limiting
value of $X$ is still zero, since $\gamma\to0$, and the same strict comparisons
give the same contradiction. This proves the strengthened statement at the top
cut.

\subsection{Keeping one hole through the recursion}
We use boards of exponent $w=d+i$ and tuples of $n=\ell+i$ positions at the
levels $-1\le i\le s$. At the top we use the board just described, and below the
top we allow any fixed constant factor in the size of the board. Put
$\theta_{-1}=1/2$ and $\theta_i=\min(\theta_{i-1}/4,\gamma)$ for $i\ge0$. We
prove, with high confidence, the bound
\begin{equation}\label{eq:marks}
                 O\bigl((m+b^{\beta-\theta_i})\,b^{r-\beta}\bigr)
\end{equation}
on the number of tuples of $n$ positions with a specified set of
$1\le r\le2(\ell-s)$ holes, all other pairs being certified. The upper
restriction is part of the induction hypothesis. It is preserved below,
since fixing a frequent label only lowers $r$, and it guarantees that the
cut has occurred, since two isolated positions would require
$2(n-c_i)-3=2(\ell-s)+1$ holes. We use the entire local board, even for isolated
positions, and impose no condition on the holes. At the top this includes every
choice of $r$ in Proposition~\ref{prop:holes}.

\smalltitle{The lowest level.}
At $i=-1$ we use the whole host. The identity for $\Delta$ in~\eqref{eq:moment}
is unchanged, and for $1\le v\le\ell-1$ concavity gives
$\Delta(v)\ge\min(\ell-d-1,s)>1$. When all positions are old, the number of holes
is $r\ge1$. Hence~\eqref{eq:moment} gives the bound
$O\bigl((\log b)^{O(1)}b^{r-1}\bigr)$, which suffices.

\smalltitle{Arbitrary replies on the holes.}
At a level $i\ge0$ we may first assume that the holes are untested at the end.
To pass to arbitrary replies we use the independent simulation coins of the
proof of Theorem~\ref{thm:main}. Conditional on the full simulated transcript,
with count $M$, let $S$ be the number of counted tuples whose required pairs
were all queried in reality and whose holes are untouched. Then $0\le S\le M$
and $\E[S\mid\text{transcript}]\ge cM$, with $c=2^{-\binom n2}$, so $S\ge cM/2$
with conditional probability at least $c/2$. The real stream is no longer than
the original one, so a violation of~\eqref{eq:marks} would transfer to the real
stream with probability bounded below, after adjusting the constant. This holds
for the whole family, even though the retention events are dependent.

\smalltitle{Frequent labels.}
Fix one hole $uv$. For each position outside $\{u,v\}$, call a label
\emph{frequent} at that position if it occurs there in at least a fraction
$b^{-\theta_i}$ of the family with untouched holes; there are at most
$b^{\theta_i}$ frequent labels at each position. Fix one such position and
frequent label $x$, and suppose that $c_x$ holes meet the position. Then
$r-c_x\ge1$. We grant the cells incident to $x$ and add an independent layer at
$x$, as in Section~\ref{sec:pins}. Each qualifying tuple enters the enlarged
neighborhood with probability at least $p^{c_x}$. On that board we apply the
induction hypothesis with $r-c_x$ holes, and integrate the layer, using the
conditional mean bound $q_{\{x\}}$ for the length of the restricted stream. This
gives the bound
\[
        O\bigl((q_{\{x\}}+b^{\beta-\theta_{i-1}})\,b^{r-\beta}\bigr)
\]
for this label, simultaneously for all choices by a polynomial union bound. We
sum over the frequent labels using~\eqref{eq:packing} with $l=1$ and
$\eta=1-\theta_i$. The factor multiplying $b^{r-\beta}$ is then at most a
constant times
\[
                   m+b^{w-1+\theta_i}
                       +b^{\beta-\theta_{i-1}+\theta_i},
\]
which fits~\eqref{eq:marks}. Finally we sum over the bounded number of
positions.

\smalltitle{The remaining family.}
If at least half of the family remains, every required pair has reuse
$O_k(b^{-\theta_i})$, since at least one of its endpoints lies outside the
fixed hole. For $i\ge1$ we register at the cut, which has occurred by the same
calculation with two isolated positions as before, since $n-c_i=\ell-s+2$. We
split by order, keep a largest class, which retains the polynomial bound on
reuse, and pay for all $h-r$ further required cells at the offer.
By~\eqref{eq:replay} with $O(\log b)$ selections, Proposition~\ref{prop:prefix}
and its strengthening above give~\eqref{eq:marks}, since $w\le\beta-1$ at the
lower levels. At $i=0$ there is at least one required pair. We offer at its
first proposal, name the other labels directly, and pay for \emph{all} required
cells, including this first one. The replay base is then at most a constant
times
\[
               m\,b^{(\ell-2)d}p^{\binom\ell2-r}=m\,b^{r-\beta},
\]
by~\eqref{eq:balance}. All comparisons use dyadic upper caps on the stream
counts. If less than half of the family remained, the frequent part already
gives the result. This completes the induction and proves
Proposition~\ref{prop:holes}.

\section{How many complete cliques can one run produce?}\label{sec:multi}

In this section we bound the upper tail of the number of certified cliques at
the threshold budget, and we show that the bound is attained. The expectation
bound of Theorem~\ref{thm:main} does not control the tail, because many
cliques may be completed by the same query. Instead, at each registration we
ask a private question that reveals only whether \emph{all} remaining pairs of
the registered set are positive. To bound the total probability of the
questions, we first need bounds for every restriction of a registration,
including restrictions chosen after the run (Section~\ref{sec:allrestrictions}).

\begin{theorem}\label{thm:multi}
Let $k\ge2$ be fixed, and let $\beta=\theta_k$ be the exponent of
Corollary~\ref{cor:allk}. There exist $\epsilon,\zeta>0$, depending only on
$k$, with the following properties. For every \(A>0\) there is \(K=K(k,A)\) such that
for every policy of cap \(2N=2\lfloor b^\beta\rfloor\), every \(x\ge0\)
and every integer \(1\le t\le b^\epsilon\),
\begin{equation}\label{eq:poisson}
 \Pr(C_k\ge Kt,\ Q_*\le x b^\beta)
       \le \left(\frac{K(x+b^{-\zeta})}{t}\right)^t+K b^{-A}.
\end{equation}
For each fixed \(0<\alpha\le1\), there is \(c=c(k,\alpha)>0\) such
that in the same range of \(t\),
\begin{equation}\label{eq:manylower}
 \sup_{Q\le\alpha b^\beta}\Pr(C_k\ge t)\ge(c/t^k)^t .
\end{equation}
Here the supremum ranges over all policies with the indicated cap. For every
fixed real $a\ge1$, every $r$ in the range allowed in Theorem~\ref{thm:main},
or in Theorems~\ref{thm:small} and~\ref{thm:tiny} for $k\le9$, and every cap
$Q\le N$,
\begin{equation}\label{eq:allmom}
                      \E C_{k,r}^{\,a}
                      \lesssim_{k,a} b^{ar-\beta}\E Q_* .
\end{equation}
\end{theorem}

Comparing~\eqref{eq:poisson} with~\eqref{eq:manylower} at
$t=c\log b/\log\log b$ for small and large constants $c$ shows that, at cap
$\floor{\alpha b^\beta}$, the largest number of $k$-cliques that a policy can
certify with probability at least $b^{-A}$ is $\Theta_{k,\alpha,A}(\log
b/\log\log b)$. This is made precise at the end of the section.

For $4\le k\le9$ we use the prefix estimates proved in
Appendices~\ref{app:small} and~\ref{app:initial}, which do not depend on this
section. We first treat $k\ge4$; the sizes $k=2,3$ are handled at the end of
Section~\ref{sec:question}.

\subsection{All restrictions of a registration}\label{sec:allrestrictions}

We work at the top level $i=s$ and fix an order through the cut, with $h$ holes.
Let \(I\) be a subset of \(l\) positions and \(P\) a placement of them.
Let \(M(P)\) be the number of positive registrations of this order
extending \(P\). Put \(h_I=h(I)\) and \(m=Q_*\).
With high confidence the following bounds hold simultaneously, for
some \(\gamma,\eta_1,\dots,\eta_s>0\) independent of the confidence.
\begin{align}
 M(\varnothing)&\lesssim b^h(m b^{-\beta}+b^{-\gamma}),
                                                  \label{eq:allpins0}\\
 M(P)&\lesssim b^{h-h_I}(q_P b^{-\beta}+b^{-\eta_l})
                            &&(1\le l\le s),        \label{eq:allpins1}\\
 M(P)&\lesssim b^{h-h_I-1/2}
                            &&(l>s,\ h_I<h),        \label{eq:allpins2}\\
 M(P)&\lesssim 1           &&(l>s,\ h_I=h).          \label{eq:allpins3}
\end{align}
The first bound is the strengthened top cut of Section~\ref{sec:tails}. For the others we first note that the holes have a large support.
Every position outside a deletion witnessing failure just before
the cut belongs to the support of the holes at the cut. Indeed the two
isolates each still have a missing incidence, and every other outside
position had two incidences to them before the final probe. The support
therefore has size at least \(k-c_s\ge s+1\), also at four and five
with \(c_s=1\). In particular \(h_I<h\) for \(l\le s\).

For \(l>s\), every new placement using \(v>0\) new labels has
\(v\le\ell-1\) and \(\Delta(v)\ge1\) by concavity. The moment
\eqref{eq:moment} gives \eqref{eq:allpins2}, since \(h(J)\ge h_I\)
for \(J\supseteq I\), and the term with no new labels uses \(h\).
When \(h_I=h\), every pair meeting a new label is required.
A sequence of \(D\) extensions, each introducing at least one new
label, has expected count \(O_{k,D}(b^{-D})\) at fixed \(P\) by
the same moment calculation. We choose \(D\) to allow a union over
all \(P\) at the desired confidence. Without such a sequence
all extensions use at most \(k(D+1)\) labels, by greedy selection.
This proves \eqref{eq:allpins3}.

We prove \eqref{eq:allpins1} by downward induction on $l$, with
\(\eta_{s+1}=1/2,\ \eta_l=\eta_{l+1}/4\). At fixed \(P\), if \(M(P)>0\),
call an outside label frequent for a position if it occurs there
in at least a fraction \(b^{-\eta_l}\) of these registrations.
For one such position let \(D\) be the set of its frequent labels.
We claim
\begin{equation}\label{eq:nestedpack}
        \sum_{x\in D}q_{P+x}\lesssim q_P+b^{\beta-l+\eta_l}.
\end{equation}
Here $P+x$ denotes the extension of $P$ by $x$. To prove~\eqref{eq:nestedpack}, apply
Lemma~\ref{lem:sparse} for single labels to the vector
\[
                  a_z=H_P(z)\sum_{zy\ \mathrm{probed}} H_P(y).
\]
Its mass is \(2q_P\), its maximum is \(O(b^{\beta-l})\), and
\(H_x(y)\le2\) for the other endpoint. Since \(|D|\le b^{\eta_l}\),
the last term in \eqref{eq:sparse} is absorbed with a small tilt.

We sum the bound of the next level over $x\in D$, using $h_{I'}\ge h_I$
for the enlarged position set \(I'\). For \(l=s\)
use \eqref{eq:allpins2} or \eqref{eq:allpins3}, the latter
saving at least a power since \(h-h_I\ge1\). In either case
the total is at most a constant times
\[
 b^{h-h_I}\left(q_P b^{-\beta}+b^{-l+\eta_l}
                                      +b^{-\eta_{l+1}+\eta_l}\right),
\]
which fits \eqref{eq:allpins1}. We sum over the bounded number of
outside positions.

If at least half of the registrations remain after removing those with a frequent label,
the reuse fraction on any two outside positions is at most
\(2b^{-\eta_l}\) per assignment in this remainder. We then apply the
smaller-board offer of Section~\ref{sec:pins} at this fixed $P$.
With \(c\) missing spokes, the earlier offer count is at most
\(O((q_P+b^{\beta-l})b^{h'-\beta+c})\). We pay
\(h'-(h-c-h_I)\) fresh required cells. For \(l=s\) this includes
the first proposal. The replay with logarithmically many disjoint
choices gives
\[
                     O((q_P+b^{\beta-l}) b^{h-h_I-\beta}).
\]
This retains the entire saving for the holes on \(I\).
Only a polynomial union over fixed \(P\) is needed. This proves
\eqref{eq:allpins1}.

\subsection{Asking a private yes-or-no question}\label{sec:question}
A \emph{latent clique} is a registered set, with all replies up to its cut
positive, whose remaining pairs are all positive in the host, whether or not
the policy ever tests them. Let $L_0$ be the number of distinct latent cliques;
it is at least $C_k$. We process all registrations in chronological order,
breaking ties deterministically across all orders and injections. The policy
sees only its actual replies. At each registration we privately ask whether all
holes of the registered set are positive, and we keep only the Boolean answer.
Let $B$ be the union of the hole cells of the earlier questions answered yes. A
question is \emph{ignored} if all its holes already lie in $B$. Otherwise, if
$r_0<h$ of its holes lie in $B$, the conditional probability of the answer yes
is at most
\begin{equation}\label{eq:question}
                                  p^{h-r_0}.
\end{equation}
To see this, fix the tape, the actual history and the sequence of earlier
questions and answers. These determine which queries and questions were asked.
On the independent host they impose the actual values of the queried cells,
positivity on $B$, and a decreasing event on the remaining bits, namely the
conjunction of the answers no, after substitution. The choices impose no further
constraint, since they can be replayed from the answers. Forcing a specified set
of remaining bits to be one can only decrease the probability of the decreasing
event, by coupling, and Bayes' formula proves~\eqref{eq:question}. All current
holes are actually untested, and this remains true after any interleaving of
actual replies and private questions.

We stop asking after $t$ questions that are not ignored have been answered yes;
the actual stream may continue to its end. Let $U$ be the final set of
endpoints of cells in $B$, so that $|U|\le kt$, and let $D_0$ be the sum
of~\eqref{eq:question} over all questions asked that are not ignored. We claim
that, with high confidence, uniformly for $1\le t\le b^\epsilon$,
\begin{equation}\label{eq:questionmass}
                     D_0\lesssim m b^{-\beta}+b^{-\zeta}.
\end{equation}
For each question, let $I$ be the set of positions whose labels had already
occurred as endpoints in $B$ before the question; then $r_0\le h_I$. We bound
the contribution of each order and each $I$, allowing all injections of $I$
into the final set $U$. This use of $U$ is only a count on the realized stream.
\begin{itemize}
\item For $I=\varnothing$ we multiply~\eqref{eq:allpins0} by $p^h$.
\item For $1\le l\le s$ we multiply~\eqref{eq:allpins1} by $p^{h-h_I}$ and sum
over the injections. There are at most $(kt)^k$ assignments, also in every
proper fiber, so by~\eqref{eq:packing} with sparsity parameter $1/2$ the terms
$q_P$ sum to $O(m+b^{\beta-1/2})$ before normalization, and the other terms
total $O((kt)^kb^{-\eta_l})$.
\item For $l>s$ and $h_I<h$ we multiply~\eqref{eq:allpins2} by $p^{h-h_I}$,
which gives $O((kt)^kb^{-1/2})$.
\item For $h_I=h$, a question that is not ignored still costs at most $p$, and
\eqref{eq:allpins3} suffices.
\end{itemize}
We choose $k\epsilon<\min(\eta_1,1/2)/2$, and then $\zeta>0$ small enough.
There are only boundedly many orders and sets of positions, which
proves~\eqref{eq:questionmass}.

We must also control the ignored questions. With high confidence, every set of
$v\le kb^\epsilon$ labels spans at most $C_Av$ edges of the host. Indeed, by a
union bound the probability that some set of size $v$ fails is at most
\[
             (4b^\beta)^v\Bigl(\frac{e v p}{2C_A}\Bigr)^{C_Av}
\]
for a sufficiently large integer $C_A$, and we sum over $v$. Removing a vertex
of degree at most $2C_A$ repeatedly shows that, for each fixed size, the number
of ordered cliques in $U$ is $O_{k,A}(|U|)$: specify the first removed vertex
of the clique, and then its later neighbors.

Suppose that fewer than $t$ questions that are not ignored were answered yes.
Then every latent clique has all labels of its hole support in $U$, and on its
support these labels form a clique of the host. By~\eqref{eq:allpins3}, each
such assignment has $O_{k,A}(1)$ extensions for each order, since the support
has at least $s+1$ positions. Hence $L_0=O_{k,A}(t)$ in this case.

Finally, let $Y_0$ be the number of questions that are not ignored and are
answered yes, up to the stopping time. For $\lambda>0$,
\[
                \E\exp\bigl(\lambda Y_0-(e^\lambda-1)D_0\bigr)\le1,
\]
by~\eqref{eq:question}, multiplying the conditional factors and padding with
zeros; there are deterministically at most polynomially many steps. For a
deterministic $D>0$ this gives $\Pr(Y_0\ge t,\ D_0\le D)\le(eD/t)^t$, by taking
$e^\lambda=t/D$ when $t>D$ and using the trivial bound otherwise. We apply this
with $D$ the right side of~\eqref{eq:questionmass} at $m=xb^\beta$, including
its constant. All exceptional events were taken in the original law, and the
private questions were never conditioned on a count estimate. This
proves~\eqref{eq:poisson}, even with $L_0$ in place of $C_k$.

\smalltitle{Triangles and edges.}
For $k=3$ we register a triple at the second positive edge of a path on it,
while the third cell is untested, and we ask only about that cell. If there are
$S$ positive replies, there are $O(S^2)$ such paths. By the estimate in
Appendix~\ref{app:initial}, $pS^2=O(mb^{-3/2}+b^{-1/2})$ with high confidence
at cap $2N$. With high confidence each address occurs a bounded number of times,
since on $4N$ labels every pair has $O_A(1)$ common neighbors, by a binomial
tail bound with mean $O(b^{-1/2})$ and a union bound. Hence the same argument
applies. For $k=2$ we use the actual queries, each positive with conditional
probability $p$, and take $L_0=C_2$.

\subsection{Moments and the matching lower bound}
At cap $2N$, the bound~\eqref{eq:poisson} for $L_0$ with $x=2$ gives
$\E L_0^a=O_{k,a}(1)$: we sum the tail up to $t=\floor{b^\epsilon}$, and beyond
it use $L_0\le(4N)^k$ together with $A>ak\beta+2$. Now fix $r$, and let $Z$ count
the marked sets whose $r$ designated pairs are all untested and whose other
pairs are all certified. Conditional on the final actual history $\mathcal T$,
each such set is a latent clique with probability $p^r$, since it has already
registered, and each set has at most $\binom{\binom k2}{r}$ markings. Hence
\[
                 p^r Z\le \binom{\binom k2}{r}\,\E(L_0\mid\mathcal T).
\]
This also applies at $k=3$ with $r=1$, and at $k=2$ only $r=0$ is needed.
Jensen's inequality gives $\E Z^a=O_{k,a}(b^{ar})$. The independent thinning of
Section~\ref{sec:cut} and Jensen's inequality again, using that the conditional
mean of the retained count is at least a constant times the simulated count,
give the same bound for $C_{k,r}$ at cap $2N$. The disjoint copies of
Section~\ref{sec:cut} then give~\eqref{eq:allmom}, since the $a$-th power of a
sum of nonnegative counts is at least the sum of their $a$-th powers.

For~\eqref{eq:manylower} we run $t$ independent copies of a construction, each
with cap $\floor{\alpha b^\beta/t}$. For $k\ge3$ we use the constructions
already described, with $a_0$ anchors, $\ceil{b^{u_0}}$ centers,
$\floor{c_0b^W/t}$ leaves and $v_0$ leaves per witness, where
\[
\begin{array}{c@{\qquad}cccc}
\toprule
 k&a_0&u_0&W&v_0\\
\midrule
 3&0&0&3/2&2\\
 4&0&0&2&3\\
 5&1&1&5/3&3\\
 \ge6&s-1&u&d+1&\ell\\
\bottomrule
\end{array}
\]
These parameters satisfy $W+a_0=\beta$, $u_0+W\le\beta$ and
$u_0+2W-2\le\beta$, and we choose $c_0>0$ small in terms of $\alpha$ and $k$.
The anchors and the screening of the centers cost $O_k(b^{a_0+u_0})$ in
expectation, where $a_0+u_0<\beta$. After decreasing $\epsilon$ so that
$(1+v_0)\epsilon<\beta-a_0-u_0$, Markov's inequality shows that the risk of
exceeding a quarter of the budget of a copy is $o(t^{-v_0})$. By binomial tail
bounds, the screening of the leaves uses at most $\ceil{2c_0b^\beta/t}$
candidates, and every center sees at most $2c_0b^{W-1}/t$ leaves, except with
superpolynomially small probability, if $\epsilon<W-1$. With no anchors the
leaves can simply be named. The remaining costs fit the budget by the displayed
inequalities. All these estimates refer to the construction before truncation.

When $v$ leaves are shared, the second moment ratios of
Section~\ref{sec:threshold} and Appendix~\ref{app:initial} increase by at most
a factor $O(t^v)$. Hence the second moment divided by the square of the mean is
$O(t^{v_0})$, including identical witnesses, and the Cauchy--Schwarz inequality
and the truncation estimate give success probability at least $ct^{-v_0}$ for
each copy. At $k=2$, testing independent pairs gives at least $c/t$ for each
copy. Requiring every copy to succeed proves~\eqref{eq:manylower}. Finally,
taking $t$ to be a sufficiently small or sufficiently large fixed multiple of
$\log b/\log\log b$ in the two tail bounds, with confidence exponent $A+1$ in
the upper bound, gives the assertion on the largest attainable count. This
completes the proof of Theorem~\ref{thm:multi}.

\section{Success below the median scale}\label{sec:scale}

In this section we determine how the optimal success probability decays when
the budget is a small multiple $a$ of the threshold. In the main rows the
answer is $a^{\ell-1}$, one less than the number of leaves. For the upper
bound we rerun the prefix proof while keeping track of the size of the board at
the places where exact constant factors are used. For the lower bound we trade
leaves for centers in the centered construction. Throughout, $\beta=\theta_k$ is
the exponent of Corollary~\ref{cor:allk}.

\begin{theorem}\label{thm:scale}
For each fixed \(k\ge2\) let
\[
 \chi=\begin{cases}
       k-1 & 2\le k\le4,\\
       3 & k=5,\\
       \ell-1 & k\ge6 .
       \end{cases}
\]
There exists \(\epsilon_k>0\) such that uniformly for
\(b^{-\epsilon_k}\le a\le1\), with cap \(Q=\lfloor a b^\beta\rfloor\),
\begin{align}
   \sup_\pi\Pr_\pi(C_k>0)&\asymp_k a^\chi ,
                                               \label{eq:below}\\
   \sup_\pi\E_\pi C_{k,r}&\asymp_k a^\chi b^r
           \quad\text{for every allowed }r.   \label{eq:belowmarks}
\end{align}
Here \(\asymp_k\) denotes upper and lower bounds within positive
constants depending only on \(k\), and the ranges for the marks are
those of the corresponding mean theorems. For each individual policy,
\begin{equation}\label{eq:belowmean}
             \E C_{k,r}\lesssim_k a^{\chi-1} b^{r-\beta}\E Q_* .
\end{equation}
For \(r>0\) a construction attains a constant times \(a^\chi b^r\)
with probability tending to one uniformly in this range.
\end{theorem}

In particular the probability has order $a^6$ at $k=11$ and $a^7$ at $k=12$.
The theorem covers every sufficiently small fixed multiplier $a$, and
multipliers that decay like a small power of $b$. It does not assert this law
all the way down to a bounded number of queries; indeed at $k=11$ and $k=12$
the law fails further below (Remark~\ref{rem:pool}).

Equivalently, let \(f_\tau(K_k,p)\) denote the least hard cap for
success probability at least \(\tau\). There is \(\xi_k>0\) such that
\[
          f_\tau(K_k,p)\asymp_k b^\beta \tau^{1/\chi},
                     \qquad b^{-\xi_k}\le\tau\le 1/2 .
\]
Indeed take \(\xi_k=\epsilon_k\chi/2\). We use a small constant
times \(\tau^{1/\chi}\) in the upper probability bound to obtain
the lower cap bound. For the converse take a large constant times
\(\tau^{1/\chi}\) in the lower probability bound while that multiplier
is at most one, then use the median construction.
In particular for fixed sufficiently small \(x>0\), probability
\(b^{-x}\) has cap exponents \(41/6-x/6\) and \(52/7-x/7\)
at eleven and twelve, respectively.

\subsection{A rescaled prefix estimate}

We claim the following strengthening of Proposition~\ref{prop:prefix}.
Fix \(k\ge5\), using the corresponding cuts in the small cases,
and fix a board constant \(C_0\). At each level \(1\le i\le s\)
there is \(\epsilon>0\) such that for \(b^{-\epsilon}\le a\le1\)
and board size at most \(C_0 a b^w\), the count per order is,
with high confidence,
\begin{equation}\label{eq:scaledprefix}
                   O\big(a^{\ell-2}(m+a b^w)b^{h-\beta}\big).
\end{equation}
Allow cap \(2b^\beta\), except at eight where we impose \(2a b^\beta\)
at all levels. Constants are uniform in \(a\) and the exponent
\(\epsilon\) is independent of the requested confidence.
In this section \(a\) always denotes the scale of the board.
The number of grouped positions used earlier is unchanged.

\begin{proof}
Induct on \(i\), proving the assertion for each fixed board constant.
We give the modifications to the prefix proof, including all terms
where a subpower loss would matter. If no such \(\epsilon\) works,
take \(\delta\downarrow0\) in the maximizing rule and try
\(\epsilon=\delta/(2\ell)\) at each step, decreasing it further
if necessary for the finitely many uses of smaller levels.
For a trial value choose a confidence exponent witnessing failure,
then apply the simultaneous estimates at higher confidence, then
choose a violating coefficient and arbitrarily large \(b\) as in
Sections~\ref{sec:profile} and~\ref{sec:tails}. This permits a sequence
with \(a=b^{-o(1)}\). The following estimates apply at each fixed
step, before selecting a violating outcome.

\smalltitle{Frequent assignments.}
A family of size at least the right side of \eqref{eq:scaledprefix}
with coefficient one has size at least \(a^{\ell-1}b^{h-j}\).
Thus the reuse gap for the last two pin sizes loses at most
\((\ell-1)\epsilon<\delta/2\), leaving it positive even when only the
tilt of the maximizing rule gave strict slack. The same comparison
applies at the shorter maxima in the small cases. In
\eqref{eq:packing} the original bound \(m+b^{w-\delta}\)
fits \(m+a b^w\).

For every fixed pin size used in the descent, \(w-l>0\).
The enlarged common list has order at most \(C_1 a b^{w-l}\)
with high confidence, with \(C_1\) fixed independently of \(a\)
and the tilts. This follows from the same binomial estimate, since
the mean bound still grows by a fixed power. For \(l<i\) the
smaller level therefore gives
\[
       O\big(a^{\ell-2}(m'+a b^{w-l})b^{h'-\beta}\big)
\]
on that stream. Its actual length \(m'\le m\) respects the cap,
including the restriction at eight. For \(l=i\), counting at the
first outside proposal leaves exactly \(\ell-2\) further names.
The direct bound is
\[
       O\big(m'(a b^d)^{\ell-2}\big)
                    =O\big(a^{\ell-2}m'b^{h'-\beta}\big).
\]
For \(l=i+1\), when used, there is one fewer name, but
\(B_{-1}=2-d<0\), so \(b^{2-d}\le a\) for sufficiently small
\(\epsilon\). We integrate and pay the further required cells as
before. These operations retain \(a^{\ell-2}\). In particular
a polynomially rare exception can be taken small enough to be
absorbed into the rescaled estimate. We sum over assignments by
\eqref{eq:packing}.

\smalltitle{Minimal failed rank tests.}
In \eqref{eq:early} each unpinned position has a list of size
\(O(a b^{W+e_v})\) if it lacks \(e_v\) spokes.
All relevant \(W\) are strictly positive. In the moment term
with just the two charged endpoints old, the relative factor
against the original bound is at most a constant times
\[
                           a^{N-2} b^{-A_l}.
\]
At \(l=i\), \(N=\ell\). At \(l>i\), \(A_l>0\) by
Appendices~\ref{app:earlier} and~\ref{app:small} in every case
where this test is used. In the notation of Appendix~\ref{app:earlier}
one has \(x>1\) and \(d-1-x/2>0\).
We take \(\epsilon\) sufficiently small that
\(b^{-A_l}\le a^{l-i}\). Thus this term always supplies
\(a^{\ell-2}\). Every proper enlargement of the two pins already
has a fixed power saving by \eqref{eq:rootmargin} or its small
version. That saving absorbs \(a^{-(\ell-2)}\) and the powers of
the moment order. Hence \eqref{eq:early} gains \(a^{\ell-2}\)
with a fixed coefficient. The column sum \eqref{eq:charge}
and the subsequent fresh payments are unchanged.

\smalltitle{The extra estimate at eight.}
Only the first level at eight has another removal requiring a
constant coefficient. In Appendix~\ref{app:small} take
\(B\asymp a b^w\) as the board bound. The blocks starting
at \(R_0=b^{5/2}\) still fit this scale since \(w=11/4\).
The exceptional sum is still \(O(m)\), and \eqref{eq:early}
now gives \(a^3\) as just shown. At a nonexceptional proposal
the number of choices is \(O(pB(D_x/B)^{2/3})\) plus the usual
hole allowance. The fourth name costs \(O(pB)\) apart from
holes. Using \eqref{eq:k8sum}, the base becomes
\[
 \begin{aligned}
  O\big(b^{h-10}(pB)^4 B^{-2}(pm^2+Bm\log b)\big)
  &=O\big(b^h(a^2m^2b^{-19/2}+a^3m b^{-23/4}\log b)\big)\\
  &=O\big(a^3 m b^{h-\beta}\big).
 \end{aligned}
\]
The last line uses \(m\le2a b^\beta\). For the list comparison
take \(M'\) a dyadic upper scale of \(m+a b^w\).
The product of the number of disjoint choices and the reuse bound
is now at most
\[
  (\log b)^{O(1)}(1+M'/R_0)b^{1/4}
                   \frac{b^{7/4}}{a^3 M'}
     \lesssim (\log b)^{O(1)}(a^{-4} b^{-3/4}+a^{-3} b^{-1/2}),
\]
still tending to zero. The list description is unchanged.

\smalltitle{Strict comparisons.}
On the diagonal sequence the new target and the old one have
ratio between \(a^{\ell-1}\) and 1, hence have the same limiting
exponent. In particular the limiting range \(0\le X\le j\) is
unchanged, including \(X=0\) at the top. All the bounds after
the preceding removals use strict comparisons at those limiting
exponents. We can use the original upper bound on the board size
there. The same applies to the strict rank savings at five. Thus
the remaining family contradicts exactly the estimates in the
prefix proof. This establishes \eqref{eq:scaledprefix}.
\end{proof}

\subsection{Applying the estimate}

For $k\ge5$ we use the reference cap $2Q$ and a board of $4Q$ labels. At
$i=s$ we have $w=\beta$, and~\eqref{eq:scaledprefix} gives $O(a^{\ell-1}b^h)$
registrations in expectation for each order. The exceptional event is harmless,
since the smallest allowed $a$ is an inverse power of $b$. As in
Section~\ref{sec:cut}, we pay for the $h-r$ remaining cells, use the thinning to
allow arbitrary replies on the designated pairs, and use independent copies,
with $Q$ in place of $N$. Since $Q\asymp ab^\beta$, this
gives~\eqref{eq:belowmean}. At $k=5$ the proof of the lower bound has $\ell=4$,
which gives the power three.

For $2\le k\le4$ we argue directly. Fix the positions of the marks and a
required order. Every position meets a required pair, and since the first
query introduces two positions, at most $k-1$ queries in this order introduce a
new position. We name these queries by their global ordinals, with a bounded
choice of orientations; all other required pairs then have known endpoints when
they are needed. The query with the first ordinal $t$ exists with probability
$\Pr(Q_*\ge t)$. Conditioning just before its reply, we pay for all required
replies, including that one, and reject any incompatible order. The expected
count is at most
\[
       O_k\left(\sum_t\Pr(Q_*\ge t) Q^{k-2} p^{\binom k2-r}\right)
        =O_k\left(a^{k-2} b^{r-\beta}\E Q_*\right)
\]
since $(k-1)\beta=\binom k2$ for $k\le4$. Markov's inequality now gives the
upper bound in~\eqref{eq:below} at all sizes.

\subsection{Trading leaves for centers}

For the lower bounds with $k\ge6$ we modify the centered construction of
Section~\ref{sec:threshold}. We take $s-1$ anchors as before, but
\[
       M=\left\lceil b^u/a\right\rceil \quad\text{centers},\qquad
       L=\left\lfloor c a b^{d+1}\right\rfloor \quad\text{leaves},
\]
where the small constant $c>0$ depends on $k$; we may reduce $\epsilon_k$
finitely many times below. The anchors are built from successive fresh blocks
of $\ceil{b^j\log^2b}$ candidates when $j$ anchors are present, and the centers
are screened from $\ceil{2(M+\ceil{\log^2b})b^{s-1}}$ candidates, keeping the
first $M$ that are adjacent to every anchor. Together these cost
$o(ab^\beta)$, since $d+1-u>0$ and $d+1>\epsilon_k$. The leaves are screened from
$\ceil{2Lb^{s-1}}$ candidates, and binomial tail bounds make every shortage
superpolynomially unlikely. All cross tests together cost
$O(b^{s+1})=o(ab^\beta)$, since $d>1$. Except with superpolynomially small
probability, every center sees at most $2cab^d$ leaves, so the leaf tests cost
$O_k(c^2ab^\beta)$ and the screening of the leaves costs $O_k(cab^\beta)$. We
choose $c$ small, and abort in case of a shortage or an impending violation of
the cap.

On the independent board of the pools, the expected number of witnesses with
$r$ designated pairs of leaves is of order
$M L^\ell p^{\binom{\ell+1}2-r}\asymp a^{\ell-1}b^r$, by~\eqref{eq:balance}. Relative to
the overlap estimates of Section~\ref{sec:threshold}, the factors
for sharing \(e\in\{0,1\}\) centers and \(v\) leaves are now
multiplied by \(O_k(a^{e-v})\). For zero marks, identical witnesses
contribute \(O_k(a^{1-\ell})\). Every other overlap with a common
required pair had a strictly negative power of \(b\). It stays
negligible upon reducing \(\epsilon_k\), since the extra factor
is at most \(O_k(b^{\ell\epsilon_k})\). Terms with no common
required pair contribute at most one in total. Cauchy--Schwarz
now gives success probability \(\gtrsim_k a^{\ell-1}\).
For positive \(r\), even the identical term is negligible when
\((\ell-1)\epsilon_k<1\). Thus the marked count is concentrated.
All statements survive the truncation.

For $k=3,4,5$ we use the constructions of Appendix~\ref{app:initial}, with
only the number of leaves multiplied by $a$ before rounding. At five the center count remains \(\lceil b\rceil\).
There are respectively \(2,3,3\) leaves per witness. For three
and four the spoke cost is \(O(c a b^\beta)\). At five the center
screening costs \(O(b^2)=o(a b^\beta)\) with a fixed block and
the cross tests cost \(O(c a b^\beta)\). The binomial bounds for
the remaining costs apply as above using the corresponding pool
powers. The mean scales as \(a^\chi b^r\) and the overlap factors
increase by at most \(O_k(a^{-v})\). The same strict comparisons
give the two lower bounds. At two use \(Q\) independent probes.
This proves Theorem~\ref{thm:scale}.

\subsection{A limit on the power law}

\begin{remark}\label{rem:pool}
A single screened pool shows that the law $a^{\ell-1}$ cannot be extended
arbitrarily far below the threshold. Let $k\ge10$ and $2(s-1)\le\sigma<\beta$. Take $s-1$ anchors as in
Section~\ref{sec:upper}, screen a pool of $\floor{cb^{\sigma/2}}$ leaves
against them, and test every leaf pair. For a small fixed $c>0$ this fits
the cap $\floor{b^\sigma}$, with superpolynomially small shortage
probability. The success probability has order
\[
                   b^{-(\ell+1)(\ell-\sigma)/2}.
\]
Indeed this is the mean number of $(\ell+1)$-cliques in the pool.
Conditional on one of them, extensions that add $v$ new leaves have
exponent $v(\sigma/2-\ell)+\binom v2\le0$ for $0\le v\le\ell+1$, by
convexity and $\sigma<\ell$, so the second moment is at most a constant
times the mean. Putting $a=b^{\sigma-\beta}$, this exceeds $a^{\ell-1}$ by
a power of $b$ when
\[
 \beta-\sigma>\frac{(\ell+1)(\ell-\beta)}{\ell-3}.
\]
This occurs for $6\le\sigma<13/2$ at $k=11$ and for $6\le\sigma<32/5$
at $k=12$.
\end{remark}

\section{Further questions}\label{sec:conclusion}
Both parts of the paper rely on the same principle: an object chosen after the
run is never used as conditioning information. In Part~\ref{part:fixed} each
candidate set is registered at the first time it is supported, which is a
stopping time, and the number of supported cliques is bounded simultaneously
for all supports chosen after the graph is exposed. In
Part~\ref{part:sparse} the cut is defined in the internal query order of each
candidate set, and every list selected after seeing the graph enters only
through a union bound over its descriptions. We conclude with some questions
that the methods leave open.

Corollary~\ref{fd:thm:ramsey} gives the lower bound
$\widetilde r(k,k)\ge k^{-C}2^{2k/3}$ for the deterministic online Ramsey
number, but a Painter who is not random may force Builder to work harder.
Against the random Painter, the same corollary determines the online Ramsey
number up to a factor polynomial in $k$.

\begin{question}\label{q:deterministic}
Is $\widetilde r(k,k)=2^{(2/3+o(1))k}$?
\end{question}

Theorem~\ref{fd:thm:main} determines $\ln f(K_k,p)$ up to an additive
$O(\lambda+\ln k)$ uniformly in $p$, and for every fixed $A>0$ it gives
$f(K_k,p)\ge k^{-C_A}b^{\theta_k}$ when $2\le b\le k^A$. It does not give an
absolute constant in place of $C_A$ for all $b\ge2$.

\begin{question}\label{q:joint}
For $b\ge2$, does $k^{-C}b^{\theta_k}\le f(K_k,p)$ hold for an
absolute constant $C$?
\end{question}

Below the threshold, the law $a^{\ell-1}$ of Theorem~\ref{thm:scale} holds for
multipliers down to a small power of $b$, and Remark~\ref{rem:pool} shows
that at $k=11$ and $k=12$ it fails by a power further below. Between these
two regimes the order of the optimal success probability is not determined
here.

\begin{question}\label{q:belowmedian}
For each fixed $k\ge10$, what is the order of the optimal success probability
at budgets between $b^6$ and $b^{\theta_k}$? In particular, what is the largest
range of multipliers $a$ on which it has order $a^{\ell-1}$?
\end{question}

\appendix
\section{The earlier graph at a charged probe}\label{app:earlier}
In this appendix we verify the bound~\eqref{eq:early} on the number of earlier
placements at a charged query, which was used in Section~\ref{sec:failures}.
In the two-pin moment, reusing \(v\) labels can save one power of \(b\) per
earlier edge, while reducing the number of label choices by a factor
\(b^{(v-2)W}\). The following parameters express that comparison.
\[
 \begin{gathered}
 x=l-i+1,\quad y=t-i+1,\quad N=\ell+1-x,\quad W=d+1-x,\\
 R=y-x,\qquad A_l=(x-1)(d-1-x/2)=-B_{i-l}.
 \end{gathered}
\]
Here \(1\le x\le y\le s-2\) for ordinary ranks, extended to \(y\le2\)
at ten. The other case is \(h_0=3,\ y=q\) in row two for \(q\ge4\).
We have \(A_l\ge0\) and \(W-R=d+1-y>0\).
There are \(h_0\) positions in the earlier graph, including the
introduced endpoint, whose earlier neighbors all belong to the
\(R\) restored positions.

For any set of \(v\ge3\) positions containing both charged endpoints,
the number \(e_v\) of earlier edges satisfies
\begin{equation}\label{eq:rootmargin}
                              e_v<(v-2)W+A_l .
\end{equation}
At \(v=3\), the edge bound is \(e_v\le2\), so the needed margin
is \(W+A_l-2\). For \(4\le v\le N-h_0+1\), remove the new position.
It has at most \(R\) earlier neighbors, giving
\(e_v\le\binom{v-1}2+R\). This bound is convex in \(v\), so its
comparison with \eqref{eq:rootmargin} reduces to the two endpoints.
At \(v=4\) the margin is \(2d-1-x-y+A_l\).

\smalltitle{Margins at three and four positions.}
Both margins are concave in \(x\).
In the ordinary range \(2d-1-2y>0\) in every row, also at \(y=2\)
for ten. At \(x=1\), \(W+A_l=d>2\). For \(x\ge2\), \(W\le2\)
requires \(x\ge d-1\), which can occur in the ordinary range only
at ten or in row two at \(x=q-1\). At ten \(W+A_l=3\) for \(x=2\).
In row two at \(x=q-1\), \(W=2-1/(2q)\) and
\(A_l=(q-2)((q-1)/2-1/(2q))\). For the three-untouched case test
\(x=1,q\). At \(x=q\), \(A_l=(q-1)(q/2-1-1/(2q))\ge21/8\),
\(W=1-1/(2q)\) and \(2d-1-2q=-1-1/q\). At \(x=1\) the margin
at four is \(q-2-1/q>0\).

\smalltitle{The upper endpoint and larger sets.}
For \(v=N-h_0+b_0,\ b_0\ge1\), remove \(b_0\) of the indicated
positions. This gives \(e_v\le\binom{N-h_0}2+b_0R\). The
margin increases by \(W-R\) per step. At \(b_0=1,\ h_0=2\) the
margin is respectively
\[
                   q-y,\qquad q-1+1/q-y,\qquad q+1/(2q+1)-y .
\]
It is positive in all ordinary ranges. At \(h_0=3\) it increases by
\(\ell-d-3\), giving a positive margin at \(y=q\) in row two.
This proves \eqref{eq:rootmargin}. In the moment with pins at the
two endpoints the excess with \(v\) old labels over the two-pin
exponent is at most \(e_v-(v-2)W\), giving \eqref{eq:early}.

\section{Verification of the scalar inequalities}\label{app:ineq}
\setcounter{equation}{0}
\renewcommand{\theequation}{I\arabic{equation}}
In this appendix we state and verify the four families of scalar inequalities
(I1)--(I4) used in Sections~\ref{sec:rank}--\ref{sec:entropycase}. They are
proved symbolically for $s\ge7$, that is $k\ge20$, in
Section~\ref{sec:symbolic}, and by exact rational computation for the ten sizes
$10\le k\le19$ in Section~\ref{sec:finiterange}. The verification programs and their output
are available in the repository~\cite{Code}. Throughout,
$2\le i\le s$, and the parameters are
\[
\begin{gathered}
 n=\ell+i,\quad w=d+i,\quad j=s-i,\quad T=s+i-3+\ind_{\{k=10\}},\\
 B_v=v(d-1)+v(v-1)/2,\quad g=2i-u,\quad H=i+1-u,\quad F_i=B_i+g,\\
 \rho=B_i/(n-3)+1/(100s^3),\quad J=j+\rho,\quad y(a)=J+\min(a,i-1),\\
 Y=s-1+\rho,\quad V=w-Y=H-\rho,\quad
 \Delta(r)=r(\ell-d)-\binom{r+1}{2}.
\end{gathered}
\]
We use \(P_a,N_a,S_a(t,Z)\) from Section~\ref{sec:groups}, skipping \(a=1\).
Test (I1) covers the initial rank savings. The remaining tests match the
three cases for choosing centers in Sections~\ref{sec:groups}
and~\ref{sec:entropycase}. The margins may depend on the fixed size.

\smalltitle{Preliminary bounds.}
For \(0\le t<i\), with \(L_*=2s-1\) in row one and \(2s-3\) otherwise,
\begin{equation}\label{eq:I1}
\begin{gathered}
 0<2\rho<H,\qquad Y<\min(L_*,T+1),\qquad T+1<w,\qquad w-i+1\ge2\rho,\\
 B_{i-t}+t\ex{J-2}<(n-t-3)\rho .
\end{gathered}
\end{equation}

\smalltitle{At most \(T\) centers.}
For \(0\le a\le t\le T\), put
\[
 d_{a,t}=\ex{\min\left(\rho,\frac{w-t}{2},
           \frac{g-\min(t,i-1)-\ex{t-y(a)}}{2}\right)}.
\]
Then
\begin{equation}\label{eq:I2}
                    B_{i-t}+S_a(t,y(a))<(n-t-3)d_{a,t}.
\end{equation}

\smalltitle{Additional centers when \(a\le T\).}
For \(z=T+1-a\) and each \(Z\) in \([\min(s-1,y(a)),y(a)]\),
at least one of these two strict inequalities holds.
\begin{equation}\label{eq:I3}
\begin{split}
 B_{i-T}+S_a(T,Z)&<(n-T-3)\min(\ex{Z-s+1},(w-T)/2),\\
 N_a+z\ex{Z-a}-\binom z2&<\Delta(n-T-1).
\end{split}
\end{equation}

\smalltitle{More than \(T\) grouped positions.}
We take \(a>T\) and \(a+z+r=n\) with nonnegative integer \(z,r\).
Let \(\Sigma=F_i-(n-r)V\) and \(\sigma_0=\binom i2\), except that
\(\sigma_0=6+2\rho-17/14-7/9\) at \(k=11,i=4\).
If \(\Sigma\ge\sigma_0\), then \(r\ge i\) and
\begin{equation}\label{eq:I4}
        \min\left(N_a,\ Y+(1+(z-2)/a)\Sigma\right)-\binom z2
                           <\Delta(r).
\end{equation}

\subsection{The finite range}\label{sec:finiterange}

Here \(3\le s\le6,\ q\ge3\). There are 38 levels at ten sizes.
The following gives the calculation, with a short exact replay in the program
\texttt{check\_profile\_certificate.py} of~\cite{Code}.

\smalltitle{Group costs.}
For \(G=P,N\), take \(b_0=2,0\), respectively. The recurrence splits
the strings by the start \(c\) of the last group, so each entry needs
one maximum over integers.
\[
       G_a=\max_{\substack{0\le c\le a-2\\c\ne1}}
                 (G_c+\ex{y(a-1)-c-b_0}),\qquad G_0=0 .
\]
\smalltitle{The two comparisons in (I3).}
Put \(R=n-T-1,\ z=T+1-a,\ L=\min(s-1,y(a))\) and
\(D=\Delta(R)+\binom z2-N_a\). If \(D-z\ex{y(a)-a}>0\), record
this margin. Otherwise the closed interval on which the second
comparison fails has right endpoint \(y(a)\) and left endpoint
\[
             Z_0=\begin{cases}
                L&D\le z\ex{L-a},\\
                a+D/z&\text{otherwise}.
             \end{cases}
\]
Record the first margin, right side minus left side, at \(Z_0\)
and \(y(a)\). It is concave on this interval, since \(L=s-1\)
or the interval is a point. The cases where the first margin at
\(L\) is nonpositive and the second fails at \(y(a)\) have
\((k,i,a)\) equal to
\[
       (11,2,2),\ (11,3,2),\ (12,2,2),\ (14,2,2),\
                       (14,4,3),\ (14,4,4).
\]

Here are the minima, multiplied by 100 and rounded down.
Rows index the tests. Include all preliminary differences in (I1),
using \(2\rho\) for its lower comparison with zero. Omit \(t=0\)
in the two rank tests since both margins there are
\((n-3)/(100s^3)\). In (I4) check \(r\ge i\) under the premise
and give the minimum of the last margin over just these cases.
A dash means the premise never holds.
\[
\begin{array}{c@{\qquad}rrrrrrrrrr}
\toprule
 k&10&11&12&13&14&15&16&17&18&19\\
\midrule
 \text{(I1)}&100&22&16&12&15&12&9&11&9&8\\
 \text{(I2)}&216&91&175&225&118&169&220&114&165&216\\
 \text{(I3)}&142&16&44&37&45&38&18&41&85&69\\
 \text{(I4)}&\text{--}&40&19&59&49&149&249&149&303&457\\
\bottomrule
\end{array}
\]
All loops use \(2\le i\le s\) and the ranges in the four tests.
Two additional programs check the inequalities through \(s=47\),
overlapping the proof below. The first is
\texttt{check\_recursive\_profiles.py}. The second,
\texttt{audit\_recursive\_profiles.py}, reconstructs the name and rank
costs directly and checks all crossings of the affine pieces in (I3).
Their output is recorded in~\cite{Code}.
The arithmetic tests do not verify probabilistic conditioning.

\subsection{The symbolic range}\label{sec:symbolic}

Assume \(s\ge7\). Write
\[
 \theta=i/2-\rho=\frac{i(1+f)}{2(n-3)}-\frac1{100s^3},
 \qquad f=\ell-1-2d\in\{0,1/q,1/(2q+1)\}.
\]
We have \(0<\theta<1/4\). Indeed the first term is at most
\(s^2/(2(s-1)(3s-4))<1/4\), using \(n-3\ge 2s+i-4\).
In row two \(\theta>1/(2q)\), already at \(i=2\) where the
first term is \((q+1)/(2q^2)\). Thus
\[
\begin{gathered}
 \rho>3/4,\quad J=s-i/2-\theta>3,\quad
 0\le u\le13/12,\quad u<1+\theta,\quad w-T=3-u,\\
 c_*=(\ell-2s+1)/2\in\{1,0,1/2\},\qquad
 1-u\le c_*,\qquad s+c_*\le \ell-d\le s+1 .
\end{gathered}
\]
These give the preliminary bounds of (I1). In the last comparison
the left side decreases from its value at zero by
\(t(w-J-(t-1)/2)\), at least \(t\rho\) since
\(w-J-(i-1)=V>\rho\). We use \(B_i<(n-3)\rho\).

\subsubsection*{Group estimates}

We first bound the group costs \(P_a\) and \(N_a\). Recall that a group of
length \(l\ge2\) following \(c\) earlier positions is charged
\(\ex{y(c+l-1)-c-b_0}\), with \(b_0=2\) for \(P\) and \(b_0=0\) for \(N\), and
that \(y(c+l-1)=J+\min(c+l-1,i-1)\) and \(Y=J+i-1\). For either cost, the
charge of each group is at most the sum over its positions
\(v=c,\ldots,c+l-1\) of
\[
           \tfrac12\min\{J+1-b_0,\ [Y+1-b_0-v]_+\}.              \tag{I5}
\]
For \(v\le i-1\) this minimum equals \(J+1-b_0\). There are three cases.
\begin{itemize}
\item If the group ends at \(c+l\le i\), its charge is \(J+l-1-b_0\) and the
 sum in (I5) is \(l(J+1-b_0)/2\). The difference is \((l-2)(J-1-b_0)/2\ge0\),
 since \(J>3\).
\item If the group crosses \(i\) from \(c\le i-2\), its charge equals that of
 the group on the positions \(c,\ldots,i-1\), since \(y\) is constant from
 \(i-1\) on. The first case applies to these \(i-c\ge2\) positions, and the
 other summands are nonnegative.
\item If \(c\ge i-1\), the charge is \(\ex{Y-c-b_0}\), and the first two
 summands alone give \(\frac12\ex{Y+1-b_0-c}+\frac12\ex{Y-b_0-c}\), which is
 at least as large.
\end{itemize}

\smalltitle{The cost of all groups.}
Summing (I5) with \(b_0=0\) over all groups bounds \(N_a\) by half the sum of
\(\min\{J+1,[Y+1-v]_+\}\) over all \(v\ge0\). With
\(D(x)=x^2/3+x/2+1/4\), this gives
\[
       N_a\le \tfrac14\bigl((Y+3/2)^2-i(i-1)\bigr)\le D(s-\theta).    \tag{I6}
\]
For the first inequality note that \(J+1=Y+1-(i-1)\), so the cap is
\(\min\{J+1,[Y+1-v]_+\}=[Y+1-v]_+-[i-1-v]_+\) for \(v\ge0\). Summed over
\(v\), the cap removes \(\binom i2\). Moreover
\(\sum_{v\ge0}[x-v]_+\le(x+1/2)^2/2\) for \(x\ge0\), since a sum of \(l\)
positive terms equals \(lx-\binom l2\), whose maximum over real \(l\) is
\((x+1/2)^2/2\). Taking \(x=Y+1\) and halving gives the first inequality. For
the second put \(X=s-\theta\), so that \(Y+3/2=X+(i+1)/2\). The middle term of
(I6) is then
\[
 \tfrac14\Bigl(-\tfrac34i^2+\bigl(X+\tfrac32\bigr)i+\bigl(X+\tfrac12\bigr)^2\Bigr),
\]
a concave quadratic in \(i\) whose maximum over real \(i\) is \(D(X)\).

\smalltitle{Groups followed by singletons.}
For (I2) put \(m=\min(a,i-1)\). We claim
\[
 S_a(t,y(a))\le \frac{m(J-1)}2+\sum_{v=0}^{t-m-1}[J-v-2]_+ .        \tag{I7}
\]
The first term pays for the grouped positions up to \(m\), and the sum is the
singleton progression started at \(m\). If \(a\le i-1\), then \(m=a\) and
\(y(a)=J+a\). Here (I5) with \(b_0=2\) gives at most \((J-1)/2\) per grouped
position, and the shift \(v\mapsto v-a\) turns the singleton sum of
\(S_a(t,y(a))\) into the sum in (I7). If \(a\ge i\), then \(m=i-1\) and
\(y(a)=Y\). We replace every group after the first \(i-1\) positions by the
singleton charges \(\ex{Y-v-2}\) at its positions. After the shift
\(v\mapsto v-(i-1)\) this gives the sum in (I7), so it remains to check that
the replacement does not decrease the bound. Groups inside the first \(i-1\)
positions cost at most \((J-1)/2\) per position, by (I5). A group starting at
\(c\ge i-1\) costs \(\ex{Y-c-2}\), which is its first singleton charge. A group
crossing the boundary, starting at \(c\) with \(v=i-1-c>0\), costs \(J-2+v\).
This is covered by \(v(J-1)/2\ge v\) for its \(v\) positions before \(i-1\)
together with its first singleton charge \(\ex{Y-(i-1)-2}=J-2\).

\subsubsection*{Verification of (I2)}

\smalltitle{Notation and the rate.}
Write
\[
 b_1=i-1-m,\qquad E=[b_1-\rho]_+,\qquad W=w-t,\qquad h_*=\ell-d-3,\qquad z=t-m,
\]
so that \(n-t-3=W+h_*\). Since \(g-\min(t,i-1)\ge H>2\rho\) and
\(H+y(a)-t=W+\rho-b_1\), the last entry of the minimum defining \(d_{a,t}\)
is at least \(\min(\rho,(W+\rho-b_1)/2)\). As \(W-E\le W\) and
\(W-E\le W+\rho-b_1\), it follows that
\[
                         d_{a,t}\ge[\min(\rho,(W-E)/2)]_+ .
\]
Let \(U\) be \(B_{i-t}\) plus the right side of (I7), an upper bound for the
left side of (I2). It therefore suffices to prove
\[
 U<(W+h_*)\rho,\qquad\text{and}\qquad
 \begin{cases}
   U<(W+h_*)(W-E)/2 & \text{if } W>E,\\
   U<0 & \text{if } W\le E.
 \end{cases}
\]
We call these the \(\rho\)-comparison and the \(E\)-comparison. Note that
\(E\le b_1/2\), since \(\rho=i/2-\theta>(i-1)/2\ge b_1/2\). The sum in (I7)
stops increasing at \(z_0=\lceil J-2\rceil\), because its terms vanish for
\(v\ge z_0\). We compare the cost with the saving on either side of this
point. The point \(z_0\) is reached before \(T\), since
\(m+z_0\le i-1+J-1<T\).

\smalltitle{Before the sum is constant.}
For \(0\le z\le z_0\) every term of the sum is positive, and direct summation
gives
\[
 U=B_i-m(w-J/2-1-m/2)-z(w-J-m).
\]
Both subtracted coefficients are at least \(\rho\), by
\(w-J=V+i-1\), \(m\le i-1\), \(V>\rho\) and \(J>3\). Hence
\(U\le B_i-t\rho<(W+h_*)\rho\), using \(B_i<(n-3)\rho\). This is the
\(\rho\)-comparison. For the \(E\)-comparison, regard \(U\) as a function of
\(W=w-m-z\). Its slope is \(w-J-m=V+b_1\), and on this range
\(W\ge V+b_1+1>E\), since \(z_0<J-1\). The derivative of
\(U-(W+h_*)(W-E)/2\) with respect to \(W\) is therefore at most
\(-1-(h_*-E)/2<0\), since \(E\le b_1/2\le s/2<h_*\). So this difference is
largest at the smallest \(W\) of the range, and it suffices to check the
\(E\)-comparison at \(z_0\). This is done in the next step.

\smalltitle{After the sum is constant.}
For \(z\ge z_0\) the sum in (I7) is the constant
\(\sum_{v\ge0}[J-2-v]_+\le(J-3/2)^2/2\). The remaining dependence on \(W\)
comes from \(2B_{i-t}=W^2-3W-d(d-3)\), so
\[
  2U\le W^2-3W+P,\qquad
  P=m(J-1)+(J-3/2)^2-d(d-3).
\]
Here \(W\) decreases from its value at \(z_0\) to \(W_0=w-T=3-u\). The
function \(U-(W+h_*)\rho\) is convex in \(W\), and it is negative at \(z_0\)
by the previous step, so the \(\rho\)-comparison remains to be checked at
\(W_0\). For the \(E\)-comparison we subtract the saving from the quadratic
upper bound,
\[
 2U-(W+h_*)(W-E)
           \le P-(\ell-d)W+E(W+h_*).                               \tag{I8}
\]
The right side is decreasing in \(W\), since \(E<\ell-d\).

\smalltitle{Bounds on the constant term.}
At \(b_1=0\), substituting \(J=s-i/2-\theta\) and \(d=s-u\) gives
\[
 P=(2u-1-2\theta)s+i-i^2/4+4\theta+\theta^2+13/4-u^2-3u.
\]
For general \(b_1\), \(P\) is this expression minus \(b_1(J-1)\). For
\(b_1\in\{0,1\}\) the result decreases with \(\theta\), so we may set
\(\theta=\max(0,u-1)\). For \(u\le1\) it is then increasing in \(u\), and for
\(u\ge1\) it exceeds its value at \(u=1\) by \((b_1-1)(u-1)\le0\). The worst
case is therefore \(u=1\), \(\theta=0\), and
\[
 P\le s+i-\frac{i^2}4-\frac34\le s+\frac14\quad(b_1=0),\qquad
 P\le \frac{3i}2-\frac{i^2}4+\frac14\le\frac52\quad(b_1=1).
\]
Each further unit of \(b_1\) subtracts \(J-1\).

\smalltitle{Conclusion of (I2).}
At \(W_0\) we have \(W_0^2-3W_0=-u(3-u)\le0\) and \(W_0+h_*=\ell-s\). Hence
\[
             2U\le P\le s+1/4<2\rho(\ell-s)=2\rho(W_0+h_*),
\]
using \(\rho>3/4\) and \(\ell-s\ge s-1\). This proves the
\(\rho\)-comparison. For the \(E\)-comparison we distinguish the values of
\(b_1\). For \(b_1=0\), (I8) is negative already at \(W_0\), since \(E=0\).
For \(b_1=1,2\) we have \(E<3/4\), using \(i\ge b_1+1\), so \(W_0-E>1\). At
\(W_0\) the right side of (I8) equals \(P-(\ell-d)(W_0-E)-uE<0\). For
\(b_1\ge3\) we have \(P\le5/2-(b_1-1)(J-1)<0\), and also, since
\(J-1\ge b_1/2-3/4\),
\[
 P+b_1^2/4-3b_1/2
       \le 7/4-b_1^2/4-b_1/4<0 .
\]
These are the values of \(P+W^2-3W\) at \(W=0\) and \(W=b_1/2\). By
convexity \(P+W^2-3W<0\) on \([0,b_1/2]\), which contains \([0,E]\), so
\(U<0\) for \(W\le E\). For \(W\ge E\) the right side of (I8) is negative,
since its value at \(E\) is \(P+E^2-3E<0\) and it decreases in \(W\). This
proves both comparisons, including at \(z_0\), and hence (I2).

\subsubsection*{A common bound for (I3) and (I4)}

Put \(R=n-T-1=s+1+2c_*\). We will use
\[
 \Delta(R)-D(s-\theta)\ge
     \begin{cases}1&\text{row two},\\2&\text{rows one and three}.\end{cases}
                                                                    \tag{I9}
\]
Since \(\ell-d\ge s+c_*\) and \((R+1)/2=s/2+1+c_*\), we have
\(\Delta(R)=R(\ell-d-(R+1)/2)\ge R(s-2)/2\). Also \(D(s-\theta)\le D(s)\).
With \(R=s+3,\ s+2,\ s+1\) in rows one, three and two, the difference
\(R(s-2)/2-D(s)\) equals
\[
 \frac{s^2}6-\frac{13}4,\qquad \frac{s^2}6-\frac s2-\frac94,\qquad
 \frac{s^2}6-s-\frac54,
\]
respectively. This suffices for rows one and three at \(s\ge7\), and for row
two at \(s\ge8\). At \(s=7\) in row two use \(\Delta(8)=62/3\) and
\(D(7-1/12)<59/3\), valid since \(\theta>1/(2q)=1/12\).

\subsubsection*{Verification of (I3)}

Recall that \(z=T+1-a\ge1\). We treat \(a\ge s-1\) and \(a\le s-2\)
separately.

\smalltitle{The case \(a\ge s-1\).}
Suppose that the second comparison fails at \(Z\). By (I6) and (I9),
\(z\ex{Z-a}\ge\Delta(R)-N_a+\binom z2\ge C+\binom z2\), where \(C\) is the
constant in (I9). Since \(a\ge s-1\),
\[
                   Z-s+1\ge Z-a\ge \frac{C+\binom z2}{z}
                                     =\frac Cz+\frac{z-1}2 .
\]
For integers \(z\ge1\) the right side is at least \(1\) when \(C=1\) and at
least \(3/2\) when \(C=2\). This is at least \((w-T)/2=(3-u)/2\) in the
respective rows. At such \(Z\) the first comparison therefore has rate
\((w-T)/2\), and it follows from (I2) at \(t=T\), since
\(S_a(T,Z)\le S_a(T,y(a))\) for \(Z\le y(a)\) and \(d_{a,T}\le(w-T)/2\).

\smalltitle{The case \(a\le s-2\).}
Here we prove the first comparison on the whole interval. Its margin is
concave in \(Z\), so it suffices to check the two endpoints. At the left
endpoint \(\min(y(a),s-1)\) the saving is zero, and we need
\[
  S_a(T,\min(y(a),s-1))<-B_{i-T}=(s-3)(s-2u)/2 .
\]
For \(a=0\) we have \(P_0=0\) and \(y(0)=J\le s-1\). If \(i\ge3\), then
\(J\le s-3/2\) and the singleton sum is at most \((s-3)^2/2\), which fits
since \(u<3/2\). If \(i=2\), the singleton sum equals
\((s-3)((s-2)/2-\theta)\), which fits by \(1-u+\theta>0\).

For \(2\le a\le s-2\) the left endpoint is at most \(s-1\). Summing (I5) with
\(b_0=2\) over the first \(a\) positions and bounding the singleton charges at
\(s-1\), we get \(S_a(T,\min(y(a),s-1))\le\overline S_a\), where
\[
 \overline S_a=\sum_{v=0}^{a-1}\tfrac12\min\{J-1,[Y-1-v]_+\}
               +\sum_{v=a}^{T-1}[s-3-v]_+ .
\]
The increments of \(\overline S_a\) in \(a\) are nondecreasing until the
singleton summand vanishes, and nonnegative afterwards. Hence it suffices to
test \(a=2\) and \(a=s-2\). At \(a=2\) the bound is at most
\(s-2+(s-5)(s-4)/2\), which fits since \(u\le13/12\) and \(s\ge7\). At
\(a=s-2\) the singleton sum is empty, and summing the capped progression
gives
\[
 \begin{aligned}
 4\overline S_a&=2a(J-1)-[a-i]_+([a-i]_++1)\\
     &\le(s-2)(s-1)+(s-1)^2/4-2(s-2)\theta .
 \end{aligned}
\]
For \(i\le a\) maximize \((s-1)i-i^2\), and for \(i>a\) bound by the value at
\(i=a\) with the same \(\theta\). The gap below \(2(s-3)(s-2u)\) is at least
\[
 (s-5)(s-2)-(s-1)^2/4-2(s-4)/12>0,
\]
since \(\theta\ge\max(0,u-1)\) and \(u-1\le1/12\).

At the right endpoint \(Z=y(a)\) we need only consider \(y(a)>s-1\). Then
\(y(a)-s+1=\rho-b_1\), and the first comparison has rate
\(\min(\rho-b_1,(w-T)/2)\). When \(b_1=0\) this rate is
\(\min(\rho,(w-T)/2)\ge d_{a,T}\), and (I2) at \(t=T\) applies. Otherwise
\(\rho-b_1>0\) implies \(i\ge2b_1+1\), and hence \(\rho-b_1>1/4\). At
\(t=T\) we have \(W=W_0\), and the verification of (I2) gives
\(2U\le P\le5/2<(\ell-s)/2\). Since \(n-T-3=\ell-s\) and
\((w-T)/2>1/4\), the saving exceeds \((\ell-s)/4>U\), which proves the
comparison.

\subsubsection*{Verification of (I4)}

Here \(\sigma_0=\binom i2\), and substituting the parameters gives
\(\Sigma=rV-n(c_*+\theta)\), with \(V=i/2+1-u+\theta\).

\smalltitle{The premise forces \(r\ge i\).}
For \(r\le i-1\), subtracting \(\binom i2\) gives the upper bound
\[
       \Sigma-\binom i2\le(i-1)(1-u)-n c_*-(n-i+1)\theta<0,
\]
since \((i-1)(1-u)\le(i-1)c_*\le nc_*\) and \(\theta>0\). Thus the premise
fails, and \(r\ge i\) whenever it holds. Moreover \(a\ge T+1=s+i-2\), so
\(r+z=n-a\le R\), and \(\Sigma\le ri/2\), since \(1-u\le c_*\) and \(r\le n\).
We bound the left side of (I4) by its first entry when \(r\ge2s/3\), and by
its second entry when \(r\le2s/3\).

\smalltitle{Large \(r\): the group cost.}
For \(2s/3\le r\le R\) the left side of (I4) is at most \(N_a\le D(s-\theta)\)
by (I6), so it suffices that \(\Delta(r)>D(s-\theta)\). Since \(\Delta\) is
concave, it suffices to check the two endpoints. At \(R\) use (I9). For
\(s\ge8\) the other endpoint gives \(\Delta(2s/3)\ge4s^2/9-s/3>D(s)\). At
\(s=7\) the integer \(r\) starts at 5, where \(\Delta(5)\ge20\) in row two
with \(D(7-\theta)<59/3\), and \(\Delta(5)\ge45/2>D(7)\) in the other rows.

\smalltitle{Small \(r\): the deficit bound.}
For \(i\le r\le2s/3\) we have \(r\le s-2\), so
\(\Sigma/a\le ri/(2(s+i-2))\le r/4\). Using \(Y\le s-1+r/2\) and
\(\Sigma\le ri/2\le r^2/2\), the second entry of the minimum in (I4), minus
\(\binom z2\), is at most
\[
 s-1+\frac r2+\frac{r^2}2+[z-2]_+\frac r4-\binom z2
                      \le s-1+\frac r2+\frac{r^2}2+\frac{r^2}{32} ,
\]
using \(z(z-1)\ge[z-2]_+^2\) for integers \(z\ge0\) and
\(xr/4-x^2/2\le r^2/32\). Since \(\Delta(r)\ge rs-r(r+1)/2\), the gap below
\(\Delta(r)\) is at least
\[
                       (r-1)s+1-\frac{33r^2}{32}-r .
\]
This concave quadratic in \(r\) is positive at \(r=2\) and at \(r=2s/3\) for
\(s\ge8\). At \(s=7\), where \(r\le4\), it is positive at \(r=2\) and
\(r=4\). This proves (I4).

\section{The extension to six through nine}\label{app:small}
\setcounter{equation}{0}
\renewcommand{\theequation}{\thesection.\arabic{equation}}

In this appendix we prove the threshold for $k=6,7,8,9$, by the changes to the
argument of Sections~\ref{sec:cut}--\ref{sec:base} that are needed for these
four smaller sizes. Theorem~\ref{thm:main} and Proposition~\ref{prop:holes} do
not depend on this appendix. The one additional sharp estimate, at eight, uses three
introductions from the same parent.

\begin{theorem}\label{thm:small}
For \(k=6,7,8,9\) the conclusions of Theorem~\ref{thm:main} and
Proposition~\ref{prop:holes} hold with the corresponding parameters
in the table below and the upper limit on \(r\) changed to
\(\min(k-2,2(\ell-s))\). In particular the median powers are
\(10/3,4,19/4,27/5\), respectively.
\end{theorem}

At seven, six designated pairs could isolate a position, so on the
infinite graph the unrestricted count with that many marks could be
infinite. This is why we retain the condition \(r<k-1\).

\subsection{Changes to the cut argument}

We use the parameters in the following table; the cut uses $c_i$ deletions.
The column \(l_{\max}\) is the largest allowed size of a restriction
in the maximizing rule of Section~\ref{sec:pins}.
\[
\begin{array}{c@{\qquad}cccccccc}
\toprule
 k&s&\ell&d&\beta&c_i&T&l_{\max}&L_*\\
\midrule
 6&2&4&4/3&10/3&i&i&i&7/3\\
 7&2&5&2&4&i&i&i&3\\
 8&3&5&7/4&19/4&i+1&i&i&13/4\\
 9&3&6&12/5&27/5&i+1&i+1&i+1&4\\
\bottomrule
\end{array}
\]
At nine the cut uses the same number of deletions as in the general proof,
and, as at ten, ranks may be used all the way through that number. At six
through eight the maximizing rule stops at $i$ pins. This avoids any need for a
first query beyond $i$ pins, and for $B_{-1}\le0$, at those sizes.

In~\eqref{eq:moment}, the minimum is at least $s$ at $i+1$ pins and at least
$L_*$ at larger numbers of pins. The first bound is $\Delta(\ell-1)=s$, and the
second is the minimum of
\[
       \beta-1,\quad 2(\ell-d)-3,\quad
       \ell-d-1+(n-c_i-3),\quad 2(n-c_i)-4.
\]
At nine this minimum is $21/5$; the table records the weaker value
$L_*=s+1=4$, which is the one used below.
For two further positions outside a selected assignment of $l$ positions, the
reuse is controlled by maximality when $l+2\le l_{\max}$. At six through eight the remaining
possibilities \(l=i-1,i\) have gaps at least \(s-j-l=1\) and
\(L_*-s>0\), respectively. At nine we use $L_*=s+1$ with the positive $\delta$ as before. For the empty restriction, even
\(l_{\max}=1\) bounds reuse of a pair by that of one endpoint.
The smaller-board argument is unchanged.

In Appendix~\ref{app:earlier}, the margin at three old labels needs a slightly
sharper estimate. Put $x=l-i+1$, $y=t-i+1$ and $R=y-x$ as there, and take
$h_0=2$ throughout. For $3\le v\le N$ put $h_v=\max(1,v-N+2)$. At least $h_v$
of the positions have earlier neighbors only among the restored positions, so
\[
                 e_v\le \min\left(\binom v2-1,
                           \binom{v-h_v}2+h_v R\right).
\]
The first term omits the proposed pair. At six, \(x=y=1\),
\(N=4,\ R=0,\ W=4/3\), and the two edge bounds are \(1,1\).
The minimum margins \((v-2)W+A_l-e_v\) are \(1/3,1,1/2,1/5\)
at six through nine. At seven and eight \(x=y=1\),
\(N=5,\ R=0\) and the three edge bounds are \(1,3,3\).
At nine the cases are $(x,y)=(1,1),(1,2),(2,2)$. At $x=1$ the edge bounds are
at most $2,4,7,8$, with $W=12/5$ and $A_l=0$, and at $x=2$ they are $1,3,3$, with
$W=7/5$ and $A_l=2/5$. Thus every charged-proposal
estimate has a constant coefficient.

For the empty maximizing restriction \eqref{eq:frequencies} gives
\(\nu(U)\ge|U|\) through \(l_{\max}\), and independently
\(\nu(U)\ge s-X\) at \(i+1\) or more positions. At six through eight we use the typical lists and vectors only up to a
threshold strictly below $s-X$. This gives both statements of \eqref{eq:lists} up to
that threshold. The strict gap and the column bound suffice for all
uses below, including the board counts. At nine the usual
\eqref{eq:lists} applies.

\subsection{Levels covered by the general inequalities}

At nine, \(i=1\), the third-row argument of Section~\ref{sec:base}
has \(\rho=473/1350<2/5\). When both low positions are present
the excess is at most \(\rho-2/5<0\). The cases of zero and one
low position use the same ordinary ranks as before.

At eight with $i=2$, and at nine with $i=2,3$,
Sections~\ref{sec:rank}--\ref{sec:entropycase} apply without further
changes. At eight \(Y<3\). At nine \(Y<4\).
Here is the complete small scalar check in terms of minimum margins.
The first numerical column is for the last inequality of (I1).
The column for (I3) uses the minimum of the larger of the two
margins. A dash indicates an empty premise.
\[
\begin{array}{cc@{\qquad}cccc}
\toprule
 k&i&\text{(I1)}&\text{(I2)}&\text{(I3)}&\text{(I4)}\\
\midrule
 8&2&1/675&1/675&223/5400&2023/5400\\
 9&2&1/540&1/540&1007/900&\text{--}\\
 9&3&1/450&1/450&1349/1350&\text{--}\\
\bottomrule
\end{array}
\]
The program \texttt{check\_small\_recursive.py} obtains the
entries by generating all compositions into parts of size at least
two, then evaluating both affine costs at their knots and crossings.
It also verifies the remaining elementary inequalities in (I1)
and the margins for the earlier graph.

\subsection{The other levels above the first}

\smalltitle{Six and seven.}
At \(i=2\) we have \(X=0,\ \lambda_x\ge1\).
We use no centers. The ordinary ranks save at least one per ranked position,
since the degree exponents are at most $w-1$, and doubles save at least two. At six we have \(n-3=3>B_2=5/3\). At seven
\(n-3=4>B_2=3\).

\smalltitle{Eight.}
At $i=3$ we have $X=0$, and we sort the marginals in increasing
order. Using ordinary ranks with the first \(t=0,1,2\) centers
successively forces
\[
        \lambda_1\le21/20,\qquad
        \lambda_2\le13/8,\qquad
        \lambda_3\le9/4 .
\]
In fact the displayed bounds are \(t+B_{3-t}/(5-t)\).
If one of them fails, we choose a degree parameter $L$ just above the bound
and below the violating marginal. Each earlier list
costs zero through the first two endpoints apart from holes.
All remaining pair exponents exceed the list exponents.
Singletons save \(L-t\) and doubles save at least
\(\min(w-t,g-t)>2(L-t)\). This gives strict slack.

Call a position low at marginal at most \(5/2\). If at least four
are low, the first description by increasing marginals in
Section~\ref{sec:entropycase} gives a contradiction. It uses only
the low positions in the class argument and then gives the others
directly. Indeed \(nw-\binom n2=10\), whereas the deficit from
giving even the first four low positions at their marginals is
at least
\[
              4w-(21/20+13/8+9/4+5/2)>10 .
\]
Here \eqref{eq:lists} through \(5/2\) suffices. Otherwise we take the
first three low positions as centers. Their cost through the endpoints is zero
apart from holes. With \(L=5/2\) ordinary singletons save \(1/2\)
and doubles save at least one. This beats \(B_0=0\), since at least
two positions are ranked.

\subsection{The first level at six through eight}

Here \(n=5\) or \(6,\ s-1=j,\ B_1=d-1\). The pair projection
bound \(s-X\) exceeds \(j+\rho-X\). We use ordinary tests with $e=0$, and include ranks with one center and two
untouched positions in the earlier removals. At eight we also make the
additional removal proved in Section~\ref{sec:eightremoval}, before passing to
limiting profiles.

If all marginals exceed $j+\rho-X$ we use no centers, since
\((n-3)\rho>B_1\) and \(g>2\rho\). Otherwise let the smallest marginal
be at position \(a\). If \(\lambda_2>j-X\), put
\(E=\min(\rho,\lambda_2+X-j)>0\) and use \(a\) as center.
Its cost through the two endpoints is at most \(E\), plus holes,
because \(j\le2\). Every remaining marginal is at least \(j+E-X\).
Ordinary ranks give at least \(n-4\) savings of \(E\) and \(B_0=0\).
At six only one saving is guaranteed, but the center cost is zero
apart from holes since \(j+\rho<2\). We are left with two positions
\(a,x\) of marginal
at most \(j-X\).

At six and seven this forces \(X=0\) and both marginals equal one.
We delete $a$ in the rank argument. If $x$ is outside the first pair, we give
it from its list through $a$, at zero cost plus holes instead of $w-1>0$. If
$x$ is in the first pair, we give $a$, then $x$ through $a$, then the other
endpoint through $a$. This costs at most $1+0+(w-1)<\beta$ apart from holes,
and we pay for the first required pair as well. In both arguments all other names are direct.

At eight, \(w=11/4,\ \beta=19/4,\ g=3/4\).
If there is a third position of marginal at most $2+\rho-X$, we delete $a$
and name the remaining positions directly. If such a low position
or \(x\) lies outside the first pair, its list through \(a\)
saves \(g-\rho>0\). If both are in the first pair, give \(a\)
and both endpoints upfront through the appropriate lists for at most
\((2-X)+1+(1+\rho)<\beta-X\), apart from holes.

It remains to treat eight with just \(a,x\) low. In the projection
deleting \(a\), a ranked singleton at any parent other than \(x\)
saves at least \(\rho\). Any later ranked double saves at least
\(g\) by \eqref{eq:double}, using \(L=\min(1,2+\rho-X)\),
since all marginals are at least one and \(X\ge[1-L]_+\).
All other names may be given directly. A single such saving beats
\(B_0=0\). Thus the first pair must contain \(x\), since otherwise
the next introduction would give such a saving. The first three
introductions of the four positions other than \(a,x\) must be
probes from \(x\). These include the initial probe. The same holds
with \(a,x\) interchanged.

Each of these six probes must have raw incident ordinal at its
parent at least \(b^{5/2}\). To justify this split the family by
these finitely many ordinal comparisons before taking limits.
For a smaller ordinal at a ranked singleton, \eqref{eq:test} at
the appropriate grid scale gives a name cost at most \(3/2\)
up to arbitrarily small errors and holes, below \(w-1=7/4\).
At a smaller first ordinal, specify \(x\) by its list, then that
raw ordinal and give \(a\) through the initial endpoints. The cost
apart from holes is at most \(2-X+5/2<\beta-X\). These are strict
comparisons. The remaining configuration is precisely the one
removed at fixed coefficients below.

\subsection{Three introductions from the same parent at eight}\label{sec:eightremoval}

We prove the additional removal at \(k=8,i=1\), with
\(w=11/4,\ \beta=19/4,\ M_0=m+b^w\).
Fix a pair of positions \(a,x\) with both of the preceding orders
of introductions, all six raw incident ordinals at least
\(R_0=b^{5/2}\). We claim that the number of these tuples is
\(O(M_0 b^{h-\beta})\) with high confidence, without any restriction
on their limiting marginals. We use role colors and grant cells touching
the color of \(a\) when the parent to be used is \(x\).
Let \(B\) be a deterministic upper bound of order \(b^w\) on the
number of labels. We may take \(B\ge b^w\).

\smalltitle{A uniform estimate for one column.}
At a proposal \(xz\) of raw rank \(D\ge R_0\) in the column at \(x\),
call a label \(a\) exceptional if
\begin{equation}\label{eq:k8test}
        \sum_{xz'\ \mathrm{through\ proposal}} H_{az'}
                       >K p B^{1/3}D^{2/3}
\end{equation}
for a sufficiently large fixed \(K\). With high confidence, summing
\(H_{az}\) over all directed proposals and all their exceptional
labels gives \(O(m)\).

Indeed, simultaneously for every label set \(S\) of size \(d_0\ge R_0\)
and set \(P\) of possible exceptional labels, the number of positive
incidences between \(P,S\) is
\[
          O\big(d_0+p(B/d_0)^{1/3}|P|d_0\big).
\]
For fixed sets, \(h_1\) incidences require at least \(h_1/2\)
distinct positive cells, even if \(P\) and \(S\) intersect. For
\(h_1\) a sufficiently large constant times the displayed bound,
the binomial estimate gives
\[
             \left(2\mathrm e p|P|d_0/h_1\right)^{h_1/2}.
\]
The negative logarithm of this estimate is bounded below by a
constant times \(h_1\log(\mathrm e B/d_0)\), since
\(h_1/(p|P|d_0)\) is at least a large constant times \((B/d_0)^{1/3}\).
The \(d_0\) term pays for the choices of \(S\). The term proportional
to \(|P|\) pays for the choices of \(P\), since \(pd_0\ge b^{3/2}\) and
\(\log B=O(\log b)\). The slack covers the sum over sizes and any
fixed polynomial confidence requirement.
The added \(p\)'s in \(H\) obey the same estimate.
At a fixed parent and dyadic block of incident ranks starting at
\(D_0\ge R_0\), take \(S\) through the end of the block or column,
so \(D_0\le d_0\le2D_0\). We use as \(P\) the labels exceptional at any
place in this block. By \eqref{eq:k8test} each contributes at least
\(2^{-2/3}K p(B/d_0)^{1/3}d_0\) there. Absorb the second term to get
\(O(d_0)\) incidences. Start blocks at \(\lceil R_0\rceil\) and double
their starting ranks. Summing the geometric series and then the
columns proves the claim.

If \(a\) is exceptional at any of the three indicated probes, use this
sum in place of \eqref{eq:charge}. The proposal is visible in the
grant before its reply. The earlier-graph estimate above applies
with \(l=t=1\), including at the very first probe, since in each
case at least two positions are untouched. Thus
\eqref{eq:early} and the same fresh-bit count give
\(O(M_0 b^{h-\beta})\) for these exceptional tuples. Reuse here
and below is bounded directly by the two-pin moment, as detailed
at the end of this subsection. Repeat with the other orientation.

\smalltitle{Summing the remaining options.}
List every label of terminal degree at least \(R_0\) with that degree
rounded up to the next power of two, denoted by \(D_y\). Put \(D_y=0\)
off this list. Then \(D_y\le2B,\ \sum_y D_y\le4m\).
With high confidence, simultaneously for such vectors,
\begin{equation}\label{eq:k8sum}
           \sum_{a,x} H_{ax}D_a D_x
                    \lesssim p m^2+B m\log b .
\end{equation}
Indeed the binomial bound just used also gives
\(O(p|P||S|+(|P|+|S|)\log b)\) for all pairs of sets, with no size
condition. We integrate over the superlevel sets of both factors.

Both orientations are available by the definition of the configuration,
so we choose \(D_x\le D_a\), resolving ties deterministically. For a fixed
list description, prescribe \(a,x\) at the start and require the positive
grant cell \(ax\) unless it is a hole. For each of the three introductions
at \(x\), use its ordinal in the column at \(x\) filtered by the positive
spoke to \(a\) when that spoke is required. The filter is visible in the
grant. When the spoke is a hole, use the raw ordinal. The selected
proposal gives the introduced label before its reply. At a nonexceptional
proposal the filtered rank has at most
\[
                 O\big(b^{w-1}(D_x/b^w)^{2/3}\big)
\]
choices. This also bounds the raw ordinal when the spoke to \(a\)
is omitted, after multiplying by \(b\), since \(D_x\le 2B\).
We give the fourth label directly through \(a\) at cost \(O(b^{w-1})\)
choices plus its hole allowance. This label can be prescribed at the
start. The four names and \(x\) specify the five positions off \(a\).
The decoder checks their required probes in the prescribed order and
pays for the ten pairs off \(a\) except the holes. An unknown name is
learned at its first required probe in this projection, so the reply
at that probe is still fresh. The recovered names determine the tuple.

The options for the three ordinals have a combined factor
\((D_x/b^w)^2\). In summing use \(D_x^2\le D_aD_x\) and
\eqref{eq:k8sum}. A missing \(ax\) costs at most one further power
since \(H_{ax}\ge p\) off the diagonal. The base of the replay
is bounded by
\[
 \begin{aligned}
     O\big(b^{h+4(w-1)-10-2w}(pm^2+B m\log b)\big)
      &=O\big(b^h(m^2 b^{-19/2}+m b^{-23/4}\log b)\big)\\
      &=O(m b^{h-\beta}).
 \end{aligned}
\]
For a fixed degree list and dyadic scale \(M'\asymp M_0\), enumerate
the pairs \(a,x\) and, for each pair, all codes with the deterministic
rank caps above. Use the grant to filter \(ax\). Truncate this code set
at the cap obtained from \eqref{eq:k8sum} with \(m\) replaced by \(M'\).
On that event the cap includes the entire enumeration for the actual
list. This gives one option count over all degree scales.

\smalltitle{Paying for the list.}
At the scale \(M'\), the two-pin moment bounds the number of tuples
containing a given required pair at specified positions by
\((\log b)^{O(1)}b^{h-3}\). Thus it bounds
the reuse fraction in any family of size at least \(M_0 b^{h-\beta}\)
by
\[
                  (\log b)^{O(1)} b^{7/4}/M' .
\]
The list has at most \(2M'/R_0\) entries, and each needs
\(O(\log b)\) bits. In \eqref{eq:replay} use
\(v=\lceil(1+M'/R_0)b^{1/4}\rceil\). Its product with the reuse
fraction tends to zero since \(M'\ge b^{11/4}\).
The logarithm of the number of lists is \(o(v)\). Apply
Lemma~\ref{lem:replay} for each fixed description, without conditioning
on the event that it is the actual list. The union bound and comparison
at a sufficiently large fixed multiple of the base covers all lists
with high confidence. For the exceptional proposals there is no
list and \(O(\log b)\) selections suffice. This concludes the
additional removal.

\subsection{Conclusion for the four sizes}

All arguments using limiting marginals had strict slack. The
additional removal was made with a fixed coefficient before choosing
those marginals. This proves Proposition~\ref{prop:prefix} at the
four sizes. Its strengthened top version still holds, since in
the top reuse bounds one can subtract \(\gamma=\delta/2\), and the
additional removal at eight was confined to the first level.
The marked-count argument of Section~\ref{sec:tails} uses
\(\Delta(v)>1\) for \(1\le v\le\ell-1\), which holds at all four
sizes. At \(i=0\) the number of required pairs is positive. The
deduction from the cut applies with the stated restriction on \(r\).
The centered construction and its overlap calculation apply since
\(d>1,\ u\ge0,\ d+1>(\ell-1)/2\). This proves
Theorem~\ref{thm:small}.

\section{The initial sizes}\label{app:initial}

In this appendix we prove the threshold for $k=2,3,4,5$. These values were
determined by Conlon, Fox, Grinshpun and He \cite[Theorem~13]{CFGH}; we give
proofs in the present framework because we also need the bounds on marked
counts and the tail estimates. The middle row of Theorem~\ref{thm:main} must not
be extrapolated to $k=5$: it would give $5/2$ instead of the correct value
$8/3$.

\begin{theorem}\label{thm:tiny}
At \(k=2,3,4,5\) the median powers are respectively \(1,3/2,2,8/3\).
The bound \eqref{eq:mean}, the fixed-multiplier matching counts and
Proposition~\ref{prop:holes} hold for these powers and
\(0\le r\le k-2\), restricting Proposition~\ref{prop:holes} to \(r>0\).
\end{theorem}

\subsection{Four and five by a single cut}

For these two sizes take \(s=i=1,\ \ell=k-1,\ w=\beta,\ d=\beta-1\)
and use \(c_1=1\). In particular the choice \(\ell=4,d=5/3\) at five
gives \(\beta+(\ell-2)d=6\). At four the same identity has right side
three. The cut has at least \(2(k-1)-4\) holes and has occurred
whenever at most \(k-2\) untested pairs remain.

For the prefix bound we maximize only over the empty assignment and
single pins.

\smalltitle{A single pin.}
For a selected pin the first outside probe exists by
the definition of the cut. We offer before its reply. Thus all
\(\binom\ell2\) outside pairs are still fresh. The smaller-board
calculation of Section~\ref{sec:pins} uses just
\((\ell-2)d=\binom\ell2-\beta\) and \eqref{eq:packing} with \(l=1\).
To check reuse, the minimum in \eqref{eq:moment} at three or more
pins is at least one. Indeed \(\Delta(v)\ge1\) for
\(1\le v\le\ell-1\) by concavity and the two endpoints, and the
case \(v=0\) uses the holes. The reuse gap is at least \(\delta\)
since the pin has mass at least \(M b^{-1+\delta}\) relative to the
original count \(M\).

\smalltitle{The empty assignment.}
Remove all tuples containing
a label of degree above \(b^{\beta-3/4}\). There are \(O(b^{3/4})\)
such labels by the cap. Their total fraction in the original
family assigned to the empty restriction is \(O(b^{-1/4+\delta})\)
when that part has a fixed positive fraction. We take $\delta<1/8$ and
use no centers. After paying the first proposal, a ranked singleton
costs at most \(\beta-3/4\) by its raw incident ordinal and a ranked
double costs at most \(\beta\) by its global ordinal. These savings
are at least \(3/4\) per ranked position. At least \(k-3\) positions
are ranked, and
\[
                      (k-3)\,3/4>B_1=d-1
\]
at both sizes. Here all the required bits in the replay, including
the first proposal, are paid once. A single pinned label bounds
the reuse of a pair. This proves the prefix assertion with no use
of limiting profiles. It also works with
\(M_0=m+b^{\beta-\gamma}\) for \(0<\gamma<\delta\), since the
pin reuse gap is then at least \(\delta-\gamma\) and the sum in
\eqref{eq:packing} fits.

Section~\ref{sec:cut} now gives the mean result and the median lower
bound. At five Section~\ref{sec:tails} applies directly, since
\(d>1\), \(\Delta(v)\ge1\) for the host base, and all allowed \(r\)
leave a required probe at level zero. The cut in the top step is
the one specified here.

At four we supply a direct level zero estimate for the marked
recursion. This avoids requiring constant degrees on a board of
order \(O(b)\). For a stream of length \(m\) there let \(S\) be its
number of positives. With high confidence
\(S=O(pm+\log b)\) and every host degree is \(O(\log b)\).
Two designated holes on three labels cost \(O(bS)\) placements.
For one hole we need to bound positive paths of length two.
At a proposed pair let \(w_t\) be the sum of the two previous
positive degrees. It is predictable and
\(\sum_t w_t\le O(b) S\), by summing final degrees times numbers of
incident proposals. With reply \(I_t\), with high confidence
\[
         \sum_t w_t I_t\lesssim p\sum_t w_t+(\log b)^2
                            \lesssim pm+(\log b)^2.
\]
For the first inequality clip the weights at \(L=C\log b\) and
use the supermartingale obtained by multiplying
\(\exp((w_t I_t-(\mathrm e-1)p w_t)/L)\) with clipped weights.
The conditional mean of each factor is at most one by convexity
on \([0,1]\). The constant $C$ is chosen for the simultaneous bound on host degrees.
The same argument with unit weights gives the stated bound for \(S\).
These estimates imply \eqref{eq:marks} at level zero with
\(\theta_0=1/2\). The top step then follows exactly as in
Section~\ref{sec:tails}.

\subsection{Constructions at four and five}

At four we use one center and $\lfloor cb^2\rfloor$ leaves, with no
anchors. We test the pairs from the center to the leaves, and then all pairs of
positive leaves.
The cross tests now cost \(c b^2\) up to rounding. The rest of
the construction and the second moments in Section~\ref{sec:threshold}
apply, with \(c>0\) sufficiently small for the prescribed multiplier.

At five we take one anchor. From its positive neighbors we collect
\(\lceil b\rceil\) centers and \(\lfloor c b^{5/3}\rfloor\) leaves
using separate pools, and we test all cross pairs and all leaf pairs that
share a positive center. The anchor screening of the centers has
mean \(O(b^2)\). With probability tending to one, at most
\(\lceil 2c b^{8/3}\rceil\) candidates suffice for the leaves.
The cross cost is \((c+o(1))b^{8/3}\), and the expected leaf cost
is \(O(b^{7/3})\). A center and three leaves with \(r\) designated
leaf pairs have total mean witness count of order
\(b^{1+3(5/3)-6+r}=b^r\). With center overlap \(a=0,1\) and
\(v\) common leaves, the normalized second moment contributions
have powers at most
\[
                    -a-5v/3+\binom v2+av .
\]
The endpoints and strict convexity give the same conclusions as
in Section~\ref{sec:threshold}, including the improvement to
\(-r\) for identical witnesses. Thus truncation at any fixed positive
multiplier preserves positive success probability and, for positive
\(r\), the count lower bound with probability tending to one.
Independent repetitions give the median.

\subsection{Edges and triangles}

For any cap \(Q\), let \(S\) again count positive replies and put
\(\mu=\E Q_*\). Then \(\E S=p\mu\), which proves the counting
bound for an edge. Testing independent pairs gives the matching
order. For triangles, summing the previous number of positives at
each positive reply gives
\[
       \E\binom S2\le p Q\E S=p^2 Q\mu .
\]
This bounds the expected number with one designated pair. Each
two-edge path can supply only one closing proposal, at which the
reply still has conditional probability \(p\) of being positive.
Hence the expected number of certified triangles is at most
\(p^3 Q\mu\). For \(Q\le b^{3/2}\) these are the required mean
bounds. With high confidence
\(S^2=O(p^2 Q_*^2+(\log b)^2)=O(b^{-1/2}Q_*+(\log b)^2)\),
which suffices for the marked tail estimate.

For a triangle test \(\lfloor c b^{3/2}\rfloor\) spokes at one
center. Their positive count is \((c+o(1))b^{1/2}\) with probability
tending to one. These already give order \(b\) marked sets.
Testing the pairs within that positive row costs \(O(b)\) on this
event and has success probability bounded below by a positive
constant. We truncate and repeat as before.

\section{Reference for the recursive proof}\label{app:reference}
This appendix collects the notation of Sections~\ref{sec:cut}--\ref{sec:base}
and the conventions on fresh replies, for reference.

\smalltitle{Parameters in Sections~\ref{sec:cut}--\ref{sec:base}.}
The construction chooses \(s\) and \(\ell=k-s\). A recursive step
changes the level \(i\) while keeping \(k,\ell,s,\beta\) fixed.
The notation below is for the main rows, \(k\ge10\).

\begingroup
\medskip\small\renewcommand{\arraystretch}{1.13}
\noindent\begin{tabular}{@{}p{.28\linewidth}p{.68\linewidth}@{}}
\toprule
Symbol & Meaning\\
\midrule
\(d,\ u\) & \(d=\beta-s,\ u=s-d\), so \(\beta+(\ell-2)d=\binom\ell2\).\\
\(i,\ j,\ n,\ w\)& \(j=s-i\) positions have been removed. There are \(n=\ell+i\) positions on a board of order \(O(b^w)\), \(w=d+i\).\\
\(c_i,\ T\)& The cut tests deletion of \(c_i=s+i-2\) positions. The ordinary rank comparisons with \(i\ge2\) allow deletion of \(T=c_i-1\) positions, or \(c_i\) at ten.\\
\(F,\ h,\ h(I)\)& Required pairs through the cut, number still untested and number still untested inside positions \(I\), respectively.\\
\(P,\ l,\ q_P\)& An assignment of \(l\) pins and its weighted count of probes in their common neighborhood, as in Section~\ref{sec:pins}.\\
\(m,\ M_0,\ X\)& Actual local probe count, \(M_0=m+b^w\) in Proposition~\ref{prop:prefix}, and exponent loss \(M_0=b^{\beta-X+o(1)}\).\\
\(\nu(U),\ \lambda_x\)& Exponents of the number of different assignments on positions \(U\) and at a single position \(x\).\\
\(A,\ a,\ t\)& Grouped positions, their number, and number of centers including any singleton centers in Section~\ref{sec:groups}.\\
\(P_a,\ N_a\)& Group costs with and without the initial endpoints as additional pins, respectively.\\
\bottomrule
\end{tabular}
\endgroup

\smalltitle{When is a reply still fresh?}
These conventions concern the actual history with the specified
grant. A private replay additionally rejects any repeated payment.

\begingroup
\medskip\small\renewcommand{\arraystretch}{1.13}
\noindent\begin{tabular}{@{}p{.32\linewidth}p{.64\linewidth}@{}}
\toprule
Observation & Payment\\
\midrule
Registration at a cut & After its last reply. Charge only the remaining required holes.\\
Projection with \(0<l<i\) pins & After the smaller cut. Its last reply is already used.\\
Projection with \(l=i,i+1\) & Before the first outside reply. Include that pair in the outstanding required cells.\\
Failure of a rank test & Through the proposed address, before its reply. We grant only the colors of the minimal failing set. Charge the current pair and the remaining required pairs off that set.\\
Direct count in Section~\ref{sec:entropycase} & Each new block of cells is independent of previous blocks. Cover all descriptions already used before taking the factor \(p\).\\
\bottomrule
\end{tabular}
\endgroup

\bigskip

\section*{Authors' Note}

Taking the liberty afforded to us as authors, we end with a brief account
of how this work came to be. Our investigation began rather modestly with
the exact query exponent for \(K_7\). We worked our way through \(K_8\),
\(K_9\), and \(K_{10}\), then found \(K_{11}\) and \(K_{12}\) considerably
less accommodating. We approached the problem from the opposite end and
let \(k\) grow. It was here that the coefficient \(2/3\) emerged.

Returning to the fixed-size problem with a broader perspective, we developed
a recursive argument that handles all sizes once the initial cases are in
place. It also gives finer bounds on clique counts and success below the
median budget. Making the growing-size estimates uniform in the density
gave matching logarithmic success rates, online random Ramsey asymptotics,
and the finite-host optimum.

In retrospect, the difficulty of moving from ten vertices to eleven
proved rather fortunate.

\end{document}